\documentclass[11pt,reqno]{amsart}

\usepackage{mathtools,amssymb,amsthm}
\usepackage{bm}
\usepackage{empheq, esint}

\usepackage[a4paper,margin=2.5cm]{geometry}
\usepackage{xcolor}
\usepackage{graphicx}
\usepackage{subcaption}

\usepackage[english]{babel}
\usepackage{csquotes}
\usepackage[backref=page]{hyperref}
\usepackage{orcidlink}

\newtheorem{theorem}{Theorem}[section]
\newtheorem{lemma}[theorem]{Lemma}
\newtheorem{corollary}[theorem]{Corollary}

\theoremstyle{definition}
\newtheorem{definition}[theorem]{Definition}

\theoremstyle{remark}
\newtheorem{remark}[theorem]{Remark}

\numberwithin{equation}{section}

\newcommand{\RR}{\ensuremath{\mathbb{R}}}

\newcommand{\md}{\mathrm{\,d}}

\newcommand{\xqedhere}[2]{\rlap{\hbox to#1{\hfil\llap{\ensuremath{#2}}}}}
\newcommand{\orcid}[1]{\textsuperscript{\orcidlink{#1}}}

\title[On the Payne--P\'olya--Weinberger conjecture]{On the Payne--P\'olya--Weinberger conjecture for the sum of Dirichlet eigenvalue ratios}

\author[Long-Han Huang]{Long-Han Huang \orcid{0009-0003-1864-2829}}
\address{Department of Mathematical Sciences, Tsinghua University, Beijing 100084, China}
\email{\href{mailto:huanglh22@mails.tsinghua.edu.cn}{\texttt{huanglh22@mails.tsinghua.edu.cn}}}

\author{Zhen Song}    
\address{Department of Mathematics, Northeastern University, Shenyang 110004, China}
\email{\href{mailto:songzhen@mail.neu.edu.cn}{\texttt{songzhen@mail.neu.edu.cn}}}
	
\author{Yuxuan Zhou}
\address{Department of Mathematical Sciences, Tsinghua University, Beijing 100084, China}
\email{\href{mailto:zhou-yx22@mails.tsinghua.edu.cn}{\texttt{zhou-yx22@mails.tsinghua.edu.cn}}}
	
\author[Wenming Zou]{Wenming Zou \orcid{0000-0002-4178-9568}}
\address{Department of Mathematical Sciences, Tsinghua University, Beijing 100084, China}
\email{\href{mailto:zou-wm@mail.tsinghua.edu.cn}{\texttt{zou-wm@mail.tsinghua.edu.cn}}}

\subjclass[2020]{35P15, 49R05, 35J25}
\keywords{Dirichlet eigenvalues, Payne--P\'olya--Weinberger conjecture, quantitative stability, spectral optimization}
\date{December 23, 2026}

\begin{document}

\begin{abstract}
Let $\Omega$ be a bounded open set in $\mathbb{R}^n$, $n\ge2$. In this paper, we prove the Payne--P\'olya--Weinberger conjecture for the sum of the Dirichlet eigenvalue ratios. More specifically, we prove that
$$
\frac{\lambda_2(\Omega)+\cdots+\lambda_{n+1}(\Omega)}{\lambda_1(\Omega)} \le n\Lambda_n,
$$
where $\Lambda_n:=j_{n/2,1}^2/j_{n/2-1,1}^2$ and $j_{p,1}$ denotes the first positive zero of the Bessel function $J_p$.

The deficit
$$
	\delta_{\mathrm{sum}}(\Omega):=n\Lambda_n-\frac{\lambda_2(\Omega)+\cdots+\lambda_{n+1}(\Omega)}{\lambda_1(\Omega)}
$$
is shown to control two quantities in a sharp way: the sum of squared deviations of the ratios from their mean, with a coefficient of optimal order $n^{1/3}$, and the squared $L^2$-distance between a normalized nonnegative first eigenfunction and the ground state of a suitable ball. The exponents in these stability estimates are optimal.

For a prescribed splitting of the ratios, we expand the least possible deficit near the ball to any finite order. The quadratic coefficient, which we compute explicitly, is again of order~$n^{1/3}$. A smooth family of strictly convex domains realizes this expansion. Thus one obtains the same expansion by restricting the problem to strictly convex domains.

We use a common system of orthogonal cuts and a deformation of the eigenfunction quotients on the ball. The proof of the local expansion is purely analytic, whereas the global estimate for unequal ratios requires a computer-assisted sign estimate in the ball.
\end{abstract}

\maketitle
\medskip
\noindent\textbf{Note on this preliminary version.}
On 13 December 2026, we uploaded a preliminary manuscript on the planar case to GitHub. On 19 December 2026, we posted a more extensive research compendium treating the problem in all dimensions.\footnote{Both documents are available at \url{https://github.com/HuangMath/PPW_Sum_Compendium}. The respective commit times were 12:26 UTC on 13 December 2026 and 02:48 UTC on 19 December 2026.} The compendium contains essentially all the results of this paper and runs to over 300 pages, including the appendices. Since then, we have been working on simplifying the arguments and improving the exposition.

While revising our manuscript, we became aware of the first version of Chen and Yang's preprint (\href{https://arxiv.org/abs/2612.32641v1}{arXiv:2612.32641v1}), in which they proved the conjecture for $2\leq n\leq10$. We then decided to make this preliminary version of our paper available. On 23 December 2026, we learned of their revised preprint (\href{https://arxiv.org/abs/2612.32641v2}{arXiv:2612.32641v2}), in which Chen and Yang~\cite{ChenYang2026PPW} extended their result to bounded connected open sets in all dimensions $n\geq2$. The two groups worked independently. We hope to post a clearer and more concise version of this paper soon.
\par\medskip

\setcounter{tocdepth}{1}
\tableofcontents

\section{Introduction}

Let $n\ge2$ be an integer. By $0<\lambda_1\le\lambda_2\le\cdots$ we denote the eigenvalues of the Dirichlet Laplacian on a nonempty bounded open set $\Omega\subseteq\RR^n$, counted with multiplicity. We write $\lambda_j(\Omega)$ if necessary. We take real eigenfunctions and understand the equation in the weak sense
\[
\int_\Omega\nabla u\cdot\nabla\psi=\lambda\int_\Omega u\psi \qquad\text{for every }\psi\in H_0^1(\Omega).
\]
We require neither connectedness of the open set nor regularity of $\partial\Omega$.

As usual, $j_{\nu,k}$ denotes the $k$-th positive zero of~$J_\nu$. The first eigenvalue of the unit ball is $a_n=j_{n/2-1,1}^2$, the next $n$ being all equal to~$a_{n+2}$. Thus for any open ball~$B$,
\[
\Lambda_n:=\frac{\lambda_2(B)}{\lambda_1(B)} =\cdots=\frac{\lambda_{n+1}(B)}{\lambda_1(B)} =\frac{j_{n/2,1}^2}{j_{n/2-1,1}^2}.
\]
Indeed, on separating variables, one finds that the angular energy increases with the degree, while the first zero of the Bessel function of the next order lies between the first two radial zeros by interlacing~\cite[Section~10.21(i)]{DLMF}.

In 1955 Payne, P\'olya and Weinberger~\cite[Sections~1--3]{PaynePolyaWeinberger1955} asked whether the ratios $\lambda_{m+1}/\lambda_m$ of consecutive eigenvalues of a plane membrane are all bounded above by $\Lambda_2$. In their paper of the following year they asked~\cite[p.~298, item~16]{PaynePolyaWeinberger1956} whether the disk maximizes $(\lambda_2+\lambda_3)/\lambda_1$. One can deform the disk so that the increase in the third ratio just compensates, to first order, for the decrease in the second. A bound for the latter alone cannot decide even the sign of the change in the sum.

Which ratios should one add in higher dimensions? In the formulation of Ashbaugh and Benguria~\cite[Eq.~(5.19) and the discussion following Eq.~(5.22)]{AshbaughBenguria1993MoreBounds} one takes the whole first angular cluster of the ball. For this conjecture see also Ashbaugh~\cite{Ashbaugh1999OpenProblems}, Henrot~\cite{Henrot2006}, the discussion in~\cite[Eq.~(4.1) and the following discussion]{Ashbaugh1999}, \cite[Eq.~(15.2)]{AshbaughBenguria2007} and problem~(3) proposed by Ashbaugh in~\cite[p.~401, Eq.~(4)]{AshbaughBenguriaLaugesenWeidl2009}.

\subsection{Main results}
We settle the question concerning the sum in every dimension, with an estimate of the deficit both in terms of the splitting of the ratios and in terms of the first eigenfunction. For the two problems just mentioned put
\begin{align*}
	\begin{aligned}
		\delta_{\mathrm{sum}}(\Omega)&:=n\Lambda_n-
		\frac{\lambda_2(\Omega)+\cdots+\lambda_{n+1}(\Omega)}{\lambda_1(\Omega)},\\
		\delta_{\mathrm{ratio}}(\Omega)&:=\Lambda_n-\frac{\lambda_2(\Omega)}{\lambda_1(\Omega)}.
	\end{aligned}
\end{align*}
Set $r_i=\lambda_{i+1}/\lambda_1$, $1\le i\le n$, and write $r=(r_1,\ldots,r_n)$, $\bar r=n^{-1}\sum_i r_i$. Put $\mathbf1=(1,\ldots,1)$ and $H_n=\{p\in\RR^n:\sum_i p_i=0\}$. If $\Pi\colon\RR^n\to H_n$ denotes orthogonal projection, then $\Pi r=r-\bar r\mathbf1$ and $|\Pi r|^2=\sum_i(r_i-\bar r)^2$. We shall call $\Pi r$ the splitting of the ratios. The norm $\|\cdot\|_2$ is that of the extension by zero to~$\RR^n$.

For a ball~$B$, $u_B$ will always stand for the positive first Dirichlet eigenfunction of unit $L^2$ norm. We may take for $u_\Omega$ any nonnegative first eigenfunction in $H_0^1(\Omega)$ for which $\|u_\Omega\|_{L^2(\Omega)}=1$.

\begin{theorem}\label{thm:all-dimensional}
	Let $n\ge2$ be an integer and let $\Omega\subseteq\RR^n$ be a nonempty bounded open set.
	\begin{enumerate}
		\item[\textup{(i)}] One has
		\begin{equation}\label{eq:all-dimensional-sum}
			\frac{\lambda_2(\Omega)+\cdots+\lambda_{n+1}(\Omega)}{\lambda_1(\Omega)} \le n\Lambda_n.
		\end{equation}
		\item[\textup{(ii)}] Equality holds if and only if there are a component $D$ of $\Omega$ and a ball $B\subseteq\RR^n$ such that
		\begin{equation}\label{eq:equality}
			H_0^1(D)=H_0^1(B),\qquad \lambda_1(G)\ge\lambda_2(B)\quad\text{for every other component }G.
		\end{equation}
		\item[\textup{(iii)}] There are constants $c>0$ independent of $n$ and $c_n>0$ depending only on $n$ such that for every $u_\Omega$ there exists a ball $B$ with $\lambda_1(B)=\lambda_1(\Omega)$ and
		\begin{equation}\label{eq:stability}
			\delta_{\mathrm{sum}}(\Omega)\ge c n^{1/3}\sum_{i=1}^n(r_i-\bar r)^2+c_n\|u_\Omega-u_B\|_{L^2(\RR^n)}^2 .
		\end{equation}
		\item[\textup{(iv)}] If $\delta_{\mathrm{sum}}(\Omega)\ge b_n|\Pi r(\Omega)|^2$ on all smooth bounded strictly convex domains in $\RR^n$, then $b_n\le Cn^{1/3}$ for an absolute $C$. For fixed $n$ and $0<\theta<2$, neither $|\Pi r|^\theta$ nor
		\[
		\inf_{\lambda_1(B)=\lambda_1(\Omega)}\|u_\Omega-u_B\|_2^\theta
		\]
		is bounded by a constant times $\delta_{\mathrm{sum}}(\Omega)$ on this class, where the infimum is over balls.
	\end{enumerate}
\end{theorem}

For $\Omega$ connected, equality means that $\Omega$ is a ball with at most a set of zero $H^1$ capacity removed. See Remark~\ref{rem:examples} for this qualification and for the role of the other components.

For instance, fix $n$ and let $\delta_{\mathrm{sum}}(\Omega_k)\to0$. Then $r_i(\Omega_k)\to\Lambda_n$ for each index. For any choice of $u_k=u_{\Omega_k}$ one can find $z_k\in\RR^n$ such that, with $R_k=\sqrt{a_n/\lambda_1(\Omega_k)}$,
\begin{equation}\label{eq:convergence}
	R_k^{n/2}u_k(z_k+R_k\,\cdot)\longrightarrow u_{B_1(0)} \quad\text{strongly in }H^1(\RR^n).
\end{equation}
See Remark~\ref{rem:consequences}. The argument there gives in the plane an upper bound for $\delta_{\mathrm{ratio}}^2+\|u_\Omega-u_B\|_2^2$ by an absolute multiple of $\delta_{\mathrm{sum}}$. In the other dimensions the sum of squares in~\eqref{eq:stability} measures, in addition, the extent to which the larger ratios differ among themselves.

\subsection{The spectral set near the ball}
On perturbing a ball, some of the ratios may become greater than $\Lambda_n$. How large a sum is possible for a given splitting?

We denote by $\mathcal R_n$ the set of all $r(\Omega)$ corresponding to nonempty bounded open sets in~$\RR^n$, and by $\mathcal R_n^{\rm cvx}$ the subset corresponding to smooth bounded strictly convex domains. We define $\mathcal S_n\colon\Pi(\mathcal R_n)\to\RR$ by
\[
\mathcal S_n(p)=\sup\left\{\sum_i r_i:r\in\mathcal R_n,\ \Pi r=p\right\}.
\]
We call $p$ ordered if $p_1\le\cdots\le p_n$. We know from~\eqref{eq:stability} that $\mathcal S_n(0)=n\Lambda_n$ and that $\mathcal S_n(p)\le n\Lambda_n-cn^{1/3}|p|^2$. The following theorem gives the precise quadratic term. The sums for one and the same smooth family of strictly convex domains agree with the supremum to every finite order.

\begin{theorem}\label{thm:finite-order-frontier}
	Fix $n\ge2$. For some $\rho_n>0$ every ordered $p\in H_n$ with $|p|<\rho_n$ belongs to $\Pi(\mathcal R_n^{\rm cvx})$.
	\begin{enumerate}
		\item[\textup{(i)}] There are homogeneous polynomials $P_{n,j}\colon H_n\to\RR$ of order $j\ge3$, possibly zero, such that for every integer $m\ge2$,
		\begin{equation}\label{eq:finite-order-frontier}
			\mathcal S_n(p)=n\Lambda_n-A_n|p|^2+\sum_{j=3}^m P_{n,j}(p)+O_{n,m}(|p|^{m+1})
		\end{equation}
		as $p\to0$, uniformly over the ordered directions. The sum is empty if $m=2$, and
		\begin{equation}\label{eq:An}
			A_n=\frac1{4\Lambda_n}\left(\frac{n+2}{n}j_{n/2-1,1}^2-\frac{n}{n+2}j_{n/2,1}^2-4\right).
		\end{equation}
		\item[\textup{(ii)}] There are absolute constants $c,C>0$ such that $c n^{1/3}\le A_n\le C n^{1/3}$.
		\item[\textup{(iii)}] There exist $\varepsilon_n>0$, a neighborhood $\mathcal U_n$ of zero in $H_n$ and a smooth function $U_n\colon\mathcal U_n\to\RR$ with $U_n(0)=\Lambda_n$ such that for every sufficiently small ordered $p\in H_n$,
		\begin{equation}\label{eq:fill}
			\{s\mathbf1+p:\Lambda_n-\varepsilon_n\le s\le U_n(p)\}\subseteq\mathcal R_n^{\rm cvx}.
		\end{equation}
		For every integer $m\ge1$ there are $C_{n,m},\delta_{n,m}>0$ such that
		\begin{equation}\label{eq:flat}
			0\le\mathcal S_n(p)-nU_n(p)\le C_{n,m}|p|^m \qquad (p\in H_n\ \text{ordered},\ |p|<\delta_{n,m}).
		\end{equation}
	\end{enumerate}
\end{theorem}

In particular $\delta_{\mathrm{sum}}\ge(A_n-\epsilon)|\Pi r|^2$ for any given $\epsilon>0$, provided $|\Pi r|$ is sufficiently small in terms of $n,\epsilon$. Only the eigenvalues enter this condition. The coefficient $A_n+\epsilon$ would be too large even for smooth strictly convex domains in an arbitrarily small $C^\infty$ neighborhood of the ball.

By~\eqref{eq:fill} and~\eqref{eq:flat} one could take the supremum over smooth strictly convex domains without changing any term of~\eqref{eq:finite-order-frontier}. We make no claim as to convergence or attainment of the supremum for nonzero~$p$. In the plane, if the second ratio is prescribed, one can expand the supremum of the third through the cubic term (Section~\ref{sec:planar}, Remark~\ref{rem:planar}).

\subsection{Power means of the ratios}
The quadratic term in~\eqref{eq:stability} permits an increase in the exponent of the mean. How large an exponent is allowed? Let $q_n^*$ be the supremum of those $q\ge1$ for which
\begin{equation}\label{eq:powers}
	\left(\frac1n\sum_{i=1}^n r_i(\Omega)^q\right)^{1/q}\le\Lambda_n
\end{equation}
whenever $\Omega\subseteq\RR^n$ is nonempty, bounded and open. We shall need the best constant for the spectral term alone, namely
\[
B_n=\inf_{\substack{\Omega\subseteq\RR^n\ \text{nonempty, bounded and open}\\|\Pi r(\Omega)|>0}}\frac{\delta_{\mathrm{sum}}(\Omega)}{|\Pi r(\Omega)|^2}.
\]

\begin{corollary}\label{cor:powers}
	There exist absolute $c,C>0$ such that for all $n\ge2$,
	\[
	1+cn^{1/3}\le q_n^*\le1+2\Lambda_n A_n\le1+Cn^{1/3}.
	\]
	Inequality~\eqref{eq:powers} holds throughout $[1,q_n^*]$. For $1\le q<q_n^*$ equality is equivalent to~\eqref{eq:equality}. Moreover,
	\begin{equation}\label{eq:q-asymptotic}
		q_n^*=1+2B_n+O(n^{-1/3})\qquad(n\to\infty).
	\end{equation}
\end{corollary}

For a given $q>1$ the inequality thus holds in all sufficiently large dimensions, with equality just as in~\eqref{eq:all-dimensional-sum}. For a given $n$, on the other hand, any $q>1+2\Lambda_n A_n$ admits counterexamples among smooth strictly convex domains arbitrarily close to the ball. Since $cn^{1/3}\le B_n\le A_n\le Cn^{1/3}$, we infer from~\eqref{eq:q-asymptotic} that $(q_n^*-1)/(2B_n)\to1$. It remains to determine $B_n$ and to find out how $B_n/A_n$ behaves as $n\to\infty$.

\begin{remark}[Equality and the choice of distance]\label{rem:examples}
	The conditions in Theorem~\ref{thm:all-dimensional}\textup{(ii)} may equally well be stated by requiring that one component $D$ satisfy $D\subseteq B$ and $\operatorname{cap}_{H^1}(B\setminus D)=0$, and that $\lambda_1(G)\ge\lambda_2(D)$ on the remaining components. By $\operatorname{cap}_{H^1}(E)$ we mean the infimum of $\|v\|_{H^1(\RR^n)}^2$ for $v\in H^1(\RR^n)$ such that $v\ge1$ almost everywhere on an open neighborhood of~$E$.
	
	For a connected Lipschitz domain equality characterizes the ball. A punctured ball, however, has the same eigenvalues as the ball itself. To see that a point has capacity zero for $n\ge2$, it suffices, if $n>2$, to rescale a fixed cutoff to a ball of radius $\epsilon$. The square of its $H^1$ norm is then $O_n(\epsilon^{n-2})$. In two dimensions we take the cutoff to be one up to radius $\epsilon^2$, zero beyond radius $\epsilon$ and linear in the logarithm of the radius on the intervening annulus. The energy is $2\pi/|\log\epsilon|$.
	
	One may also add disjoint components as in~\eqref{eq:equality}. Hence, even among sets for which equality holds and $\lambda_1$ is fixed, there is no upper bound on the volume.
\end{remark}

\subsection{Earlier bounds and stability}
Using the coordinate functions, Payne, P\'olya and Weinberger~\cite[Eq.~(7) and Section~13]{PaynePolyaWeinberger1956} obtained $6$ as an upper bound for the sum in the plane. By introducing powers of the first eigenfunction in these tests Brands~\cite[Eqs.~(8), (13)--(20)]{Brands1964} lowered the bound to $3+\sqrt7$. For successive improvements we refer the reader to~\cite{AshbaughBenguria1996,HileProtter1980,Marcellini1980,Yang1991} and to the survey by Ashbaugh~\cite{Ashbaugh1999}. On smooth bounded plane domains the estimate of Chen and Zheng~\cite[Theorem~2.1, Corollary~3.1 and Eq.~(3.2)]{ChenZheng2011} for $\lambda_3/\lambda_1$ as a piecewise defined function of $\lambda_2/\lambda_1$ gives an upper bound less than $5.36$ for the sum. By~\eqref{eq:all-dimensional-sum} the sharp bound is $2\Lambda_2$. As regards the separate question of maximizing $\lambda_3/\lambda_1$ with $\lambda_2/\lambda_1$ prescribed, Theorem~\ref{thm:finite-order-frontier} gives the boundary near the disk.

For a single ratio Ashbaugh and Benguria~\cite{AshbaughBenguria1991,AshbaughBenguria1992} used the first angular eigenfunctions of the ball divided by the ground state. The comparison of the radial integrals by rearrangement of the first eigenfunction goes back to Chiti~\cite[Lemma~2]{Chiti1982ReverseHolder}. For equal $L^2$ norms see~\cite[Eqs.~(2.17)--(2.21) and Appendix~A]{AshbaughBenguria1992}.

The first question of Payne, P\'olya and Weinberger, concerning consecutive ratios in the plane, was answered by Huang, Song, Zhou and Zou~\cite[Theorem~1.2]{HuangSongZhouZou2026PPW} for all indices. Since $r_1\le\bar r$, the sum inequality gives the single-ratio estimate in any dimension, hence also the case $m=1$ of the planar result. A separate argument is needed for $m\ge2$.

In $n$ dimensions, use of the coordinates gives $\sum_i r_i\le n+4$. We recall in this connection the commutator estimate of Levitin and Parnovski~\cite[Eqs.~(4.9)--(4.14)]{LevitinParnovski2002}, according to which $\sum_{i=1}^n\lambda_{m+i}$ is at most $(n+4)\lambda_m$. The coordinate estimate just quoted is the particular case $m=1$, the only one considered here.

By a modification of the proof of Brands, Ashbaugh and Benguria~\cite[Eqs.~(6.2)--(6.14)]{AshbaughBenguria1993MoreBounds} showed that $\sum_i r_i\le n+3+\lambda_1/\lambda_2$. For $1\le i\le n+2$, Cheng and Qi~\cite[Theorems~1.1 and~2.1]{ChengQi2011} obtained $n+3+\lambda_1/\lambda_i$ as an upper bound for the same sum, assuming that $\lambda_2/\lambda_1\ge2-\lambda_1/\lambda_i$. Their proof, for bounded domains with piecewise smooth boundary, uses expansions in eigenfunctions. As a consequence of~\eqref{eq:all-dimensional-sum} and an inequality of Yang, one has in fact strict inequality for each of these indices, with no further condition on $\lambda_2/\lambda_1$ (see Remark~\ref{rem:cheng-qi}).

For the sharp bound there is an additional difficulty. The sum obtained from the Rayleigh principle is in general a weighted one. In~\cite[Theorems~3.1 and~3.5]{AshbaughBenguria1993MoreBounds} Ashbaugh and Benguria assume invariance under a quarter-turn in each coordinate plane and thereby obtain both the orthogonality of the trial functions and the equality of their norms, proving the conjecture in this case. In dimensions two and three Tanaka (see~\cite[Theorems~1.1 and~1.2]{Tanaka2026Sum}) equalizes the masses by an affine substitution and verifies the inequalities by interval estimates, for arbitrary bounded open sets. Theorem~\ref{thm:all-dimensional} includes Tanaka's result and requires no symmetry in the higher dimensions either. We allow the masses to differ, scaling each coordinate according to the given ratios.

We recall also the results for sums of reciprocals of the gaps. Wang and Xia~\cite[Theorem~1.1 and Eqs.~(2.16)--(2.19) of \href{https://arxiv.org/abs/1810.09415v4}{arXiv:1810.09415v4}]{WangXia2021} gave the sharp bound on smooth bounded domains for $n-1$ terms. They center the trial functions, which have a common radial factor, and use Gram--Schmidt orthogonalization to choose the coordinate axes. The passage to $n$ terms is due to Li, Tang and Zhang~\cite[Theorem~1.2, Lemma~5.1 and Remark~5.2]{LiTangZhang2026}, who estimate the trace of the product of the mass matrix with the inverse of the energy matrix.

Both estimates follow from~\eqref{eq:all-dimensional-sum}. Indeed the mean can only decrease if we omit the last few ratios (cf.~\cite[Eqs.~(5.16)--(5.22)]{AshbaughBenguria1993MoreBounds}). On applying Cauchy--Schwarz to the gaps when these are positive, we have, for $1\le k\le n$,
\begin{equation}\label{eq:prefix}
	\frac1k\sum_{i=1}^k r_i\le\Lambda_n,\qquad \sum_{i=1}^k\frac{\lambda_1}{\lambda_{i+1}-\lambda_1}\ge\frac{k}{\Lambda_n-1}.
\end{equation}
Here $1/0=+\infty$. Taking $k=1$ in the first inequality gives the single-ratio estimate, and taking $k=n-1$ and $k=n$ in the second gives the estimates of Wang and Xia and of Li, Tang and Zhang, respectively. In all cases the condition for equality is~\eqref{eq:equality}. For the proof and the comparison of the deficits see Remarks~\ref{rem:consequences} and~\ref{rem:comparison-deficits}.

For bounded convex domains nearly attaining the bound for the single ratio, Melas~\cite[Theorem~3.1]{Melas1992} obtained inclusion between two balls of nearly equal volume. By estimating a negative Sobolev norm of the radial perturbation, Huang, Zhou and Zou~\cite[Theorems~1.1 and~1.2, Corollary~1.3]{HuangZhouZou2026ABI} found the optimal exponent $5/2$ for the Fraenkel asymmetry. To see the distinction between these results and~\eqref{eq:stability}, recall Remark~\ref{rem:examples}. For general open sets the volumes need not be comparable with that of the ball even if equality holds. One can, however, use the ground state to estimate the relative capacity of sets removed from the interior of the ball (Remark~\ref{rem:capacity}).

\subsection{Strategy and organization of the proofs}
In Section~\ref{sec:all-cuts} we make a single choice of cutting planes. The choice is such that the first eigenvalue on either side of the $i$th plane is bounded below by $\lambda_{i+1}$. We choose the normals in the order of decreasing lower bounds. This leaves us free, in the same coordinate system, to multiply by any locally Lipschitz function vanishing on the plane in question. Usually, in applying the Rayleigh principle, a change of trial function would require us to arrange for orthogonality all over again.

For a smooth convex domain of comparison the density need only be estimated in the interior. Indeed, the part coming from the equation for the first eigenfunction has a nonnegative limit from within at the boundary. For the rest we extend by projection onto the nearest point, a procedure which does not increase the gradient terms.

For the sum we take an ellipsoid (Section~\ref{sec:all-comparison}), obtaining the axes from the normalized gaps by a quadratic substitution. We need to bound the density from above by a negative multiple of the variance of the axes. A lowering of the thresholds by a fraction $\varepsilon$ increases the integral by at most $K n^{2/3}\varepsilon$, for some absolute $K$. Hence the power $n^{1/3}$ in~\eqref{eq:stability}. An exact weighted energy identity on the original ball gives the estimate for the first eigenfunction (Section~\ref{sec:all-open-sets}).

The terms of first order in the variations of the axes drop out on account of a radial integral in Section~\ref{sec:radial-construction}. For the coefficients that remain we give bounds, with explicit errors, by integer arithmetic in Appendix~\ref{app:latest-analytic}. The two angular variables may be separated. The final sign verification is then by linear interpolation of polynomials in one variable, using bounds on their second derivatives.

The local problem requires a comparison domain for each small splitting $p$. We use spherical harmonics of degree two to prescribe the splitting to first order. With the higher harmonics and the weights of the trial functions at our disposal, we can arrange that the weighted sum of the squares of the boundary quotients be one to any finite order. The error on the boundary is extended along the normals, so that the eigenfunction quotients themselves are left unchanged. We may then compare with any open set having splitting $p$, however far its boundary may be from a sphere.

The arguments of Sections~\ref{app:local-hessian} and~\ref{sec:boundary} use the cuts, the ball estimate of Lemma~\ref{lem:mass} and the analytic comparisons in Appendix~\ref{app:ball-analysis}. For a range in which stability follows analytically see Remark~\ref{rem:analytic-local}. The optimality assertions are proved in Section~\ref{sec:optimal} and the relation between the two best constants in Section~\ref{sec:powers}.

\section{A common system of cuts}\label{sec:all-cuts}

Fix a nonempty bounded open set $\Omega\subseteq\RR^n$, $n\ge2$, and a nonnegative normalized first eigenfunction $u=u_\Omega$. Complete $u_1=u$ to a real orthonormal eigenbasis $(u_j)_{j\ge1}$ of $L^2(\Omega)$, allowing multiplicity at $\lambda_1$. We impose the $i$ orthogonality conditions on auxiliary functions in Lemma~\ref{lem:one-cut}. They yield a lower bound for the first eigenvalue on either side of each cutting plane. This allows us to use any multiplier vanishing on that plane, even when its product with $u$ is not orthogonal to $u_1,\ldots,u_i$.

Ashbaugh and Benguria~\cite[pp.~1633--1634, Eqs.~(5.14)--(5.15)]{AshbaughBenguria1993MoreBounds} first center the coordinate tests $x_i u$ and then use Borsuk--Ulam successively on spheres of decreasing dimension to choose orthogonal directions. For two planar tests, Huang, Song, Zhou and Zou~\cite[Proposition~2.2]{HuangSongZhouZou2026PPW} choose a common center and two functions in a prescribed subspace of $H_0^1(\Omega)$ using the winding number of a determinant. Here we retain the successive choice of directions and vary the offset together with the normal. This extra parameter allows us to impose $i$ conditions on an auxiliary function supported away from the cutting plane.

\begin{lemma}\label{lem:one-cut}
Let $1\le i\le n$ and let $E$ be an $i$-dimensional linear subspace of $\RR^n$. There is an affine hyperplane with unit normal in $E$ such that each open half-space it bounds meets $\Omega$ either in the empty set or in an open set of first eigenvalue at least $\lambda_{i+1}(\Omega)$.
\end{lemma}

\begin{proof}
\emph{Step 1. Combine tests on the two sides.} If $\lambda_{i+1}=\lambda_1$, domain monotonicity suffices. Otherwise parametrize the cuts by $p=(v,c)$ on the unit sphere $S^i$ of $E\times\RR$, using the sign of $v\cdot x-c$. At the two poles $v=0$ one side contains all of $\Omega$.

Suppose no cut works. At every $p$, including the poles, the Rayleigh principle and density give a nonzero $w\in C_c^\infty(\Omega)$ supported strictly on one side with $\int_\Omega(|\nabla w|^2-\lambda_{i+1}w^2)<0$. For each such test define
\[
    d_w(p)=\min_{x\in\operatorname{supp}w}|v\cdot x-c|.
\]
This function is continuous and even in $p$. It is positive precisely when the support avoids the zero set of $v\cdot x-c$. The open sets $\{d_w>0\}$ cover $S^i$, so finitely many tests $w_1,\ldots,w_m$ suffice. Using these functions as weights, write
\[
    W(p,x)=\operatorname{sgn}(v\cdot x-c)\left(\sum_{k=1}^m d_{w_k}(p)^2w_k(x)^2\right)^{1/2}.
\]
Each test with positive weight vanishes in a neighborhood of the cut. Thus $W(p,\cdot)\in H_0^1(\Omega)$, and the sign factor contributes no gradient. At least one weight is positive, so the chain rule for the Euclidean norm gives
\[
    \int_\Omega (|\nabla_x W|^2-\lambda_{i+1}W^2)
    \le\sum_{k=1}^m d_{w_k}(p)^2\int_\Omega (|\nabla w_k|^2-\lambda_{i+1}w_k^2)<0.
\]

\emph{Step 2. Impose the $i$ conditions.} The map $p\mapsto W(p,\cdot)$ is odd and continuous into $L^2(\Omega)$ by dominated convergence. Indeed $|W|\le(1+\sup_\Omega|x|)\sum_k|w_k|$, a hyperplane has measure zero, and the sign is locally constant on $\Omega$ near each pole. By Borsuk--Ulam~\cite[Corollary~2B.7]{Hatcher2002}, the odd map $p\mapsto(\int_\Omega W(p,x)u_k(x)\,\md x)_{k=1}^i$ from $S^i$ to $\RR^i$ has a zero. There the min--max principle contradicts the strict inequality. Hence a cut works, necessarily with $v\ne0$. Dividing $v,c$ by $|v|$ normalizes the plane.
\end{proof}

\begin{lemma}\label{lem:all-cuts}
There are orthogonal coordinates $z_i=v_i\cdot x-c_i$ such that for $1\le i\le n$ each nonempty set $\Omega\cap\{\pm z_i>0\}$ has first eigenvalue at least $\lambda_{i+1}(\Omega)$. Consequently every locally Lipschitz function $F_i\colon\RR^n\to\RR$ vanishing on $\{z_i=0\}$ satisfies
\begin{equation}\label{eq:all-cut-inequality}
    (\lambda_{i+1}-\lambda_1)\int_\Omega u^2F_i^2 \le \int_\Omega u^2|\nabla F_i|^2.
\end{equation}
\end{lemma}

\begin{proof}
\emph{Step 1. Choose the normals in descending order.} For $i=n,n-1,\ldots,1$ apply Lemma~\ref{lem:one-cut} in the orthogonal complement of the normals already chosen. This space has dimension $i$. The threshold on each side of a plane is independent of the other planes, so the resulting orthogonal coordinates satisfy all $n$ requirements.

\emph{Step 2. Test on each side of a plane.} The restriction of $uF_i$ to either half-space belongs to $H_0^1(\Omega\cap\{\pm z_i>0\})$. In fact multiply it by a Lipschitz cutoff which is zero for $|z_i|\le\epsilon$, one for $|z_i|\ge2\epsilon$ and has derivative bounded by $2/\epsilon$. Approximation of $u$ by functions in $C_c^\infty(\Omega)$ followed by interior mollification gives membership for every cutoff. Since $|F_i|\le C|z_i|$ on $\Omega$, the squared $L^2$ error from differentiating the cutoff is bounded by $C'\int_{|z_i|\le2\epsilon}u^2\to0$. The other terms converge by dominated convergence. Add the Rayleigh inequalities on the two sides and test the equation for $u$ with $uF_i^2\in H_0^1(\Omega)$ to obtain
\[
    \int_\Omega |\nabla(uF_i)|^2-\lambda_1\int_\Omega u^2F_i^2 =\int_\Omega u^2|\nabla F_i|^2,
\]
and hence~\eqref{eq:all-cut-inequality}.
\end{proof}

\subsection{The ground-state identity and projection}
In~\cite[Proposition~3.2]{SongZhang2026}, Song and Zhang express the difference of quadratic forms as an interior square and an exterior term. We separate the integration by parts from the choice of the comparison domain. This will allow us to use ellipsoids for the global bound and small perturbations of a ball for the local bound.

\begin{lemma}\label{lem:weighted-identity}
Let $h\colon\RR^n\to[0,\infty)$ be compactly supported and $C^{1,1}$, and let $Z\colon\RR^n\to\RR^n$ be Lipschitz with $Z=0$ on $\{h=0\}$ and $|Z|^2/h$ bounded. Interpret each quotient as zero on $\{h=0\}$. For $\lambda=\lambda_1(\Omega)$ one has
\begin{equation}\label{eq:weak-base}
    \int_{\RR^n}u^2\left(\lambda h+\tfrac12\Delta h+\operatorname{div}Z+\frac{|Z|^2}{h}\right) =\int_{\RR^n}h|\nabla u-uZ/h|^2 .
\end{equation}
\end{lemma}

\begin{proof}
Testing with $hu\in H_0^1(\Omega)$ gives $\lambda\int hu^2=\int h|\nabla u|^2+\frac12\int\nabla h\cdot\nabla(u^2)$. The zero extension of $u^2$ belongs to $W^{1,1}(\RR^n)$, since smooth approximations of $u$ in $H^1$ have squares converging in $W^{1,1}$. Integration by parts against $\nabla h$ and $Z$ now gives~\eqref{eq:weak-base} by expanding the square. There is no boundary integral on $\partial\Omega$.
\end{proof}

We next show how to obtain the exterior comparison directly from the interior one. It is important to project in the coordinates in which the Dirichlet energy is Euclidean.

\begin{lemma}\label{lem:projection}
Let $K\subseteq\RR^n$ be a bounded smooth convex domain invariant under the coordinate reflections, and let $P_K\colon\RR^n\to\overline K$ be the nearest-point projection. Suppose $h,Z$ are smooth on $\overline K$, with $h>0$ in $K$. Near $\partial K$ assume $h=t^2G$, $Z=tG L$, where $t$ is a smooth defining function positive inside, $G>0$, and $G,L$ are smooth up to the boundary. Extend $h,Z$ by zero. Let $F_i\colon\overline K\to\RR$ be smooth and vanish for $z_i=0$. Extend $F_i$ by $F_i\circ P_K$. For constants $\lambda,\mu_i\in\RR$ define
\begin{equation}\label{eq:comparison-density}
    \mathcal D=\lambda h+\tfrac12\Delta h+\operatorname{div}Z+\frac{|Z|^2}{h} +\sum_i\bigl(|\nabla F_i|^2-\mu_i F_i^2\bigr).
\end{equation}
The extensions satisfy the regularity conditions of Lemmas~\ref{lem:all-cuts} and~\ref{lem:weighted-identity}. If $\mathcal D\le b$ in $K$ for a continuous $b\colon\overline K\to\RR$, then $\mathcal D\le b\circ P_K$ almost everywhere in $\RR^n$.
\end{lemma}

\begin{proof}
\emph{Step 1. Take the interior limit.} Both $h$ and its gradient vanish at $\partial K$, as does $Z$. Thus the zero extensions have the required regularity and no surface measure occurs in~\eqref{eq:comparison-density}. On the interior side the first four terms tend to
\[
    G\bigl(|\nabla t|^2+\nabla t\cdot L+|L|^2\bigr) =G\bigl(|L+\tfrac12\nabla t|^2+\tfrac34|\nabla t|^2\bigr)\ge0 .
\]
It follows that the sum in~\eqref{eq:comparison-density}, evaluated with the interior derivatives, is at most $b$ on the boundary.

\emph{Step 2. Extend along the normals.} Convexity gives $(z-P_Kz)\cdot(y-P_Kz)\le0$ for $y\in\overline K$. Applying this inequality at two points with each projected point as the other's comparison point yields $|P_Kz-P_Kz'|\le|z-z'|$. Uniqueness of the projection implies that it commutes with every coordinate reflection, so the extended $F_i$ still vanish on their respective hyperplanes. Where $P_K$ is differentiable, $\|DP_K\|\le1$ and
\[
    |\nabla(F_i\circ P_K)(z)|\le|\nabla F_i(P_Kz)|.
\]
Here one can use any smooth extension from the interior across the boundary to apply the chain rule. Outside $\overline K$ the projected point lies on $\partial K$, and each potential term is unchanged at that point. The assertion follows by almost everywhere differentiability of Lipschitz maps.
\end{proof}

\subsection{A variant for coupled conditions}
In Lemma~\ref{lem:all-cuts} each cut can be chosen independently of the remaining ones. If the tests depend on the entire frame, Lemma~\ref{lem:flag-zero} allows simultaneous choices under sign conditions on the offsets.

\begin{lemma}\label{lem:flag-zero}
Let $1\le d\le n$, let $\mathcal E$ be a $d$-dimensional subspace of $\mathbb R^n$, and let $L>0$. For an orthonormal frame $(v_1,\ldots,v_d)$ of $\mathcal E$ and offsets $c_i\in[-L,L]$, suppose that continuous real functions $S_{i,k}$, $1\le k\le i\le d$, change sign when $(v_i,c_i)$ is replaced by $(-v_i,-c_i)$ and are unchanged by the other such replacements. Suppose also that $S_{i,1}<0$ on $c_i=L$ and $S_{i,1}>0$ on $c_i=-L$. Then all the functions $S_{i,k}$ vanish at a common frame and offsets.
\end{lemma}

\begin{proof}
\emph{Step 1. A reference section.} On the quotient of $O(d)\times[-L,L]^d$ by the independent sign changes, row $i$ represents a section of $i$ copies of the line spanned by $v_i$. The base and the direct sum of these bundles have dimension and rank $d(d+1)/2$, respectively. For a fixed orthonormal basis $(a_i)$ take the rows $(-c_i,\langle v_i,a_1\rangle,\ldots,\langle v_i,a_{i-1}\rangle)$. Descending induction forces $\RR v_i=\RR a_i$ and $c_i=0$ at a zero. This single zero in the quotient is transverse, since the differentials there are the offset coordinates up to sign and the independent entries of a skew-symmetric infinitesimal rotation.

\emph{Step 2. Count zeros modulo two.} If the given section were nowhere zero, uniform smooth approximation followed by averaging with the prescribed signs would preserve this property and the strict boundary signs by compactness. Join the resulting section to the reference section by linear interpolation, with the time parameter constant near the ends. The first entry in row $i$ stays nonzero on $c_i=\pm L$. In the interior, local frames multiplied by smooth cutoffs span the fibers near possible zeros away from the ends. Sard's theorem applied to their coefficients makes the homotopy transverse by an arbitrarily small perturbation there. Its zero set would be a compact one-dimensional manifold with just one boundary point, which is impossible.
\end{proof}

\section{A bound for the spectral splitting}\label{sec:all-comparison}
Dilate $\Omega$ so that $\lambda_1=a=a_n$. Write $C=a_{n+2}-a_n$, $s=n^{-1/3}$, $\kappa_n=nC/a$, $x_i=r_i-1$ and $T=\sum_i x_i$. We have $\delta_{\mathrm{sum}}=\kappa_n-T$. We first assume $1<r_1<r_n$ and prove
\begin{equation}\label{eq:spread}
    \kappa_n-T\ge c_0 n^{1/3}\sum_i (x_i-T/n)^2
\end{equation}
with an absolute constant $c_0>0$. Section~\ref{sec:all-open-sets} removes the restriction on the ratios. The radial comparison must remain strict when $T$ falls slightly below $\kappa_n$. We make the size of the permitted decrease explicit in terms of the variance of the axes.

\subsection{Restrictions on the spectral data}
Write $R=4/\kappa_n$. When $T>0$ the normalized gaps $d_i^\circ=nx_i/T$ are nonnegative and have mean one. We denote the mean of any list of $n$ numbers by a bar.

\begin{lemma}\label{lem:yang}
We have $T\le4$ and $nx_n\le9$. If $T>0$, then for $b=\max_i d_i^\circ-1$, $V^\circ=\overline{(d^\circ-1)^2}$ and any $R'\ge4/T$,
\begin{equation}\label{eq:yang-shape}
    \frac{b^2}{n-1}\le V^\circ,\qquad (n+4)V^\circ\le -(n+1)b^2+[(n+1)R'+2]b+R'-1.
\end{equation}
\end{lemma}

\begin{proof}
\emph{Step 1. The coordinate tests.} The coordinate argument of Payne, P\'olya and Weinberger~\cite[Section~13]{PaynePolyaWeinberger1956}, in the $n$-dimensional form of~\cite[Eqs.~(6.3)--(6.8)]{AshbaughBenguria1993MoreBounds}, applies in the frame of Lemma~\ref{lem:all-cuts}. For $F_i=z_i$ in~\eqref{eq:all-cut-inequality}, $(\lambda_{i+1}-a)\int z_i^2u^2\le1$. Integrating $\partial_i(z_iu^2)$ after zero extension gives $1=-2\int z_i u\partial_i u$. Cauchy--Schwarz yields $\lambda_{i+1}-a\le4\int|\partial_i u|^2$. Sum over $i$ to get $T\le4$.

\emph{Step 2. The trace inequality.} We use the first Yang inequality in the form stated by Cheng and Yang~\cite[Eq.~(1.7) and Remark~1.1]{ChengYang2007}. The commutator proof below is the trace argument of Harrell and Stubbe~\cite[Theorem~5, Eq.~(12)]{HarrellStubbe1997}, written directly on the Dirichlet form domain. See also the choice of the spectral parameter in~\cite[Eq.~(4.8)]{LevitinParnovski2002}. For real orthonormal eigenfunctions $u_i$, a coordinate $x_\alpha$, and $a_{ij}=\int_\Omega x_\alpha u_i u_j$, the weak equation and Parseval's identity give
\begin{align*}
    \begin{aligned}
        \sum_j(\lambda_j-\lambda_i)a_{ij}^2&=1,\\
        \sum_j(\lambda_j-\lambda_i)^2a_{ij}^2&=4\int_\Omega|\partial_\alpha u_i|^2.
    \end{aligned}
\end{align*}
Indeed, $x_\alpha u_i\in H_0^1(\Omega)$ and its distributional negative Laplacian equals $\lambda_i x_\alpha u_i-2\partial_\alpha u_i$, which belongs to $L^2$. Thus the spectral expansions apply in the form domain and the operator domain, respectively. For $k\ge1$ let $\delta_i=\lambda_{k+1}-\lambda_i$ for $1\le i\le k$. In the sum over $i\le k$ and $j$, the terms
\[
    \delta_i(\lambda_j-\lambda_i)(\lambda_j-\lambda_{k+1})a_{ij}^2
\]
cancel in pairs for $i,j\le k$ and are nonnegative for $j>k$. Sum also over the $n$ coordinates. This proves the first Yang inequality
\begin{equation}\label{eq:yang-commutator}
    n\sum_{i=1}^k(\lambda_{k+1}-\lambda_i)^2 \le4\sum_{i=1}^k(\lambda_{k+1}-\lambda_i)\lambda_i.
\end{equation}
\emph{Step 3. The largest coordinate.} Apply~\eqref{eq:yang-commutator} with $k=n$ and let $m=(T-x_n)/n$ be the mean of $0,x_1,\ldots,x_{n-1}$. With $\xi=(0,x_1,\ldots,x_{n-1})$, dividing by $na^2$ and subtracting the mean gives
\[
    n(x_n-m)^2+(1+4/n)\sum_i(\xi_i-m)^2\le 4(x_n-m)(1+m).
\]
Thus $x_n\le m+4(1+m)/n$, including $x_n=m$, and
\[
    nx_n\le\frac{(1+4/n)T+4}{1+1/n+4/n^2}\le9.
\]
Expanding the same inequality before discarding the variance gives
\[
    (n+4)\sum_{i=1}^n x_i^2+n(n+1)x_n^2-(2n+4)Tx_n-4(n+1)x_n+4T\le0.
\]
For $T>0$ substitution of $x_i=Td_i^\circ/n$ leaves the factor $4/T$ with positive coefficient $(n+1)b+1$ on the right. This proves the upper bound in~\eqref{eq:yang-shape}. The lower bound follows from Cauchy--Schwarz applied to the other $n-1$ deviations, whose sum is $-b$.
\end{proof}

\subsection{The choice of axes}
We split each normalized gap into two factors, up to a common normalization. The factor $j_i$ sets the scale in direction $i$, while $1+c(j_i-1)$ enters the potential. The resulting axes must retain a fixed fraction of the variance of the gaps.

\begin{lemma}\label{lem:quadratic-normalization}
For every positive vector $d^\circ$ of mean one and $0\le c\le1$, there is a unique positive vector $(j_1,\ldots,j_n)$ of mean one such that
\begin{equation}\label{eq:quadratic-normalization}
    d_i^\circ=\frac{j_i(1+c(j_i-1))}{1+cV},\qquad e_i=j_i-1,\qquad V=\frac1n\sum_i e_i^2.
\end{equation}
Writing $V^\circ=\overline{(d^\circ-1)^2}$, we have $V\le V^\circ$ and $e_i^2/(n-1)\le V$ for every $i$. The vector $j$ is constant if and only if $d^\circ$ is constant.
\end{lemma}

\begin{proof}
\emph{Step 1. Normalize the mean.} The map $F_c\colon[0,\infty)\to[0,\infty)$ given by $F_c(q)=q(1+c(q-1))$ is strictly increasing from zero to infinity on $[0,\infty)$. There is therefore a unique $\mu>0$ such that the mean of $F_c^{-1}(\mu d_i^\circ)$ is one. Taking the mean of $F_c(j_i)=\mu d_i^\circ$ gives $\mu=1+cV$.

\emph{Step 2. Compare the variances.} By~\eqref{eq:quadratic-normalization},
$d_i^\circ-j_i=cj_i(e_i-V)/(1+cV)$. Since $\overline{d^\circ-j}=0$, we can replace $e$ by $e-V$ in the mixed term when expanding $V^\circ$. Thus
\[
    V^\circ=V+\frac{2c}{1+cV}\overline{j(e-V)^2}+\overline{(d^\circ-j)^2}\ge V.
\]
Finally, the other $n-1$ deviations have sum $-e_i$, so $\overline{e^2}\ge e_i^2/(n-1)$.
\end{proof}

\subsection{The comparison estimate}
For clarity we isolate the one estimate in the global argument that requires finite computation. It concerns functions on the unit ball. Section~\ref{sec:radial-construction} constructs the functions and proves the reduction to the scalar inequalities of Appendix~\ref{app:latest-analytic}. The coefficient $c$ in~\eqref{eq:quadratic-normalization} and the number $\delta$ are fixed there as functions of $n$ alone.

\begin{lemma}\label{lem:strict-radial-comparison}
There are absolute constants $\eta_0,\eta>0$ with the following property. For $n\ge2$ suppose $d^\circ$ is a positive vector of mean one satisfying~\eqref{eq:yang-shape} with $R'=R+\eta_0s^2$. Form the vector $j$ in~\eqref{eq:quadratic-normalization}. Then $0<j_i<2$ and $V<1$. If $V>0$, put
\[
    \sigma=(1+cV)(1+\delta V),\qquad y_i=\frac{j_i z_i}{\sqrt\sigma},\qquad r=|y|^2.
\]
Then $\sigma>0$. Let $F_i$ and $\mathsf Y$ be the multiplier and vector field in~\eqref{eq:all-physical-field}. On $r<1$ define
\begin{align}\label{eq:all-density}
    \begin{aligned}
        \mathcal R&=a\sigma h+\frac12\sum_i j_i^2\partial_{ii}h+\sum_i j_i\partial_i(h\mathsf Y_i)+h|\mathsf Y|^2,\\
        \mathcal S&=\sum_i\left(|\operatorname{diag}(j)\nabla_yF_i|^2-C(1+\delta V)j_i(1+ce_i)F_i^2\right),\\
        \mathcal N&=s(\mathcal R+\mathcal S),\qquad s=n^{-1/3}.
    \end{aligned}
\end{align}
All derivatives are taken in $y$. The $F_i$ are smooth up to the sphere and vanish on $y_i=0$. For $t=1-r$, the functions $h/t^2$ and $t\mathsf Y$ are smooth on the closed ball, with $h/t^2\ge1/2$. Uniformly over all these dimensions and vectors,
\begin{equation}\label{eq:margin}
    \mathcal N\le-\eta V\qquad(0\le r<1).
\end{equation}
\end{lemma}

The multipliers $P_i$ below contain $j_i^{-1/2}$. When we integrate the comparison, the factor $j_i$ in the corresponding gap cancels this possible singularity in $P_i^2$.

\subsection{Returning to the original eigenvalues}
\begin{proof}[Proof of~\eqref{eq:spread} when $1<r_1<r_n$]
\emph{Step 1. Restrict the sum.} Now $T>0$ and $|\Pi r(\Omega)|^2=T^2V^\circ/n\le x_nT\le36/n$ by Lemma~\ref{lem:yang}. If $4/T>R+\eta_0s^2$, then $\kappa_n-T>4\eta_0s^2/[R(R+\eta_0s^2)]$. Since $R$ is bounded above by Lemma~\ref{lem:ball-root-bounds}, this proves~\eqref{eq:spread} in this range. Suppose henceforth that $4/T\le R+\eta_0s^2$.

Since $r_1>1$, the vector $d^\circ$ is positive. Apply Lemma~\ref{lem:strict-radial-comparison} with $R'=R+\eta_0s^2$, as allowed by~\eqref{eq:yang-shape}. Then $V>0$ by nonconstancy. We also need a reverse variance estimate. Since $F_c(j)-1=(j-1)(1+cj)$ and $0<j_i<2$,~\eqref{eq:quadratic-normalization} gives
\[
    V^\circ =\frac{\overline{|F_c(j)-\overline{F_c(j)}|^2}}{(1+cV)^2} \le\overline{|F_c(j)-1|^2}\le9V .
\]

\emph{Step 2. Compare on an ellipsoid.} Use the coordinates $z$ of Lemma~\ref{lem:all-cuts}. In the ellipsoid $K=\{z:|y(z)|<1\}$ with $y_i=j_i z_i/\sqrt\sigma$, take the weight $\sigma h(y)$, the flux $\sqrt\sigma\,h(y)\mathsf Y(y)$ and the multipliers $P_i(z)=\sqrt\sigma F_i(y)$. In~\eqref{eq:comparison-density} let $\lambda=a$ and $\mu_i=Cd_i^\circ$. By the chain rule the weight and flux terms sum to $\mathcal R$ and the trial terms sum to $\mathcal S$ in~\eqref{eq:all-density}, since $\sigma d_i^\circ=(1+\delta V)j_i(1+ce_i)$. In particular~\eqref{eq:weak-base} gives, with weight and flux extended by zero,
\begin{equation}\label{eq:weak-square-all}
    \int_K u^2\mathcal R\,\md z =\int_K h\,|\sqrt\sigma\nabla_z u-u\mathsf Y|^2\,\md z\ge0 .
\end{equation}
All functions of $y$ are evaluated at $y(z)$. The ellipsoid and these functions satisfy Lemma~\ref{lem:projection} with defining function $1-|y(z)|^2$. Thus the projected multipliers extend the bound $s\mathcal D\le-\eta V$ from~\eqref{eq:margin} to almost every $z\in\RR^n$.

\emph{Step 3. Use the actual thresholds.} The threshold for $P_i$ in~\eqref{eq:all-cut-inequality} is $(\lambda_{i+1}-a)=(T/\kappa_n)Cd_i^\circ$. Integrating the last bound and using~\eqref{eq:weak-square-all} and the cuts yields
\begin{equation}\label{eq:threshold-cost}
    \eta V\le sC\left(1-\frac T{\kappa_n}\right)\sum_i d_i^\circ\int_{\RR^n}u^2P_i^2 .
\end{equation}
Since the left side is positive, $T<\kappa_n$. On $\overline K$,
\[
    \sum_i d_i^\circ P_i^2 =(1+\delta V)\sum_i y_i^2(1+ce_i) f_{j_i}^2\le K_0
\]
for an absolute $K_0$, by~\eqref{eq:all-axis-functions}, $1\le f\le e^{1/2}$ from Lemma~\ref{lem:ball-probability-representation} and boundedness of the coefficients on $0\le s\le4/5$, $0\le j\le2$. The bound persists by projection. Thus~\eqref{eq:threshold-cost} implies
\[
    \frac{\eta}{9}V^\circ\le K_0sC(1-T/\kappa_n).
\]
By Lemma~\ref{lem:ball-root-bounds}, $sC\le K_1/s^2$ and $\inf_n\kappa_n>0$. Hence $\kappa_n-T\ge c_1s^2V^\circ$ for an absolute $c_1>0$. Since $|\Pi r(\Omega)|^2=T^2V^\circ/n$ and $T\le4$, this proves~\eqref{eq:spread}.
\end{proof}

\section{The ground state and equality}\label{sec:all-open-sets}

The original ball multipliers give an estimate that is useful even before we know the sign of $\delta_{\mathrm{sum}}$. In particular it will allow us to study the spectral set near the ball without using the computations in Appendix~\ref{app:latest-analytic}. We keep the frame of Lemma~\ref{lem:all-cuts}.

\subsection{The ball identity}
Scale to $\lambda_1=a=a_n$ and write $B=\{|z|<1\}$, $v=u_B$ and $C=a_{n+2}-a_n$. Normalize the Ashbaugh--Benguria multipliers~\cite[Eqs.~(2.3)--(2.4) and (2.10)--(2.11)]{AshbaughBenguria1992} to have unit length on the sphere. With $p_d$ the radial ground state of the unit ball in dimension $d$, written in squared radius and normalized by $p_d'(1)=-1$, we have
\[
    F(z)=z\,\frac{p_{n+2}(|z|^2)}{p_n(|z|^2)}\quad(z\in B),\qquad F(z)=z/|z|\quad(z\notin B).
\]
This defines a bounded Lipschitz map $F\colon\RR^n\to\RR^n$. Write $M_i=\int_{\RR^n}u^2F_i^2$ and $M=\sum_iM_i$. We have $0<M\le1$ by Lemma~\ref{lem:ball-probability-representation}.

\begin{lemma}\label{lem:mass}
There exists $K_n>0$ depending only on $n$ such that for every normalized nonnegative ground state $u$ and a unit ball $B$ centered at the intersection of the corresponding cuts,
\begin{align}\label{eq:signed}
    \begin{aligned}
        \frac{\|u-v\|_2^2}{K_n}
        &\le \sum_i(\Lambda_n-r_i)M_i
        =M\delta_{\mathrm{ratio}}-\sum_i(r_i-r_1)M_i\\
        &\le \frac Mn\delta_{\mathrm{sum}}+2|\Pi r|\|u-v\|_2 .
    \end{aligned}
\end{align}
In particular, if all ratios coincide, they are at most $\Lambda_n$. Also, for some $\epsilon_n>0$ and $K'_n<\infty$,
\begin{equation}\label{eq:ratio-to-split}
    0\le\delta_{\mathrm{ratio}}\le\epsilon_n\quad\Longrightarrow\quad |\Pi r|\le K'_n\delta_{\mathrm{ratio}} .
\end{equation}
\end{lemma}

\begin{proof}
\emph{Step 1. Keep the error in the ball comparison.} In Proposition~3.2 of Song and Zhang~\cite[Eq.~(3.19)]{SongZhang2026} the ball is the unit ball and the identity holds on $H^1(\RR^n)$. Here the term involving the ground-state energy at $a$ vanishes. To verify the normalization directly, take $h=1-|F|^2$, $Z=h\nabla v/v$ in $B$ and zero outside. By Lemma~\ref{lem:ball-probability-representation}, $h$ is comparable in $B$ to $(1-|z|)^2$ with constants depending only on $n$. The simple zero of $v$ and the smooth interior quotients give precisely the regularity in Lemma~\ref{lem:weighted-identity}. Since $vF_i$ is a Dirichlet eigenfunction at $a+C$, we have $\operatorname{div}(v^2\nabla F_i)=-Cv^2F_i$. Consequently
\[
    \sum_i(|\nabla F_i|^2-CF_i^2) =-\frac{1}{2v^2}\operatorname{div}(v^2\nabla h) =-\left(ah+\tfrac12\Delta h+\operatorname{div}Z+|Z|^2/h\right)
\]
in $B$. Outside, the sum is $(n-1)/|z|^2-C$. Integrating and applying~\eqref{eq:weak-base} yields
\begin{align}\label{eq:ball-energy}
    \begin{aligned}
        D&:=\int_B hv^2|\nabla(u/v)|^2+\int_{\RR^n\setminus B}\left(C-\frac{n-1}{|z|^2}\right)u^2\\
        &=\sum_i\int_{\RR^n}u^2(CF_i^2-|\nabla F_i|^2)
        \le a\sum_i(\Lambda_n-r_i)\int_{\RR^n}u^2F_i^2 .
    \end{aligned}
\end{align}
The inequality follows from~\eqref{eq:all-cut-inequality}. In particular $D\ge0$ since $C>n-1$ by Lemma~\ref{lem:ball-root-bounds}.

\emph{Step 2. Recover the ground state.} We show, allowing $K_n$ to increase by factors depending only on $n$, that
\begin{equation}\label{eq:ground-distance}
    \|u-v\|_2^2\le K_n D.
\end{equation}
Write $t=1-|z|^2$ in $B$. Then $v/t$ extends smoothly and positively to $\overline B$, and $h\ge t^2/2$. Write $w=u/v\in H^1_{\rm loc}(B)$ and let $b$ be its mean on the concentric ball $K=\{z\in B:t>2/(n+6)\}$. Put $Y=w-b$ and $I=\int_B t^2Y^2$. The zero extension of $t^3Y^2$ belongs to $W^{1,1}(\RR^n)$, since it equals $(u-bv)^2$ times the Lipschitz zero extension of $t/(v/t)^2$. We may therefore integrate $\operatorname{div}(z t^3Y^2)$ without any boundary term. Using $z\cdot\nabla t=-2(1-t)$, we find
\[
    6I=(n+6)\int_B t^3Y^2+2\int_B t^3Y\,z\cdot\nabla w.
\]
On $B\setminus K$ the first integral with its coefficient is at most $2I$. On $K$ it is bounded by $K_nD$ by the Poincar\'e inequality, since $hv^2$ has a positive lower bound there. The last term has absolute value at most $I+\int_B t^4|\nabla w|^2\le I+K_nD$. Thus $3I\le K_nD$, and $\int_B |u-bv|^2\le K_nD$ after increasing $K_n$. The exterior term in~\eqref{eq:ball-energy} now gives $\|u-bv\|_2^2\le K_nD$ on $\RR^n$. As $b\ge0$ and $\|u\|_2=\|v\|_2=1$, we have $|b-1|\le\|u-bv\|_2$. This proves~\eqref{eq:ground-distance} after enlarging $K_n$.

\emph{Step 3. Compare the masses.} The first inequality in~\eqref{eq:signed} follows from~\eqref{eq:ball-energy} and~\eqref{eq:ground-distance}, absorbing $a_n$ into $K_n$. The identity follows by subtracting $r_1$. To prove the last inequality subtract $\bar r$ instead. The ball masses $\int v^2F_i^2$ are all equal by rotational invariance. Thus
\[
    \left|\sum_i(\bar r-r_i)M_i\right| \le|\Pi r|\int_{\RR^n}|u^2-v^2|\sum_i F_i^2 \le 2|\Pi r|\|u-v\|_2.
\]
It is important to keep $M$ in front of the signed deficit. When the ratios coincide, $M>0$ gives the assertion. More generally~\eqref{eq:signed} yields $\delta_{\mathrm{ratio}}\ge0$ and $\|u-v\|_2^2\le K_n\delta_{\mathrm{ratio}}$. Since $|M_i-\int v^2F_i^2|\le2\|u-v\|_2$, all $M_i$ are bounded below by half the common positive ball mass when $\delta_{\mathrm{ratio}}$ is sufficiently small in terms of $n$. Now $\sum_i(r_i-r_1)M_i\le M\delta_{\mathrm{ratio}}$ and $|\Pi r|\le\sqrt n\,(r_n-r_1)$ prove~\eqref{eq:ratio-to-split}.
\end{proof}

\subsection{Components and capacity}
\begin{proof}[Proof of Theorem~\ref{thm:all-dimensional}\textup{(i)--(iii)}]
\emph{Step 1. Pass from a component to the full spectrum.} There are at most countably many components, and $H_0^1(\Omega)=\bigoplus_G H_0^1(G)$ as an orthogonal sum for both mass and energy. Indeed a compact set in $\Omega$ meets only finitely many components, since each component it meets contains a ball of a common positive radius. Splitting smooth compactly supported functions and taking closures proves the assertion. A nonzero restriction of a first eigenfunction attains the Rayleigh minimum on its component, with eigenvalue $\lambda_1(\Omega)$. Choose such a component $D$. Its first eigenvalue is simple by connectedness and the strong maximum principle, and $r_i(\Omega)\le r_i(D)$ for all $i$ by min--max.

For $D$, estimate~\eqref{eq:spread} follows from Section~\ref{sec:all-comparison} if the ratios differ and from Lemma~\ref{lem:mass} if they coincide. Decrease $c_0$ to at most $1/18$. Both vectors lie in $[1,1+9/n]^n$ by Lemma~\ref{lem:yang}. On this cube
\[
    \frac{\partial}{\partial r_i}\left(\sum_j r_j+c_0n^{1/3}|\Pi r|^2\right)
    =1+2c_0n^{1/3}(r_i-\bar r)\ge1-n^{-2/3}>0.
\]
Hence the expression in parentheses is at most its value on $D$, which is at most $n\Lambda_n$. This proves~\eqref{eq:spread} and~\eqref{eq:all-dimensional-sum} for $\Omega$.

\emph{Step 2. Estimate any nonnegative ground state.} Apply Lemma~\ref{lem:mass} on $\Omega$ with the prescribed $u$. Since $M\le1$ and $\delta_{\mathrm{sum}}\ge0$,~\eqref{eq:signed} gives
\[
    \frac{\|u-v\|_2^2}{2K_n}\le\frac{\delta_{\mathrm{sum}}}{n}+2K_n|\Pi r|^2\le C_n\delta_{\mathrm{sum}}
\]
by Young's inequality and~\eqref{eq:spread}. Average the two lower bounds for $\delta_{\mathrm{sum}}$ and undo the dilation to obtain~\eqref{eq:stability}. Both the ratios and the distance of the normalized zero extensions are invariant under the common dilation.

\emph{Step 3. Identify the component.} If equality holds,~\eqref{eq:spread} yields $r_i=\Lambda_n$ for all $i$. In particular $\lambda_2>\lambda_1$. Thus only one component $D$ carries the first eigenfunction, and~\eqref{eq:signed} gives $u=v$ after zero extension. Positivity of $u$ in $D$ implies $D\subseteq B$. For $\varphi\in C_c^\infty(B)$, the multiplier $\varphi/v$ extended by zero is smooth, and $u(\varphi/v)=\varphi$ belongs to $H_0^1(D)$. By density $H_0^1(D)=H_0^1(B)$. The direct sum now forces the threshold in~\eqref{eq:equality} on every other component. Conversely~\eqref{eq:equality} preserves the first $n+1$ eigenvalues of the ball, even when another component attains its second eigenvalue. This argument for equality when $r_i=\Lambda_n$ uses only the ball comparison.

\emph{Step 4. Interpret the form domain.} For a connected $\Omega$, if $H_0^1(\Omega)=H_0^1(B)$ then inclusion of the open sets follows by testing with functions supported in $\Omega$. Exhaust $B$ by compact balls $K_j$ in $B$, and take a smooth compactly supported function in $B$ equal to one near $K_j$. Its difference from a $C_c^\infty(\Omega)$ approximant equals one near $K_j\setminus\Omega$ and can have arbitrarily small $H^1$ norm. Taking absolute values and summing such differences of norms below $\epsilon 2^{-j}$ proves $\operatorname{cap}_{H^1}(B\setminus\Omega)=0$. Conversely, truncate the functions in the capacity definition between zero and one. For any $\varphi\in C_c^\infty(B)$, multiplying $\varphi$ by one minus these functions gives $H^1$ functions with compact support in $\Omega$ converging to $\varphi$ in $H^1$. Interior mollification proves the required inclusion in $H_0^1(\Omega)$. A Lipschitz boundary inside $B$ would leave positive measure outside $\Omega$ in $B$, which is impossible.
\end{proof}

\begin{remark}[Consequences of the sum inequality]\label{rem:consequences}
For $1\le k\le n$ the mean of the first $k$ ratios is at most $\bar r\le\Lambda_n$. Thus
\[
    \sum_{i=1}^k\frac1{r_i-1}\ge\frac{k^2}{\sum_{i=1}^k(r_i-1)}\ge\frac{k}{\Lambda_n-1},
\]
with $1/0=+\infty$. For $k<n$, equality of the mean of the first $k$ ratios with $\bar r$ requires all ratios to agree by ordering. For $k=n$, equality in the sum bound already forces this by~\eqref{eq:stability}. This proves both assertions of~\eqref{eq:prefix} with their equality cases.

Since $\delta_{\mathrm{ratio}}=\delta_{\mathrm{sum}}/n-(\Pi r)_1$ and $0\le\delta_{\mathrm{sum}}\le\kappa_n\le4$, we have $\delta_{\mathrm{ratio}}^2\le (8+2/c)n^{-1/3}\delta_{\mathrm{sum}}$, where $c$ is the absolute constant in~\eqref{eq:stability}. If $\delta_{\mathrm{sum}}(\Omega_k)\to0$ at fixed $n$, that estimate also yields $r_i(\Omega_k)\to\Lambda_n$ for every $i$. Choose $z_k$ to be the centers of the matching balls in~\eqref{eq:stability}. After the rescaling in~\eqref{eq:convergence}, the $L^2$ distances tend to zero and the squared gradient norms all equal $a_n$, including the limiting one. Every weakly converging $H^1$ subsequence has the specified $L^2$ limit. Weak compactness and equality of norms therefore imply~\eqref{eq:convergence}.
\end{remark}

\begin{remark}[Weighted energy and capacity]\label{rem:capacity}
Use the matching ball selected by the cuts and scale it to $B=B_1(0)$. Write $v=u_B$, $u=u_\Omega$, and $\rho(z)=1-|z|$ for $z\in B$. For compact $E\subseteq B$ let $\operatorname{Cap}_B(E)$ be the infimum of $\int_B|\nabla\varphi|^2$ over $\varphi\in C_c^\infty(B)$ with $\varphi\ge1$ on a neighborhood of $E$. Then
\begin{align}\label{eq:weighted-capacity}
    \begin{aligned}
        \|u-v\|_2^2+\int_B\rho^2|\nabla(u-v)|^2&\le C_n\delta_{\mathrm{sum}},\\
        \operatorname{Cap}_B(\overline{B_r(0)}\setminus\Omega)&\le
        \frac{C_n}{(1-r)^4}\delta_{\mathrm{sum}}\qquad(0<r<1).
    \end{aligned}
\end{align}
For a matching ball of radius $R$ the first bound is unchanged with the actual boundary distance. The second right side is multiplied by $R^{n-2}$ for the concentric closed ball of radius $rR$.
\end{remark}

\begin{proof}
\emph{Step 1. Estimate the gradient.} The mass comparison in Lemma~\ref{lem:mass}, together with~\eqref{eq:ball-energy} and~\eqref{eq:stability}, gives $D\le C_n\delta_{\mathrm{sum}}$. Use
\[
    \nabla(u-v)=v\nabla(u/v)+(u-v)\nabla v/v .
\]
The first term after multiplication by $\rho$ has squared norm at most $2D$ since $h\ge\rho^2/2$. The second is bounded in $L^2$ by $C_n\|u-v\|_2$, since $v\ge c_n\rho$ and $\nabla v$ is bounded. This proves the first line of~\eqref{eq:weighted-capacity}.

\emph{Step 2. Test the relative capacity.} Choose $\chi\in C_c^\infty(B_{(1+r)/2}(0))$ equal to one near $\overline{B_r(0)}$, with $0\le\chi\le1$ and $|\nabla\chi|\le C/(1-r)$. For $u_j\in C_c^\infty(\Omega)$ converging to $u$ in $H^1$ after zero extension, the functions $\chi(1-u_j/v)$ equal one near $\overline{B_r(0)}\setminus\Omega$. They converge in $H_0^1(B)$ to $\chi(v-u)/v$. Since $\rho\ge(1-r)/2$ on the support of $\chi$, the energy of this limit is bounded by
\[
    \frac{C_n}{(1-r)^4}\left(\|u-v\|_2^2+\int_B\rho^2|\nabla(u-v)|^2\right).
\]
The second line follows. Changing variables in the two integrals yields the stated scaling.
\end{proof}

\begin{remark}[Comparison of deficits]\label{rem:comparison-deficits}
Keep $\lambda_1=a=a_n$, let $C=a_{n+2}-a_n$ and write $d_i=\lambda_{i+1}-a$ in this remark. The reciprocal inequality of Li, Tang and Zhang~\cite[Theorem~1.2 and Remark~5.2]{LiTangZhang2026} has remainder $\mathcal H=\sum_i d_i^{-1}-n/C$. When $d_1>0$, expansion of each reciprocal about $C$ gives the exact identity
\begin{equation}\label{eq:reciprocal-remainder}
    \mathcal H=\frac{a\delta_{\mathrm{sum}}}{C^2}+\sum_i\frac{(d_i-C)^2}{C^2d_i}.
\end{equation}
Indeed $\sum_i(C-d_i)=a\delta_{\mathrm{sum}}$. By~\eqref{eq:stability},
\[
    \sum_i(d_i-C)^2=a^2\bigl(|\Pi r|^2+\delta_{\mathrm{sum}}^2/n\bigr)\le K_n\delta_{\mathrm{sum}}
\]
since $0\le\delta_{\mathrm{sum}}\le4$. Thus for $\delta_{\mathrm{sum}}\le C^2/(4K_n)$ every $d_i\ge C/2$, and~\eqref{eq:reciprocal-remainder} gives $a\delta_{\mathrm{sum}}/C^2\le\mathcal H\le C_n\delta_{\mathrm{sum}}$. The lower bound holds without the smallness assumption, with $\mathcal H=+\infty$ if $d_1=0$. Hence both estimates in~\eqref{eq:weighted-capacity} also hold with $\mathcal H$ in place of $\delta_{\mathrm{sum}}$ at this scale. The variance estimate is needed for the converse comparison.
\end{remark}

\section{The radial construction in all dimensions}\label{sec:radial-construction}

We now construct the functions in Lemma~\ref{lem:strict-radial-comparison}. The same construction works for all $n\ge2$. We start with the quotients on the ball, change the radial factor on each axis and adjust the vector field in the weighted identity. The adjustment cancels the first-order terms in $j_i-1$. The remaining expressions can then be divided by $V$ without losing the estimate as $V\downarrow0$.

\subsection{The parameters and the integral}

\begin{definition}[Ball functions and parameters]\label{def:field}
Write $s=n^{-1/3}$, $a=a_n$, $C=a_{n+2}-a_n$, $r=|y|^2$, and $t=1-r$. In this section $r$ is the squared radius. The functions $p_d$ of Section~\ref{sec:all-open-sets} satisfy $4rp_d''+2dp_d'+a_dp_d=0$, $p_d(1)=0$, $p_d'(1)=-1$. Put $P(t)=p_n(1-t)/t$, $Q(t)=p_{n+2}(1-t)/t$, with the continuous values at zero. Primes denote $r$ derivatives and subscripts $t$ denote $t$ derivatives. Define
\begin{align}\label{eq:all-ball-functions}
    \begin{aligned}
        f&=Q/P,\qquad h=1-rf^2=t^2G,\qquad \ell=P_t/P,\qquad \phi=p_n'/p_n=-1/t-\ell,\\
        A&=h'+2h\phi=tA_0,\qquad B=2A'+4h\phi^2+4r(f')^2+4ff'.
    \end{aligned}
\end{align}
Here $P(0)=Q(0)=1$, $P_t(0)=n/4$ and $Q_t(0)=(n+2)/4$. Appendix~\ref{app:ball-analysis} proves $P>0$ and $G\ge1/2$ on $[0,1]$. In particular $h\phi$ vanishes at $t=0$ and $h\phi^2$ and $A_0$ extend smoothly there.

With $I_0=53/9$, define
\begin{align*}
    \begin{aligned}
        q_s&=\frac{5s-1}{1+3s},&
        c&=s^2\frac{14-3q_s-7q_s^2}{6},\\
        \alpha&=s^2\left(\frac{I_0}{6}-\frac{2-q_s+7q_s^2}{12}\right),&
        \delta&=s^2d_1.
    \end{aligned}
\end{align*}
Let $T_0(x)=1$, $T_1(x)=x$, and $T_{k+1}(x)=2xT_k(x)-T_{k-1}(x)$. Set $d_9=d_{12}=0$, and define $d_i=L_i^{-1}\sum_{k=0}^3b_{ik}T_k(q_s)$ by the following table. We use $c_*=c/s^2$, $\alpha_*=\alpha/s^2$ and $\delta_*=\delta/s^2=d_1$. The entries $d_i$ in the table are scalar coefficients. We reserve $d_i^\circ$ for the normalized spectral data.
\[
    \begin{array}{c|r|rrrr}
 i&L_i&b_{i0}&b_{i1}&b_{i2}&b_{i3}\\\hline
 1&1000&-179&0&193&-118\\
 2&500&1006&-340&-596&291\\
 3&500&-123&-210&298&-149\\
 4&113460&0&-19500&-1500&0\\
 5&113460&-5472&30000&-38304&0\\
 6&113460&53900&-66500&0&12600\\
 7&113460&-14175&30984&2100&4200\\
 8&113460&112536&-72210&14442&-29400\\
 10&113460&-5472&18642&-5472&1824\\
 11&113460&57768&-136500&28884&0
\end{array}
\]
Define the angular correction by
\[
    v_s=\frac{t}{1+80s^2},\qquad \zeta(t)=\frac{1+9(1-v_s)^2(1-7v_s+8v_s^2)^2}{40(1+180s^2)}.
\]
For the remaining radial coefficients put
\begin{align}\label{eq:all-radial-coefficients}
    \begin{aligned}
        T&=\sqrt{s^2+t},&\varrho&=\frac{s^2r}{s^2+t},\\
        m_*&=d_4+\varrho\bigl(d_5+(2\varrho-1)d_6\bigr),&
        y_*&=d_7+\varrho d_8,&o_*&=d_{10}+\varrho d_{11},\\
        \psi&=1+\frac{nt^2G}{4(1+T)^2},&Z&=\psi m_*,\\
        \xi&=\left(\frac1s+\frac{nTtG}{2(1+T)}\right)y_*,&\omega&=\psi o_*.
    \end{aligned}
\end{align}
Here $T$ denotes $\sqrt{s^2+t}$ throughout the construction. The terms $e_i^2Z$, $V\xi$ and $Ve_i\omega$ have orders two, two and three in the deviations. To cancel the linear terms we use
\begin{align}\label{eq:all-single-integral}
    \begin{aligned}
        \Delta_1&=2B+4f'(\alpha-1/2)-C\bigl((1+c)f^2+2(\alpha-1/2)f\bigr),\\
        K&=-r\zeta A+(r\zeta_t-n\zeta/2)h,\\
        \eta_*(t)&=\frac{1}{2t^3P(t)^2}\int_0^t w^2P(w)^2\bigl[\Delta_1-n(K-\zeta h)\bigr](w)\,\md w.
    \end{aligned}
\end{align}
Substitution of $w=tv$ gives a smooth extension with $\eta_*(0)=\Delta_1(0)/6$.
\end{definition}

When all axes equal one the multipliers reduce to the ball quotients in Section~\ref{sec:all-open-sets}. We write their perturbations in powers of $\sqrt j-1$ to avoid division by $j-1$ in the comparison.

\begin{definition}[The multipliers and vector field]

For an axis parameter $j\ge0$, write $u_j=\sqrt j$, $m_j=1+u_j$, and $e=j-1$. Set
\begin{align}\label{eq:all-axis-functions}
    \begin{aligned}
        N_j&=d_2+m_jd_3, & H_j&=1+ce,\\
        f_j&=1+\alpha e+s^2(u_j-1)^2N_j+u_j(f-1), & k_0&=\alpha+(f-1)/2,\\
        g_j&=m_j\alpha+(u_j-1)s^2N_j+f-1, & b_j&=s^2N_j-(f-1)/2.
    \end{aligned}
\end{align}
These expressions are continuous at both $j=0$ and $j=1$, and $f_1=f$.

For the positive axes of Lemma~\ref{lem:quadratic-normalization}, write $q_0=V-\sum_i e_i y_i^2$. With the coefficients of~\eqref{eq:all-radial-coefficients} and~\eqref{eq:all-single-integral}, define the multipliers and the flux by
\begin{align}\label{eq:all-physical-field}
    \begin{aligned}
        W_j&=\xi+e\omega,\qquad L_j=e\eta_*+e^2Z+VW_j,\\
        F_i(y)&=y_i f_{j_i}/\sqrt{j_i},\\
        h\mathsf Y_i(y)&=y_i\left(2j_i h\phi+tL_{j_i}-\tfrac n2\zeta hq_0j_i\right)\qquad(r<1).
    \end{aligned}
\end{align}
\end{definition}

\begin{proof}[Regularity in Lemma~\ref{lem:strict-radial-comparison}]
Each $F_i$ is smooth on the closed ball and vanishes on $y_i=0$. Since $h=t^2G$ with $G\ge1/2$, the field is determined by its flux for $r<1$. In $t\mathsf Y_i$ the only quotients are $t\phi=-1-t\ell$ and $L_{j_i}/G$, both smooth up to the sphere. The exterior extension is made in the original coordinates by Lemma~\ref{lem:projection}.
\end{proof}

\subsection{A scalar formula for the interior comparison}

For the parameters of Definition~\ref{def:field}, the term $tL_{j_i}$ in the flux depends only on the radius and the spectral data. The last term in~\eqref{eq:all-physical-field} also depends on $q_0$, which is common to all directions. We keep the dependence on $q_0$ quadratic until the last step.

\begin{definition}[Coefficients in the comparison]
For a radial function $F$ write $\mathcal DF=-2tF_t-(6+4t\ell)F$. Define
\begin{align}\label{eq:all-differential-coefficients}
    \begin{aligned}
        \Delta_{2,j}&=m_j^2B+4f'(u_j+1/2-m_j^2)f\\
        &\quad+4f'\bigl((j+u_j+1)g_j+b_j\bigr)-C\bigl(H_jg_j^2+2f(b_j+cm_jg_j)\bigr),\\
        \Theta_j&=j\bigl(g_j^2+2fb_j+tm_j^2Z\bigr).
    \end{aligned}
\end{align}
Next put
\begin{align}\label{eq:all-square-coefficients}
    \begin{aligned}
        p_0&=-\zeta(2A_0+ntG/2+\eta_*)+2tG\zeta_t,\\
        s^2F_{2,j}&=-\zeta(A_0+\eta_*+jZ)+tG\zeta_t,\\
        s^2F_{0,j}&=p_0-\zeta rjW_j,\\
        s^2\gamma_j&=-\zeta(2A_0+\eta_*)+2tG\zeta_t-\frac{\zeta^2ntrGj^2}{4}.
    \end{aligned}
\end{align}
Completing the square in $q_0$ will replace the coefficients $R_{k,j}$ by the numerators $N_{k,j}$ below. Define
\begin{align}\label{eq:all-R-coefficients}
    \begin{aligned}
        R_{0,j}={}&A+t\xi+\frac{at^2G(c+\delta)}n+2fk_0+t\eta_*+K\\
        &+\frac rn\left(j\mathcal DW_j-C\delta H_jf_j^2+\frac{2e(\eta_*+eZ)W_j}{G}\right),\\
        R_{1,j}={}&t\omega+\frac{at^2Gc\delta+rW_j^2/G}{n},\\
        R_{2,j}={}&\frac rn\left(\Delta_{2,j}-m_j^2\Delta_1+jm_j^2\mathcal DZ
        +\frac{m_j^2(\eta_*+eZ)^2}{G}\right)+m_j^2r(K+\zeta t^2Gj),\\
        N_{0,j}={}&m_j^2\gamma_j R_{0,j}+\frac{m_j^2s^2rte^2F_{0,j}F_{2,j}}2,\\
        N_{1,j}={}&m_j^2\gamma_j R_{1,j}+\frac{m_j^2s^2tF_{0,j}^2}4,\\
        N_{2,j}={}&\gamma_j R_{2,j}+\frac{m_j^2s^2r^2te^2F_{2,j}^2}4.
    \end{aligned}
\end{align}
For axes $j,l$ with $\gamma_j>0$, define the affine function
\begin{equation}\label{eq:all-homogeneous-comparison}
    \mathcal I_{j,l}(v,w)=\frac{N_{0,j}+vN_{1,j}+wN_{2,j}}{m_j^2\gamma_j}
    +\frac wn\frac{\Theta_j}{m_j^2}
    +\left(1-\frac wn\right)\frac{\Theta_l}{m_l^2}.
\end{equation}
For $L>0$ the expression $Lm_j^2m_l^2\gamma_j\mathcal I_{j,l}(v_0/L,w_0/L)$ simplifies to a linear form in $(L,v_0,w_0)$ which is defined even at $L=0$ or $\gamma_j=0$. For $j=j_i$, $l=j_k$ and $w=e_i^2/V$, the second term in~\eqref{eq:all-homogeneous-comparison} is the contribution of axis $i$ to the trace. Averaging the last term over $k\ne i$ with the weights in Lemma~\ref{lem:two-axis} recovers the rest of the trace.
\end{definition}

\begin{lemma}\label{lem:two-axis}
For $V>0$ and $0<r<1$, write
\[
    \vartheta_i=\frac{y_i^2}{r},\qquad \nu_i=\frac{e_i^2}{nV}.
\]
Both families of weights sum to one, and $\nu_i\le(n-1)/n<1$ by Lemma~\ref{lem:quadratic-normalization}. If $\gamma_{j_i}>0$ for all $i$, then
\begin{equation}\label{eq:two-axis-average}
    \frac{s^2\mathcal N}{V} \le\sum_i\vartheta_i\sum_{k\ne i}\frac{\nu_k}{1-\nu_i} \mathcal I_{j_i,j_k}\left(V,\frac{e_i^2}{V}\right).
\end{equation}
\end{lemma}
\begin{proof}
\emph{Step 1. Separate the radial terms.} Write $\langle X\rangle=\sum_i y_i^2X_i$ and abbreviate the radial contribution from~\eqref{eq:all-ball-functions} and~\eqref{eq:all-axis-functions} by
\[
    \mathcal T_j=j^2(B-4ff')+4j^{3/2}f_j f'-CH_jf_j^2.
\]

First omit the term containing $q_0$ in~\eqref{eq:all-physical-field}, keeping $L_j$ fixed. Since $\partial_kF_i=\delta_{ik} f_{j_i}/\sqrt{j_i}+2y_iy_k f'$ and $2(tL_j)'+4\phi tL_j=\mathcal D L_j$, the resulting value of $\mathcal R+\mathcal S$ is
\begin{align*}
    \begin{aligned}
        &a\sigma h+\sum_i\bigl(j_i^2A+j_i f_{j_i}^2+t j_i L_{j_i}\bigr)\\
        &\qquad+\left\langle \mathcal T_j-C\delta V H_j f_j^2+j\mathcal D L_j+L_j^2/G\right\rangle .
    \end{aligned}
\end{align*}
Here the index $j$ inside the brackets takes the value $j_i$ in the $i$th summand. Restoring the omitted term adds to $(\mathcal R+\mathcal S)/n$ the expression
\begin{align*}
    \begin{aligned}
        &-\tfrac n2\zeta hq_0(1+V)-q_0(\zeta A-\zeta_t h)\langle j^2\rangle
        +\zeta h\langle ej^2\rangle\\
        &\qquad -t\zeta q_0\langle jL_j\rangle+\tfrac n4h\zeta^2q_0^2\langle j^2\rangle .
    \end{aligned}
\end{align*}
The third term comes from $\partial_iq_0=-2e_i y_i$.

\emph{Step 2. Cancel the linear terms.} The identities in~\eqref{eq:all-axis-functions} give $f_j=f+(u_j-1)g_j=f+ek_0+(u_j-1)^2b_j$. Consequently
\begin{align*}
    \begin{aligned}
        \mathcal T_j&=\mathcal T_1+e\Delta_1+(u_j-1)^2\Delta_{2,j},\\
        \frac1n\sum_i (j_i^2A+j_i f_{j_i}^2+t j_iL_{j_i})
        &=(1+V)A+f^2+2fk_0 V+tV(\eta_*+\xi+V\omega)
        +V\sum_k\nu_k\frac{\Theta_{j_k}}{m_{j_k}^2}.
    \end{aligned}
\end{align*}
For $j_i=1$ in every direction, $\mathcal T_1=B-Cf^2$ and the pointwise ball identity of Section~\ref{sec:all-open-sets} reads
\begin{equation}\label{eq:radial-ball-balance}
    rB=Crf^2-ah-n(A+f^2).
\end{equation}
This cancels the constant terms. For the terms of degree one, differentiation of~\eqref{eq:all-single-integral} gives
\begin{equation}\label{eq:angular-compensation-ode}
    \mathcal D\eta_*=-\Delta_1+n(K-\zeta h).
\end{equation}
Indeed $\mathcal DF=-2(t^3P^2F)_t/(t^2P^2)$, so the bounded solution of this equation is unique.

Since $e^2=(u_j-1)^2m_j^2$, applying~\eqref{eq:angular-compensation-ode} in $\langle j\mathcal D(e\eta_*)\rangle$ leaves $(u_j-1)^2(\Delta_{2,j}-m_j^2\Delta_1)$ in the expansion of $\mathcal T_j+j\mathcal D(e\eta_*)-\mathcal T_1$ apart from $nej(K-\zeta h)$. After division by $n$, the latter term combines with $\zeta h\langle ej^2\rangle$ to give $K\langle e\rangle+\langle e^2(K+\zeta hj)\rangle$. Finally use
\begin{align*}
    \begin{aligned}
        \langle e\rangle&=V-q_0,\qquad \langle j^2\rangle=r+2(V-q_0)+\langle e^2\rangle,\\
        \langle jL_j\rangle&=\eta_*(V-q_0)+\langle e^2(\eta_*+jZ)\rangle+V\langle jW_j\rangle .
    \end{aligned}
\end{align*}
Together with the terms containing $q_0$ in Step~1, $K\langle e\rangle$ now contributes $VK+s^2\mathcal Q$ with $\mathcal Q$ as below. Expanding $L_j^2/G$ and using $s^2\mathcal N=(\mathcal R+\mathcal S)/n$ gives
\begin{align}\label{eq:all-pre-square}
    \begin{aligned}
        \frac{s^2\mathcal N}{V}
        ={}&\sum_i\vartheta_i\left(R_{0,j_i}+VR_{1,j_i}
        +\frac{e_i^2R_{2,j_i}}{Vm_{j_i}^2}\right)
        +\sum_k\nu_k\frac{\Theta_{j_k}}{m_{j_k}^2}
        +\frac{s^2\mathcal Q}{V},\\
        \mathcal Q={}&t\sum_i\vartheta_i\left(q_0(VF_{0,j_i}+re_i^2F_{2,j_i})-q_0^2\gamma_{j_i}\right).
    \end{aligned}
\end{align}
\emph{Step 3. Complete the square.} The common quantity $q_0$ in~\eqref{eq:all-pre-square} can be estimated separately in each summand because $\vartheta_i\ge0$. For $\gamma_j>0$ we use
\[
    q_0(VF_{0,j}+re^2F_{2,j})-q_0^2\gamma_j \le\frac{(VF_{0,j}+re^2F_{2,j})^2}{4\gamma_j}.
\]
After division by $V$ and multiplication by $s^2t$, the three terms in the expanded square account for the corrections in $N_{0,j}$, $N_{1,j}$, and $N_{2,j}$ in~\eqref{eq:all-R-coefficients}. Finally, for each fixed $i$, retain the weight $\nu_i=e_i^2/(nV)$ of $\Theta_{j_i}/m_{j_i}^2$ in the trace, and express the rest as an average with weights $\nu_k/(1-\nu_i)$. This is precisely the division of the trace in~\eqref{eq:all-homogeneous-comparison}, proving~\eqref{eq:two-axis-average}.
\end{proof}

\begin{proof}[Completion of the proof of Lemma~\ref{lem:strict-radial-comparison}]
\emph{Step 1. Reduce the comparison to three points.} Assume first that $\gamma_j>0$ on the range of axes under consideration. Fix $j=j_i$ and $l=j_k$ with $k\ne i$ in~\eqref{eq:two-axis-average}. For $n=2$, $V=e_i^2$ and the pair in~\eqref{eq:two-axis-average} is $(e_i^2,1)$. For $3\le n\le124$ write $h_j=e_i^2/(n-1)$ and use $h_j\le V\le V_{\rm f}$ from Lemma~\ref{lem:quadratic-normalization} and~\eqref{eq:latest-variance-bound}. It suffices to bound~\eqref{eq:all-homogeneous-comparison} at
\[
    (h_j,n-1),\qquad (0,e_i^2/V_{\rm f}),\qquad (V_{\rm f},e_i^2/V_{\rm f}).
\]
Indeed, if the coefficient of $w$ is positive and $e_i\ne0$, the function $v\mapsto\mathcal I_{j,l}(v,e_i^2/v)$ is convex on $[h_j,V_{\rm f}]$, so its endpoint values suffice. Otherwise replacing $e_i^2/V$ by $e_i^2/V_{\rm f}$ can only increase the value or leave it unchanged. Affinity in $v$ then gives the last two tests. This also covers a degenerate interval.

\emph{Step 2. Obtain a uniform bound.} Appendix~\ref{app:latest-analytic} verifies the ranges of the axes and the positivity of $\sigma$. It establishes $\gamma_j>0$ by testing polynomials before dividing by this coefficient. In dimensions $2\le n\le124$ the preceding comparisons are strictly negative with a uniform margin for each fixed $n$. In dimensions $n\ge125$ we keep the trace in~\eqref{eq:all-pre-square} separate when completing the square. The appendix then gives $x^5\mathcal N/V<-107\cdot10^{-6}$ with $0<x\le1$. Taking the minimum of the finitely many margins and this last constant proves~\eqref{eq:margin}. Continuity covers the center.
\end{proof}

\section{Variations of a ball}\label{app:local-hessian}

We turn to Theorem~\ref{thm:finite-order-frontier}. Its proof will use the cuts and the ball comparison of Lemma~\ref{lem:mass}, independently of the sign calculation in Appendix~\ref{app:latest-analytic}. On the disk, Wolf and Keller~\cite[Appendix~A, Eqs.~(A5)--(A10)]{WolfKeller1994} expanded the boundary condition in Fourier--Bessel modes to separate the two branches of a double eigenvalue. Baur~\cite[Section~2.3, Eq.~(18)]{Baur2026} studied sums for a prescribed perturbation with area normalization. Our problem requires control of the splitting itself. We use the symmetry classes in Huang, Zhou and Zou~\cite[Section~2.5]{HuangZhouZou2026ABI}. There coordinate reflections separate the angular modes, and permutation symmetry keeps their eigenvalues equal. We retain only the reflections so that each branch can vary separately.

\subsection{The labeled eigenvalues}
\begin{definition}
Fix $n\ge2$. Here write $\nu=n/2-1$, $a=j_{\nu,1}$, $b=j_{\nu+1,1}$, $\alpha=a^2$, $\beta=b^2$, and $\md\sigma=\md S/|\mathbb S^{n-1}|$ on the sphere. Let $\mathcal E$ be the space of smooth real functions on $\mathbb S^{n-1}$ invariant under each coordinate reflection, and $\mathcal E_0$ its mean-zero subspace. For $f\in\mathcal E$ sufficiently small in $C^2$, define
\[
    \Omega_f=\{\rho\omega:\omega\in\mathbb S^{n-1},\ 0\le\rho<1+f(\omega)\}.
\]
Write $v_f\colon\Omega_f\to\RR$ for the normalized positive first eigenfunction. For $1\le i\le n$ let $u_{i,f}\colon\Omega_f\to\RR$ be a real normalized eigenfunction at the lowest eigenvalue in the class of functions odd in coordinate $i$ and even in the others.
\end{definition}

\begin{lemma}\label{lem:parity}
For $f\in\mathcal E$ sufficiently small in $C^2$, $\Omega_f$ is strictly convex and the $n$ labeled eigenvalues of $u_{i,f}$ are simple in their respective classes. Together they form the entire second cluster. Along any smooth finite-dimensional family of such perturbations near zero, the eigenfunctions can be chosen to depend smoothly on the parameters after pullback, in every fixed $C^k$ norm.
\end{lemma}

\begin{proof}
\emph{Step 1. Separate the branches.} The Hessian of $|x|^2/(1+f(x/|x|))^2$ is uniformly positive off the origin. Indeed it is homogeneous of degree zero and uniformly close to $2I$ on the sphere for $\|f\|_{C^2}$ small. The gradient extends continuously by zero at the origin. Thus the restriction to every line is strictly convex, and so is the sublevel set $\Omega_f$. At $f=0$ the eigenvalues of $v_0$ and $u_{i,0}$ are $\alpha$ and $\beta$, respectively. Each is simple in its class and the $n$ latter eigenvalues form the entire second cluster for small $f$. Indeed, min--max after pullback gives continuity in each class and for the full spectrum, and the ball has exactly $n$ eigenvalues equal to $\beta$.

\emph{Step 2. Differentiate on a fixed ball.} Use the diffeomorphism $\rho\omega\mapsto(\rho+\chi(\rho)f(\omega))\omega$ from the unit ball onto $\Omega_f$, with $\chi$ smooth, zero near zero and one near one. In each symmetry class the Dirichlet equation and the squared norm constraint have invertible linearization in the eigenfunction and eigenvalue. Projection on the simple eigenfunction determines the eigenvalue variation, the norm equation determines the corresponding component of the eigenfunction variation, and the shifted Dirichlet operator is invertible on the orthogonal complement. Elliptic boundary regularity gives this inverse from $H^k(B_1)$ to $H^{k+2}(B_1)\cap H_0^1(B_1)$ on that complement for each integer $k\ge0$. The implicit function theorem and Sobolev embedding give the assertion. This also proves smooth dependence on the boundary function in a sufficiently high $C^l$ norm for each prescribed number of derivatives and target norm.
\end{proof}

\begin{definition}
For $f$ as in Lemma~\ref{lem:parity}, let $R(f)\in\RR^n$ be the labeled vector with entries $R_i(f)=\lambda(u_{i,f})/\lambda(v_f)$, and $S(f)=\sum_iR_i(f)$. With $\mathbf n$ the outer unit normal, define $L_i(f)\in\mathcal E$ and $E(f,w)\in\mathcal E$ for $w\in\RR^n$ by
\[
    L_i(f)(\omega)=\left(\frac{\partial_{\mathbf n}u_{i,f}}{\partial_{\mathbf n}v_f}\right)^2((1+f(\omega))\omega),\qquad E(f,w)=\sum_i w_i L_i(f)-1 .
\]
Here each boundary function is regarded as a function of $\omega$. The denominator is nonzero by the Hopf lemma.
\end{definition}

Our two equations are $\Pi R(f)=p$ and $E(f,w)=0$. The first fixes the splitting. Solving the second to high order makes it possible to use the eigenfunction quotients as trial functions on an arbitrary competitor.

\subsection{Linearization at the sphere}
\begin{lemma}\label{lem:variation}
Write $f_\ell$ for the projection onto spherical harmonics of degree $\ell$. If $f\in\mathcal E_0$, then $f_2=\sum_i q_i\omega_i^2$ for a unique $q\in H_n$. Put $w^0=\mathbf1/(n\Lambda_n)$. Then $E(0,w^0)=0$ and
\begin{align}\label{eq:linearized-map}
    \begin{aligned}
        D(\Pi R)(0)f&=-\frac{4\Lambda_n}{n+2}q,\\
        D_fE(0,w^0)f&=\sum_{\ell\ge2} h_\ell f_\ell ,
    \end{aligned}
\end{align}
where the sum uses only even degrees. For $k\ge1$ and $\xi>0$ with $J_{\nu+k}(\xi)\ne0$ write $D_k(\xi)=\xi J_{\nu+k}'(\xi)/J_{\nu+k}(\xi)-\nu$. The multipliers are
\begin{align}\label{eq:hessian-coefficients}
    \begin{aligned}
        h_2&=\frac{2\alpha}n-\frac{2n\beta}{(n+2)^2}-\frac8{n+2},\\
        h_\ell&=2\left(D_\ell(a)-\frac{\ell D_{\ell-1}(b)+(\ell+n-2)D_{\ell+1}(b)}{2\ell+n-2}\right),\qquad \ell\ge4 .
    \end{aligned}
\end{align}
\end{lemma}

\begin{proof}
\emph{Step 1. Differentiate the labeled ratios.} We use Hadamard's formula in the form of El Soufi and Ilias~\cite[Corollary~2.1]{ElSoufiIlias2007}. Its differentiable normalized branches are supplied here by Lemma~\ref{lem:parity}, even at coincidences of two different labels. For a normalized simple eigenfunction $u$ in a fixed class, the derivative $u'$ at fixed interior points under a symmetry-preserving normal speed $\psi$ solves
\[
    (-\Delta-\lambda)u'=\lambda'u,\qquad u'=-\psi\,\partial_{\mathbf n}u\ \text{on the boundary},\qquad \int u'u=0 .
\]
These follow by differentiating the equation, the zero boundary value and the normalization. Integration against $u$ gives $\lambda'=-\int_{\partial\Omega}\psi(\partial_{\mathbf n}u)^2\,\md S$. For dilation of the unit ball by $1+t$ the speed is one and the derivative of the eigenvalue is $-2\lambda$. Hence on the unit ball we find that the normal derivatives of $v_0,u_{i,0}$ are $c_0,c_1\omega_i$, respectively, where $c_0^2=2\alpha/|\mathbb S^{n-1}|$ and $c_1^2=2n\beta/|\mathbb S^{n-1}|$. Thus $L_i(0)=n\Lambda_n\omega_i^2$. Also the first variation of $\lambda(v_f)$ at zero vanishes in every direction in $\mathcal E_0$, and the spherical moments $\int\omega_i^2\omega_j^2\,\md\sigma=(1+2\delta_{ij})/[n(n+2)]$ yield the first line of~\eqref{eq:linearized-map}.

\emph{Step 2. Differentiate the boundary quotients.} For the second line of~\eqref{eq:linearized-map}, take $f=f_\ell$ and differentiate the normal derivatives on the moving sphere. The change in the normal vector contributes zero because the boundary gradient is normal. Evaluation at the moved point contributes $-(n-1)f$ times each original normal derivative by the equation. These terms cancel in the quotient.

The remaining variation for the ground state is $\partial_{\mathbf n}v'=-c_0D_\ell(a)f$. Indeed the radial factor with boundary value one in degree $k$ at frequency $\xi$ is $\rho^{-\nu}J_{\nu+k}(\xi\rho)/J_{\nu+k}(\xi)$. For $u_{i,0}$ the boundary data are $-c_1\omega_i f$. If $P_k$ denotes spherical projection, their only degrees are $\ell-1$ and $\ell+1$. Except in degree one, the same computation gives
\[
    \partial_{\mathbf n}u_i'=-c_1\sum_{k=\ell\pm1}D_k(b)P_k(\omega_i f).
\]
For $\ell=2$ we must replace the degree-one multiplier, since $J_{\nu+1}(b)=0$. Its value for the normalized branch is $2-n/2$. Indeed $P_1(\omega_i f)=d_i\omega_i$, with $d_i=2q_i/(n+2)$ and $\lambda'=-2\beta d_i$ for this labeled branch. The degree-one part of $u_i'$ is precisely
\[
    -d_i\big(\rho\partial_\rho u_{i,0}+(n/2)u_{i,0}\big).
\]
This is the derivative under dilation with speed $d_i$, has the required equation and boundary data, and is orthogonal to $u_{i,0}$. Its normal derivative is $-d_ic_1(2-n/2)\omega_i$.

\emph{Step 3. Sum over the modes.} If $P$ is the homogeneous harmonic extension of $f_\ell$, the decomposition of $x_iP$ into its harmonic part and $|x|^2\partial_iP/(2\ell+n-2)$ gives
\[
    \sum_i\omega_iP_{\ell-1}(\omega_i f_\ell)=\frac{\ell f_\ell}{2\ell+n-2},\qquad \sum_i\omega_iP_{\ell+1}(\omega_i f_\ell)=\frac{(\ell+n-2) f_\ell}{2\ell+n-2}.
\]
Indeed $P_{\ell-1}(\omega_i f_\ell)=\partial_iP/(2\ell+n-2)$ on the sphere, so Euler's identity gives the first formula and subtraction gives the second. Put $\widetilde D_k=D_k(b)$ for $k\ge2$ and $\widetilde D_1=2-n/2$. Differentiating $E$ for $f=f_\ell$ yields
\[
    D_fE(0,w^0)f_\ell=2\left[D_\ell(a)f_\ell-\sum_{k=\ell\pm1}\widetilde D_k\sum_i\omega_iP_k(\omega_i f_\ell)\right].
\]
This gives~\eqref{eq:hessian-coefficients}, using $D_2(a)=\alpha/n-n$ and $D_3(b)=\beta/(n+2)-(n+1)$ from the Bessel recurrences~\cite[Section~10.6(i)]{DLMF}. Harmonic expansions of smooth functions converge in every $C^k$ norm. Thus Lemma~\ref{lem:parity} and the fixed-norm argument in its proof give~\eqref{eq:linearized-map} on $\mathcal E_0$.
\end{proof}

\subsection{Strict positivity and inversion}
The harmonic multipliers of the boundary equation tend to zero at high frequencies. We need its inverse only on smooth data, one order of the expansion at a time.

\begin{lemma}\label{lem:shape-inverse}
The derivative at $(0,w^0)$ of $(f,w)\mapsto(\Pi R(f),E(f,w))$ is a bijection from $\mathcal E_0\times\RR^n$ to $H_n\times\mathcal E$. There are constants $c_n,C_n>0$ depending only on $n$ such that for every even $\ell\ge2$, $c_n/\ell\le h_\ell\le C_n/\ell$.
\end{lemma}

\begin{proof}
\emph{Step 1. Compute the second variation.} The shape derivative formula in a radial direction $\psi\in\mathcal E$ reads
\[
    DS(f)\psi=\int_{\partial\Omega_f}\left(S(f)-\sum_iL_i(f)\right) \frac{(\partial_{\mathbf n}v_f)^2}{\lambda(v_f)}(\mathbf n\cdot\omega)\psi\,\md S .
\]
At zero the parenthesis vanishes and the remaining measure is $2\,\md\sigma$. Only the derivative of the parenthesis contributes. Since $DS(0)=0$, it is $-n\Lambda_n D_fE(0,w^0)$. Hence by~\eqref{eq:linearized-map}, for fixed $f\in\mathcal E_0$,
\begin{equation}\label{eq:ball-hessian}
    S(tf)=n\Lambda_n-n\Lambda_n t^2\sum_{\ell\ge2}h_\ell\|f_\ell\|_{L^2(\md\sigma)}^2+O_f(|t|^3).
\end{equation}
The constant in the remainder may depend on $n$.

\emph{Step 2. Estimate the distance to translated balls.} Let $f(t)$ be a smooth path in $\mathcal E_0$ through zero with nonzero velocity $g$ of pure even degree $\ell\ge2$. We claim that
\begin{equation}\label{eq:transverse}
    \inf_{\lambda_1(B)=\lambda_1(\Omega_{f(t)})}\|v_{f(t)}-u_B\|_2\ge c|t|
\end{equation}
for all sufficiently small $|t|$, with $c>0$ depending on the path and dimension. Write $u_t=v_{f(t)}$ and $v_{R,z}=u_{B_R(z)}$. For every radius $R>0$ and center $z$,
\[
    \|v_{R,0}-v_{R,z}\|_2
    \le\|v_{R,-z}-v_{R,z}\|_2\le 2\|u_t-v_{R,z}\|_2.
\]
Indeed the radial ground state decreases with radius by integration of its radial equation. The integral of the product of two translates is nonincreasing in the distance between their centers. To see this, integrate first over their positive superlevel sets. These are balls, and on lines parallel to the displacement the overlap of two intervals of fixed lengths is nonincreasing in the separation. This proves the first inequality by expansion of the squared norms. The second follows from $u_t(-x)=u_t(x)$. Thus $\|u_t-v_{R,0}\|_2\le3\|u_t-v_{R,z}\|_2$.

At fixed interior points the derivative $v'$ of $u_t$ at zero has degree $\ell$ by the separated equation of Lemma~\ref{lem:variation}. Its boundary data $-c_0g$ are nonzero. Choose a nonnegative smooth radial cutoff $\chi$ supported in an annulus compactly contained in the ball with $\int\chi|v'|^2>0$. The function $\chi v'$ is orthogonal to every centered radial state. Differentiation on this fixed annulus gives
\[
    \int_{\RR^n}(u_t-v_{R,0})\chi v'=t\int_{\RR^n}\chi|v'|^2+o(|t|).
\]
Cauchy--Schwarz and the preceding factor of three prove~\eqref{eq:transverse}.

\emph{Step 3. Prove positivity without the global comparison.} First consider even $\ell\ge4$ and take $g$ to be the restriction of $\operatorname{Re}(x_1+\mathrm i x_2)^\ell$. For $f(t)=tg$, the first line of~\eqref{eq:linearized-map} gives $|\Pi r(\Omega_{tg})|=O_{n,g}(t^2)$. Denote the distance to the matching ball from Lemma~\ref{lem:mass} by $d_t$. By~\eqref{eq:transverse}, $d_t\ge c|t|$. Therefore $2|\Pi r|d_t\le d_t^2/(2K_n)$ for small $|t|$. In~\eqref{eq:signed} we obtain
\[
    \frac{M}{n}\delta_{\mathrm{sum}}(\Omega_{tg})\ge\frac{d_t^2}{2K_n}.
\]
Here $M$ is computed after scaling the matching ball to radius one, which preserves the ratios and the $L^2$ distance. Since $0<M\le1$,~\eqref{eq:ball-hessian} implies $h_\ell>0$. In degree two,~\eqref{eq:hessian-coefficients} gives $h_2=8\Lambda_n A_n/(n+2)>0$ by Lemma~\ref{lem:positiveA} in Appendix~\ref{sec:coefficient}.

\emph{Step 4. Invert the derivative.} For fixed $\xi$ the defining Bessel series gives $\xi J_{\rho+1}(\xi)/J_\rho(\xi)=\xi^2/[2(\rho+1)]+O_\xi(\rho^{-3})$ as $\rho\to\infty$, since the factor after removal of the leading power is $1-\xi^2/[4(\rho+1)]+O_\xi(\rho^{-2})$ and the ratio of successive such factors is $1+O_\xi(\rho^{-2})$. In~\eqref{eq:hessian-coefficients} the weighted mean of the indices $\ell\pm1$ is $\ell+(n-2)/(2\ell+n-2)$. Hence
\[
    h_\ell=\frac{\beta-\alpha-(n-2)}{\ell}+O_n(\ell^{-2}).
\]
The numerator is positive by Lemma~\ref{lem:ball-root-bounds}. Therefore division by $h_\ell$ in degrees $\ell\ge4$ preserves smoothness, by the rapid decay of the harmonic coefficients of a smooth function.

For prescribed data, Lemma~\ref{lem:variation} determines the linearized system. The first line of~\eqref{eq:linearized-map} determines $f_2$. Its second line then determines the terms of degree at least four. The remaining constant and quadratic terms are uniquely matched by $n\Lambda_n\sum_i\dot w_i\omega_i^2$. We use this inverse only for successive Taylor coefficients.
\end{proof}

\begin{remark}[Location of the matching center]
For the path in~\eqref{eq:transverse}, write $u_t=v_{f(t)}$ and $v_{R,z}=u_{B_R(z)}$. The matching radius is $R=1+O_f(t^2)$ since $\lambda(v_{f(t)})$ has zero first variation. For small $|t|$ the supports are disjoint if $|z|\ge4$. Otherwise they lie in $B_6(0)$ and their squared densities have centers $0,z$, respectively. Hence
\[
    |z|=\left|\int_{\RR^n}x(v_{R,z}^2-u_t^2)\,\md x\right|\le12\|u_t-v_{R,z}\|_2.
\]
Integrating along segments, passing to $H^1$ functions by approximation and using radial symmetry, we obtain
\[
    \|v_{R,z}-v_{R,0}\|_2\le\|z\cdot\nabla v_{R,0}\|_2=\sqrt{\alpha/n}\,|z|/R.
\]
\end{remark}

\section{The upper boundary at a prescribed splitting}\label{sec:boundary}

We first match the splitting exactly in a smooth family of domains. The weighted sum of the squared eigenfunction quotients on the boundary then equals one up to every finite order. We absorb this boundary error into the scalar weight of Lemma~\ref{lem:weighted-identity}, keeping the equations for the quotients unchanged.

\subsection{A smooth family with exact splitting}
\begin{proof}[Proof of the realization assertions in Theorem~\ref{thm:finite-order-frontier}]
\emph{Step 1. Solve the equations one order at a time.} Construct homogeneous polynomials $(f_j,w_j)$ of order $j$ in $p\in H_n$, with values in $\mathcal E_0\times\RR^n$, recursively. Starting at $(0,w^0)$, insert the polynomials through order $j-1$ into $(\Pi R(f)-p,E(f,w))$. Apply the inverse in Lemma~\ref{lem:shape-inverse} to the negative of the coefficient of order $j$. This defines $(f_j,w_j)$ and annihilates that coefficient without changing the preceding ones. At each step the calculation takes place in a finite-dimensional family of smooth graphs. By the first line of~\eqref{eq:linearized-map} and the fourth moments of the sphere,
\[
    f_1(p,\omega)=-\frac{n+2}{4\Lambda_n}\sum_i p_i\omega_i^2,\qquad \|f_1(p,\cdot)\|_{L^2(\md\sigma)}^2=\frac{n+2}{8n\Lambda_n^2}|p|^2 .
\]

\emph{Step 2. Realize a common Taylor expansion.} We use Borel's cutoff construction. Choose a smooth radial cutoff on $H_n$, equal to one near zero and zero outside the unit ball. Multiply the $j$th pair by this cutoff at $p/\rho_j$, choosing $0<\rho_j<2^{-j}$ so that all joint derivatives of order at most $\lfloor j/2\rfloor$ in $p$ and in the spherical variables are bounded by $2^{-j}$. This is possible because every such derivative with $k$ differentiations in $p$ is bounded by $C_j\rho_j^{j-k}$ by homogeneity. For each fixed $k$ the series of derivatives through order $k$ converge uniformly, since the bound applies for $j\ge2k$. Adding $w^0$ to the second sum yields smooth functions $f(p),w(p)$ with the prescribed Taylor coefficients. Thus $\Pi R(f(p))-p$ and $E(f(p),w(p))$ have all derivatives zero at the origin, the latter in every fixed $C^k$ norm.

\emph{Step 3. Use the splitting as a parameter.} Let $G(\omega)=\sum_i\omega_i^4-3/(n+2)$, the restriction of the nonzero harmonic polynomial $\sum_i x_i^4-3|x|^4/(n+2)$. The extra direction $G$ will allow us to vary the mean. Consider the smooth map on a neighborhood of zero in $H_n\times\RR$ given by
\[
    (q,\tau)\longmapsto\bigl(\Pi R(f(q)+\tau G),\tau\bigr).
\]
Its derivative at zero is the identity by Step~2 and~\eqref{eq:linearized-map}, since $G$ has degree four. Write the local inverse as $(p,\tau)\mapsto(q(p,\tau),\tau)$ and put $f_{p,\tau}=f(q(p,\tau))+\tau G$. Then $\Pi R(f_{p,\tau})=p$. At $\tau=0$ the difference $q(p,0)-p$ equals $q-\Pi R(f(q))$ at $q=q(p,0)$, so all its derivatives at zero vanish. Thus $f_p=f_{p,0}$ and the reparametrized weights $w_p=w(q(p,0))$ have the Taylor coefficients from Step~1. For every fixed integer $m\ge2$,
\begin{equation}\label{eq:flat-wall}
    \Pi R(f_p)=p,\qquad \|E(f_p,w_p)\|_{C^3(\mathbb S^{n-1})}\le C_{n,m}|p|^{m+1}.
\end{equation}
All choices of cutoffs can be fixed in terms of $n$ alone. Shrinking the neighborhood keeps every weight positive. The function $U_n(p)=S(f_p)/n$ is smooth, and for ordered $p$ the labeled ratios are in their spectral order. Since $DS(0)=0$, the quadratic term depends only on $f_1$. By~\eqref{eq:ball-hessian} and~\eqref{eq:hessian-coefficients},
\begin{equation}\label{eq:smooth-mean}
    nU_n(p)=n\Lambda_n-A_n|p|^2+O_n(|p|^3),\qquad A_n=\frac{n+2}{8\Lambda_n}h_2 .
\end{equation}
The coefficient agrees with~\eqref{eq:An} by~\eqref{eq:hessian-coefficients}, and Lemma~\ref{lem:positiveA} gives its dimension dependence. The construction commutes with permutations of the axes. Indeed the equations commute with simultaneous permutation of the labels, coordinates and entries of $p,w$. The linear inverse is unique, the cutoffs are radial, $G$ is permutation invariant, and the local inverse is unique. In particular $U_n$ is symmetric.

\emph{Step 4. Realize an interval of means.} Permutation symmetry gives $\Pi R(\tau G)=0$, so $q(0,\tau)=0$. Since $h_4>0$,~\eqref{eq:ball-hessian} applied to $\tau G$ implies $S(f_{0,\tau})/n<\Lambda_n$ for all sufficiently small $\tau>0$. Fix one such $\tau_0$. By continuity there is $\varepsilon_n>0$ with $S(f_{p,\tau_0})/n<\Lambda_n-\varepsilon_n<U_n(p)$ near zero. The path $0\le\tau\le\tau_0$ preserves the splitting and realizes every intermediate mean, proving~\eqref{eq:fill}.
\end{proof}

\subsection{Comparison with an arbitrary competitor}
\begin{proof}[Upper estimate and completion of Theorem~\ref{thm:finite-order-frontier}]
\emph{Step 1. Extend the boundary error.} Fix $m\ge2$ and a small ordered $p\in H_n$. Scale $\Omega_{f_p}$ and the competing open set $\Omega$ with $\Pi r(\Omega)=p$ so that both first eigenvalues equal one. Denote the scaled comparison domain by $A$, its normalized eigenfunctions by $v,u_i$ and its labeled ratios by $r_i^*=U_n(p)+p_i$. Write $F_i=\sqrt{(w_p)_i}\,u_i/v$ and $e=|p|^{m+1}$.

The boundaries depend smoothly on $p$ and are close to a sphere in every fixed $C^k$ norm. Thus we can use normal coordinates in a tube of uniform width along $\partial A$. Division of $u_i,v$ by the inward distance $t$ gives smooth functions up to the boundary, with $v/t$ bounded below by a positive constant. On $\partial A$ we have $\partial_{\mathbf n}F_i=0$. Indeed, the equation and zero boundary values make the second normal derivative of each eigenfunction equal to minus the sum of the principal curvatures times its first normal derivative. The linear terms therefore cancel in the quotient.

The boundary values of $|F|^2-1$ are $O_{n,m}(e)$ in $C^3$ by~\eqref{eq:flat-wall}, since the quotients are unchanged by scaling. Extend these values constantly along inward normals and multiply by a smooth cutoff in $t$ equal to one near zero and supported in the tube. The resulting function $b$ satisfies $\|b\|_{C^3(\overline A)}\le C_{n,m}e$. By continuity from the ball we can fix the tube so that $|F|\ge1/2$ throughout for all small $p$.

\emph{Step 2. Correct the weight.} Put $h=1-|F|^2+b$ and $Z=h\nabla v/v$ on $A$. By construction $h=\partial_{\mathbf n}h=0$ on $\partial A$. For $p=0$, after scaling to radius one, $F$ agrees up to signs with the vector of Section~\ref{sec:all-open-sets}. Hence $h>0$ in the ball and the inward second normal derivative of $h$ is positive on the sphere by Lemma~\ref{lem:ball-probability-representation}. In the tube, using the inward normal distance $t$ and Taylor's formula gives $h=t^2G$ with $G$ smooth and bounded below by a positive constant for all small $p$. Outside the tube in $A$, positivity follows by compactness. Since $v/t$ is smooth and positive up to the boundary, $Z=tG(t\nabla v/v)$ has the form required in Lemma~\ref{lem:projection}.

Place $A$ in the frame of Lemma~\ref{lem:all-cuts} for $\Omega$, centered at the intersection of the cutting planes. Each $F_i$ vanishes on $z_i=0$ by parity. In~\eqref{eq:comparison-density} take $\lambda=1$ and $\mu_i=r_i(\Omega)-1$. The equations for $v,u_i$ give
\begin{align*}
    \begin{aligned}
        h+\tfrac12\Delta h+\operatorname{div}Z+|Z|^2/h
            &=\frac{1}{2v^2}\operatorname{div}(v^2\nabla h),\\
        \operatorname{div}(v^2\nabla F_i)&=-(r_i^*-1)v^2F_i .
    \end{aligned}
\end{align*}
Expanding $\nabla h=\nabla b-2\sum_i F_i\nabla F_i$ cancels the gradient squares of the multipliers. Since $r_i^*-r_i(\Omega)=U_n(p)-\bar r(\Omega)$ for every $i$, we obtain
\begin{equation}\label{eq:local-comparison-density}
    \mathcal D=(U_n(p)-\bar r(\Omega))|F|^2+\frac{1}{2v^2}\operatorname{div}(v^2\nabla b).
\end{equation}
The last term is $\Delta b/2+\nabla\log v\cdot\nabla b$. Near $\partial A$ we have $\nabla\log v=\nabla t/t+\nabla\log(v/t)$ and $\nabla t\cdot\nabla b=0$. Farther inside, $v$ is bounded below uniformly on the transition region. The error is therefore bounded in absolute value by $C_{n,m}e$ and is supported where $|F|\ge1/2$.

\emph{Step 3. Extend to all competitors.} If $\bar r(\Omega)>U_n(p)+4C_{n,m} e$,~\eqref{eq:local-comparison-density} is bounded above by $-c|F|^2$ for some $c>0$. Lemma~\ref{lem:projection} carries the bound to $\RR^n$ with the projected $F$. Outside $A$ the projected vector has length at least $1/2$, by the bound on the tube. It is nonzero almost everywhere in $A$, since each nontrivial eigenfunction is real analytic on the connected open set $A$, with zero set of measure zero. Integrating against $u_\Omega^2$ contradicts~\eqref{eq:weak-base} and~\eqref{eq:all-cut-inequality}. This includes disconnected competitors.

The family $\Omega_{f_p}$ attains the sum $nU_n(p)$, so $0\le\mathcal S_n(p)-nU_n(p)\le 4nC_{n,m}|p|^{m+1}$ for all sufficiently small ordered $p$. The bounds are uniform because the parameter maps are smooth on a neighborhood of the closed parameter ball after its radius is reduced. This proves~\eqref{eq:flat} at every order. Taylor's formula for $nU_n$ and~\eqref{eq:smooth-mean} yield~\eqref{eq:finite-order-frontier} with $P_{n,j}(p)=nD^jU_n(0)[p,\ldots,p]/j!$.
\end{proof}

\begin{proof}[Alternative boundary normalization in~\eqref{eq:local-comparison-density}]
One may instead impose unit length on the boundary. With $l=(1+b)^{-1/2}$, use $lF$, the weight $h/(1+b)=1-|lF|^2$ and the flux $Z/(1+b)$. The product rule in~\eqref{eq:comparison-density} gives
\[
    \mathcal D=(U_n(p)-\bar r(\Omega))|lF|^2
      -\frac{l}{v^2}\operatorname{div}(v^2|F|^2\nabla l).
\]
Indeed the extra term is $-\sum_i lF_i\sqrt{(w_p)_i}(u_i\Delta l+2\nabla l\cdot\nabla u_i)/v$. It is $O_{n,m}(e)$ on the same tube because $\|l-1\|_{C^3}\le C_{n,m}e$ and $\nabla t\cdot\nabla l=0$ near $\partial A$.
\end{proof}

\subsection{The planar boundary}\label{sec:planar}
Levitin and Yagudin~\cite[Eq.~(1.3) and Sections~2.2--3]{LevitinYagudin2003} asked how large $\lambda_3/\lambda_1$ can be at a prescribed $\lambda_2/\lambda_1$ and studied the question numerically. Here the symmetry of the realizing family determines one further term when the second ratio is close to its disk value.

\begin{remark}[The third ratio at a fixed second ratio]\label{rem:planar}
For $n=2$ write $\Lambda=\Lambda_2$ and $h_*=j_{0,1}^2-2-j_{1,1}^2/4$. Let $\mathcal F(t)$ be the supremum of $\lambda_3/\lambda_1$ over nonempty bounded open sets in the plane with $\delta_{\mathrm{ratio}}=t$. For $t\downarrow0$,
\[
    \mathcal F(t)=\Lambda+t-\frac{h_*}{\Lambda}t^2+\frac{h_*^2}{\Lambda^2}t^3+O(t^4).
\]
The expansion is unchanged for smooth connected domains or smooth strictly convex domains.
\end{remark}

\begin{proof}
\emph{Step 1. Bound the splitting.} Put $s=(r_2-r_1)/2$. Estimate~\eqref{eq:ratio-to-split} gives $s=O(t)$ uniformly. By permutation invariance $U_2(-s,s)$ is even, so~\eqref{eq:smooth-mean} gives $U_2(-s,s)=\Lambda-A_2s^2+O(s^4)$. As $\bar r=\Lambda-t+s$,~\eqref{eq:flat} with $m=4$ implies $s+A_2s^2\le t+O(t^4)$. Inverting the increasing function $s\mapsto s+A_2s^2$ yields $s\le t-A_2t^2+2A_2^2t^3+O(t^4)$.

\emph{Step 2. Match the prescribed ratio.} The equation $\Lambda-U_2(-s,s)+s=t$ has a smooth local inverse with derivative one at zero. For small positive $t$ it gives $s=t-A_2t^2+2A_2^2t^3+O(t^4)$, realized in the strictly convex class by~\eqref{eq:fill}. Use $r_2=\Lambda-t+2s$ and $2A_2=h_*/\Lambda$ from~\eqref{eq:An}.
\end{proof}

\subsection{Optimality in Theorem~\ref{thm:all-dimensional}}\label{sec:optimal}
\begin{proof}[Proof of Theorem~\ref{thm:all-dimensional}\textup{(iv)}]
Fix a nonzero ordered $v\in H_n$. The path of strictly convex domains with graphs $f_{tv}$ and $t\downarrow0$ converges to the ball in $C^\infty$. It has $\Pi r=tv$ and, by~\eqref{eq:smooth-mean}, $\delta_{\mathrm{sum}}=A_n|v|^2t^2+O_{n,v}(t^3)$. Hence any coefficient of $|\Pi r|^2$ is at most $A_n$, and no smaller positive exponent can hold. Since the velocity $f_1(v,\cdot)$ is a nonzero spherical harmonic of degree two,~\eqref{eq:transverse} bounds the distance to every matching ball from below by $c_{n,v}t$. The same path therefore excludes every power below two for the ground-state distance.
\end{proof}

\begin{remark}[Local stability without finite computation]\label{rem:analytic-local}
For every fixed $n$ there are $\epsilon_n,c_n>0$ such that $\delta_{\mathrm{ratio}}(\Omega)\le\epsilon_n$ implies, with the ball from Lemma~\ref{lem:mass},
\[
    \delta_{\mathrm{sum}}(\Omega)\ge \frac{A_n}{2}|\Pi r|^2+c_n\|u_\Omega-u_B\|_2^2 .
\]
Indeed~\eqref{eq:ratio-to-split} puts $p=\Pi r$ in the range where~\eqref{eq:finite-order-frontier} implies $\delta_{\mathrm{sum}}\ge(3A_n/4)|p|^2$. Now~\eqref{eq:signed} and Young's inequality give $\|u_\Omega-u_B\|_2^2\le K'_n\delta_{\mathrm{sum}}$. Take two thirds of the spectral estimate and one third of this last lower bound for $\delta_{\mathrm{sum}}$. This argument, including the estimate of $A_n$ in Appendix~\ref{app:ball-analysis}, does not use Lemma~\ref{lem:strict-radial-comparison}.
\end{remark}

\section{Power means}\label{sec:powers}
\begin{proof}[Proof of Corollary~\ref{cor:powers}]
\emph{Step 1. Obtain the local obstruction.} The global estimate and~\eqref{eq:smooth-mean} imply $c_0 n^{1/3}\le B_n\le A_n\le C n^{1/3}$. For fixed $n,q$ the family $p=tv$ from Section~\ref{sec:optimal} satisfies
\[
    \sum_i r_i^q-n\Lambda_n^q =q\Lambda_n^{q-2}\left(\frac{q-1}{2}-\Lambda_n A_n\right)|v|^2t^2+O_{n,q,v}(t^3).
\]
Consequently $q_n^*\le1+2\Lambda_n A_n$, and every larger exponent fails arbitrarily close to the ball. The power mean is continuous and nondecreasing in $q$, strictly increasing for a nonconstant vector. Thus the exponents for which~\eqref{eq:powers} holds on every open set form the closed interval $[1,q_n^*]$. Equality below its right endpoint requires a constant vector and hence exactly~\eqref{eq:equality}.

\emph{Step 2. Compare with the global coefficient.} For all the competing open sets, $1\le r_i\le1+9/n$ by Lemma~\ref{lem:yang}. Also $1\le\bar r\le\Lambda_n\le1+4/n$. A constant vector satisfies~\eqref{eq:powers} for every $q$, so assume $|\Pi r|>0$. Taylor's theorem about $\bar r$ and the mean value theorem show that
\begin{align}\label{eq:power-taylor}
    \begin{aligned}
        \sum_i r_i^q-n\bar r^q&=\tfrac12q(q-1)\sum_i \xi_i^{q-2}(r_i-\bar r)^2,\\
        n\Lambda_n^q-n\bar r^q&=q\zeta^{q-1}\delta_{\mathrm{sum}} ,
    \end{aligned}
\end{align}
where $\xi_i,\zeta\in[1,1+9/n]$. For $1\le q\le2$ we have $\xi_i^{q-2}\le1\le\zeta^{q-1}$, so $q_n^*\ge1+\min(1,2B_n)>1$.

For a two-sided comparison let $Q=1+2\Lambda_n A_n$ and $H=(1+9/n)^{\max(1,Q-1)}$. For $1\le q\le Q$,
\[
    H^{-1}\le\xi_i^{q-2}/\zeta^{q-1}\le H.
\]
For $q\le2$ the two exponents $q-2$ and $1-q$ are nonpositive and sum to $-1$. For $q>2$ their signs are opposite and their absolute values are at most $Q-1$. For $q=1+2B_n/H\le Q$, insert $\xi_i^{q-2}\le H\zeta^{q-1}$ in~\eqref{eq:power-taylor} and use $B_n|\Pi r|^2\le\delta_{\mathrm{sum}}$ to obtain~\eqref{eq:powers}. At $q=q_n^*$, substituting $\xi_i^{q-2}\ge\zeta^{q-1}/H$ in~\eqref{eq:power-taylor} gives $(q_n^*-1)|\Pi r|^2\le2H\delta_{\mathrm{sum}}$ on every competitor. Taking the infimum yields
\[
    2B_n/H\le q_n^*-1\le 2HB_n .
\]
Since $Q=O(n^{1/3})$ and $\log(1+9/n)\le9/n$, we have $H=1+O(n^{-2/3})$. The bounds for $B_n$ now imply both the claimed order of growth and~\eqref{eq:q-asymptotic}.
\end{proof}
\appendix
\section{Estimates on the ball}\label{app:ball-analysis}

Only a coarse estimate of the first zero is needed for the dimension dependence. The comparison of two successive orders can be obtained directly from the first angular mode.

\begin{lemma}\label{lem:ball-root-bounds}
For $n\ge2$ we have $n-1<a_{n+2}-a_n\le 4a_n/n$ and $a_n=n^2/4+O(n^{4/3})$ with an absolute implied constant. In particular $\inf_{n\ge2}\kappa_n>0$ and $a_{n+2}-a_n=n+O(n^{1/3})$.
\end{lemma}

\begin{proof}
\emph{Step 1. Use the first angular mode.} In a first angular eigenfunction on the unit ball, the radial factor alone has Rayleigh quotient at least $a_n$. Its angular energy adds the weighted average of $(n-1)/\rho^2$ over $0<\rho<1$, strictly greater than $n-1$. For the upper bound test in each coordinate direction with $x_i u_B$. Symmetry gives orthogonality to $u_B$, and the quotient after subtracting $a_n$ is $n/\int_B|x|^2u_B^2$. Integration of $\operatorname{div}(x u_B^2)$ and Cauchy--Schwarz show that $n^2\le4a_n\int_B|x|^2u_B^2<4a_n$.

\emph{Step 2. Test in a thin annulus.} Take $d=n^{-2/3}$. In the annulus $1-d<\rho<1$ use the radial test $\rho^{-(n-1)/2}\sin(\pi(1-\rho)/d)$ extended by zero elsewhere. Conjugating the radial operator by $\rho^{(n-1)/2}$ adds the potential $(n-1)(n-3)/(4\rho^2)$. Hence
\[
    a_n\le\pi^2/d^2+\frac{n^2}{4(1-d)^2}=\frac{n^2}{4}+O(n^{4/3}).
\]
The assertions follow by substitution.
\end{proof}

\begin{lemma}\label{lem:ball-probability-representation}
In the notation of~\eqref{eq:all-ball-functions}, $P,Q$ are positive and nondecreasing on $[0,1]$. We have $0\le\partial_t\log f^2\le1$, $1\le f^2\le e^t$ and $h=t^2G$ with $G$ smooth and $G\ge1/2$.
\end{lemma}

\begin{proof}
\emph{Step 1. Normalize the Bessel product.} In~\cite[Theorem~3.1 and the proof of Lemma~3.2]{AshbaughBenguria1992}, Ashbaugh and Benguria compare the zeros of adjacent orders after scaling the first zero to one, and use the product to study their quotient. Their second proof~\cite[Eq.~(1.2) and Theorem~2.5]{AshbaughBenguriaSecondProof1992} uses a Riccati equation for the logarithmic derivative of the angular quotient. We use the product because it also yields the moments needed below. Write $a_{d,k}=j_{d/2-1,k}^2$ and $\nu_{d,k}=a_d/(a_{d,k}-a_d)$ for $k\ge2$. Removing the first zero from the Bessel product~\cite[Eq.~(10.21.15)]{DLMF} and using $p_d'(1)=-1$ gives, for integer $d\ge2$,
\[
    P_d(t):=p_d(1-t)/t=\prod_{k\ge2}(1+\nu_{d,k}t),\qquad \sum_{k\ge2}\nu_{d,k}=P_d'(0)=d/4 .
\]
To justify the product directly, the regular radial solution with center value one is
\[
    \sum_{k\ge0}\frac{(-\lambda\rho^2/4)^k}{k!\,(d/2)_k},\qquad (d/2)_k=\prod_{j=0}^{k-1}(d/2+j).
\]
At $\rho=1$ this is entire in $\lambda$ of order at most $1/2$, since $(d/2)_k\ge k!$. Its zeros are positive Dirichlet eigenvalues, and they are simple. Indeed the solution depends on $\lambda\rho^2$, so a multiple zero in $\lambda$ would force both the value and the radial derivative to vanish at $\rho=1$. Hadamard factorization therefore gives the genus-zero product. Logarithmic differentiation is valid near the first zero after that factor is removed. The derivative $P_d'(0)$ follows from the radial equation. Here $P=P_n$ and $Q=P_{n+2}$.

\emph{Step 2. Compare the zeros.} For $\rho\ge1$, $\rho^{(d-1)/2}p_d(\rho^2)$, continued by its equation, solves $y''+[a_d-(d-1)(d-3)/(4\rho^2)]y=0$. The coefficient increases strictly from $d=n$ to $d=n+2$ by Lemma~\ref{lem:ball-root-bounds}. Sturm comparison starting at the common zero $1$ gives $\nu_{n+2,k}>\nu_{n,k}$. Thus
\[
    \partial_t\log f^2=2\sum_{k\ge2}\int_{\nu_{n,k}}^{\nu_{n+2,k}}(1+xt)^{-2}\,\md x
\]
lies between zero and its value one at $t=0$. Integrating gives the bounds for $f$. Finally $h(0)=h_t(0)=0$ in the variable $t$, and $h\ge1-(1-t)e^t\ge t^2/2$ by differentiation.
\end{proof}
\subsection{The quadratic coefficient}\label{sec:coefficient}
The second and third moments of the product factors give a lower bound valid even in the smallest dimensions. We combine it with the coordinate test of Lemma~\ref{lem:ball-root-bounds}, retaining the exact second moment of the ground state.

\begin{lemma}\label{lem:positiveA}
The coefficient $A_n$ in~\eqref{eq:An} satisfies
\[
    \frac{1-5/\sqrt{27}}{192}\,n^{1/3}\le A_n\le C_0n^{1/3}
\]
for an absolute $C_0>0$ and every $n\ge2$.
\end{lemma}

\begin{proof}
\emph{Step 1. Estimate the moments of the zeros.} For integer $d\ge2$ write $X_d=(4a_d-d^2-8d)/d$. With $P_d$ and $\nu_{d,k}$ from Lemma~\ref{lem:ball-probability-representation},
\begin{equation}\label{eq:two-moments}
    \sum_{k\ge2}\nu_{d,k}^2=\frac{dX_d}{48},\qquad
    \sum_{k\ge2}\nu_{d,k}^3=\frac{d(d-X_d)}{64}.
\end{equation}
Indeed, writing $\ell=P_d'/P_d$ with derivative in $t$, the radial equation becomes
\[
    4(1-t)(\ell'+\ell^2)+\left(\frac{8(1-t)}t-2d\right)\ell+a_d-\frac{2d}t=0.
\]
Substitute $\ell=d/4-t\sum_{k\ge2}\nu_{d,k}^2+t^2\sum_{k\ge2}\nu_{d,k}^3+O_d(t^3)$ from the product. The constant and linear terms yield~\eqref{eq:two-moments}. In particular, for $X=X_n$ and $z=X/n$ we have $0<z<1$. Since $(\sum\nu_{n,k}^3)^2\le(\sum\nu_{n,k}^2)^3$,
\[
    X^3\ge27n(1-z)^2,\qquad X\ge n^{1/3}/2.
\]
The second estimate follows from the first for $z\le1/2$, and from $X>n/2$ otherwise.

\emph{Step 2. Retain the radial moment in the coordinate test.} Chiti~\cite[Sections~5--6]{Chiti1983} used the second moment with coordinate tests on a membrane. Here we need only the moment on the ball, which we evaluate directly in every dimension. With $a=a_n$ and $C=a_{n+2}-a$, define $u(\rho)=p_n(\rho^2)$, $M_k=\int_0^1\rho^{n-1+k}u^2\,\md\rho$ and $J_k=\int_0^1\rho^{n-1+k}(u')^2\,\md\rho$. Multiplying $-u''-(n-1)u'/\rho=au$ by $\rho^{n-1+k}u$ and by $\rho^{n+k}u'$ gives
\begin{align*}
    \begin{aligned}
        J_k&=aM_k+\tfrac12 k(n+k-2)M_{k-2},\\
        u'(1)^2+(n-2-k)J_k&=a(n+k)M_k\qquad(k=0,2).
    \end{aligned}
\end{align*}
Omit the second term in the first line for $k=0$. All terms at zero vanish by $u'=O(\rho)$ and regularity, and $u(1)=0$ leaves only the indicated boundary term. Eliminating $J_0,J_2,u'(1)^2$ yields $6aM_2=(2a+n(n-4))M_0$. Testing with $x_i u$ thus gives
\[
    C\le\frac{nM_0}{M_2}=\frac{3n(n+8+X)}{3n+X}.
\]

\emph{Step 3. Estimate $A_n$.} Substituting $4a=n(n+8+X)$ and the bound on $C$ in~\eqref{eq:An} gives
\begin{align*}
    \begin{aligned}
        4\Lambda_n A_n&=\frac{4(n+1)a}{n(n+2)}-\frac{nC}{n+2}-4\\
        &\ge\frac{X(1+z)-(1-z)(9+z)}{(1+2/n)(3+z)}.
    \end{aligned}
\end{align*}
The estimate for $X^3$ implies
\[
    \frac{(1-z)(9+z)}{X(1+z)}
    \le\frac{\sqrt z(9+z)}{\sqrt{27}(1+z)}
    \le\frac5{\sqrt{27}}<1.
\]
Now $(1+2/n)(3+z)\le8$ and $\Lambda_n\le1+4/n\le3$, proving the stated lower bound. For the upper bound use $C>n-1$ and $X=O(n^{1/3})$ from Lemma~\ref{lem:ball-root-bounds}. More precisely, writing $E=4a-n^2=n(8+X)$, the coordinate estimate reads $C\le n+2E/(3n)+O(1)$, since the expansion error is $O(1+E^2/n^3)$. Consequently $E/(3n)-O(1)\le4\Lambda_n A_n\le E/n+O(1)$.
\end{proof}

\begin{remark}[A comparison of normalized zeros]
There is also a qualitative proof of positivity. For $d=n,n+2$ write $x_{d,k}=d/\nu_{d,k}=d(a_{d,k}/a_d-1)$, $k\ge2$. The differences $1/x_{n,k}-1/x_{n+2,k}$ change sign exactly once from positive to negative, with at most one zero term.
\end{remark}

\begin{proof}
\emph{Step 1. Compare the potentials.} The zeros on $x>0$ of $w=-(1+x/d)^{d/4}p_d(1+x/d)$ are $x_{d,k}$. This function starts at zero with positive derivative and solves $w''+Q_d w=0$, where
\[
    Q_d(x)=\frac{a_d}{4d(d+x)}-\frac{d(d-4)}{16(d+x)^2}.
\]
By Lemma~\ref{lem:ball-root-bounds}, $a_{n+2}/(n+2)^2<a_n/n^2$, so $Q_{n+2}(0)<Q_n(0)$. To count the possible changes of sign, write $y=n+x$. Then
\begin{align*}
    \begin{aligned}
        16(y+2)(Q_{n+2}-Q_n)
        &=4\left(\frac{a_{n+2}}{n+2}-\frac{a_n}n\right)-G(y),\\
        G(y)&=\frac{8a_n/n-n(n-4)}{y}-\frac{2n(n-4)}{y^2}+\frac{n^2-4}{y+2}.
    \end{aligned}
\end{align*}
For $n=2,3$ we have $G'<0$. For $n\ge4$,
\[
    y^2G'(y)=n(n-4)-8a_n/n+4n(n-4)/y-(n^2-4)y^2/(y+2)^2
\]
is strictly decreasing. Thus $Q_{n+2}-Q_n$ can change sign at most once, from negative to positive.

\emph{Step 2. Compare the angles and moments.} Let $\theta_d\colon[0,\infty)\to\RR$ be the continuous argument of $w'+\mathrm i w$ starting at zero. By uniqueness for the differential equation this argument is defined everywhere, and $\theta_d'=\cos^2\theta_d+Q_d\sin^2\theta_d$. Subtracting the equations, we find
\[
    (\theta_{n+2}-\theta_n)'=b(x)(\theta_{n+2}-\theta_n) +(Q_{n+2}-Q_n)\sin^2\theta_n
\]
with $b$ continuous, by the integral mean value formula in the angle. Multiplication by $\exp(-\int_0^x b)$ shows that the difference is negative initially and can pass through zero at most once. Indeed the weighted difference first decreases and then, if the potential difference changes sign, increases strictly because the zeros of $w$ are isolated.

At each multiple of $\pi$ the angle has derivative one. Evaluating the angle difference at the successive zeros in dimension $n$ therefore shows that $1/x_{n,k}-1/x_{n+2,k}$ changes sign at most once, from positive to negative, with at most one zero term. Both signs must occur since $\sum_{k\ge2}1/x_{d,k}=1/4$ by the product formula. Multiplication by the strictly decreasing sequence $1/x_{n,k}+1/x_{n+2,k}$ makes the sum strictly positive, as one sees by subtracting a constant separating its values on the two index ranges. Thus $\sum_{k\ge2}x_{n,k}^{-2}>\sum_{k\ge2}x_{n+2,k}^{-2}$. By~\eqref{eq:two-moments},
\[
    \frac{a_n}{n^2}-\frac{a_{n+2}}{(n+2)^2}>\frac4{n(n+2)},
\]
which is equivalent to $A_n>0$ by~\eqref{eq:An}.
\end{proof}

\begin{remark}[A radial lower bound]
For an alternative proof of $4a_n-n^2\ge c n^{4/3}$ for large $n$, conjugate the radial ground state as in Lemma~\ref{lem:ball-root-bounds} and normalize the resulting function $w$ in $L^2(0,1)$. Put $q=(n-1)(n-3)/4$ and $d=n^{-2/3}$. If at least half the mass is in $(0,1-d)$, the integral of $q(\rho^{-2}-1)w^2$ is at least $qd$. Otherwise $w(1)=0$ and $\int_{1-d}^1 w^2\le(d^2/2)\int_{1-d}^1|w'|^2$ imply $a_n-q\ge d^{-2}$. In either case $a_n-q\ge c n^{4/3}$, and $4q=n^2+O(n)$.
\end{remark}

\begin{remark}[Comparison with bounds involving a further eigenvalue]\label{rem:cheng-qi}
For every nonempty bounded open set $\Omega\subseteq\RR^n$, $n\ge2$, we have
\[
    \sum_{i=1}^n r_i\le n\Lambda_n
    <n+3+\frac{n(n+1)}{(n+4)(n+5)}
    \le n+3+\frac{\lambda_1}{\lambda_{n+2}}.
\]
Thus the second alternative in Cheng and Qi~\cite[Theorem~1.1]{ChengQi2011} holds strictly for every $1\le i\le n+2$, since $\lambda_i\le\lambda_{n+2}$.
\end{remark}

\begin{proof}
\emph{Step 1. Estimate the next ratio.} The first inequality follows from Theorem~\ref{thm:all-dimensional}. For the last one let $k=n+1$ and $\mu=k^{-1}\sum_{j=1}^k\lambda_j$. With $d=\lambda_{k+1}-\mu\ge0$,~\eqref{eq:yang-commutator} gives
\[
    nd^2+\frac{n+4}{k}\sum_{j=1}^k(\lambda_j-\mu)^2\le4d\mu.
\]
Hence $\lambda_{n+2}\le(1+4/n)\mu$, including $d=0$, and $\mu\le(1+4/(n+1))\lambda_1$ by Lemma~\ref{lem:yang}.

\emph{Step 2. Compare the ball constants.} With $z=(4a_n-n^2-8n)/n^2$, the moment and coordinate estimates in Lemma~\ref{lem:positiveA} give
\[
    0<z<1,\qquad n^2z^3\ge27(1-z)^2,\qquad
    n(\Lambda_n-1)\le\frac{12}{3+z}.
\]
For $n\ge7$ take $z_0=3(2n+5)/(n^2+7n+15)$. Then $n^2z_0^3<27(1-z_0)^2$, since
\[
    (n+1)^2(n^2+7n+15)-(2n+5)^3
    =n^4+n^3-30n^2-113n-110>0
\]
where the last inequality follows by dividing by $n^2$ and noting that the resulting function increases from a positive value at $n=7$. Thus $z>z_0$, and $12/(3+z_0)=3+n(n+1)/[(n+4)(n+5)]$.

\emph{Step 3. Check the five smaller dimensions.} For $2\le n\le6$ choose $l$ as in the table and let $U=l(1+3/n+(n+1)/[(n+4)(n+5)])$. Write $S_{d,k}(a)$ for the sum from index zero through $k$ of the radial series in Lemma~\ref{lem:ball-probability-representation} at $\rho=1$, $\lambda=a$. Starting with one and multiplying the term of index $j$ by $-a/[2(j+1)(d+2j)]$ to obtain the next term, we find
\[
    \begin{array}{c|rrrrr}
        n&2&3&4&5&6\\\hline
        4l&23&39&58&80&105\\
        \lfloor 10^6 S_{n,7}(l)\rfloor&3592&6114&5052&3103&1214\\
        \lfloor -10^6 S_{n+2,8}(U)\rfloor&2825&91&70&734&1399
    \end{array}
\]
The omitted terms alternate with decreasing magnitudes by the same recurrence. Hence the first series is positive at $l$ and the second is negative at $U$. By~\eqref{eq:two-moments} and interlacing of adjacent orders,
\[
    l<\frac{(n+2)^2+8(n+2)}4<a_{n+2}<a_{n,2}.
\]
Since $l$ lies below the second zero and the first zero is simple, positivity at $l$ implies $l<a_n$. The second series starts at one, so $a_{n+2}<U$. Thus $\Lambda_n<U/l$, as required.
\end{proof}
\section{The sign of the comparison function}\label{app:latest-analytic}

It remains to prove the interior bound in Lemma~\ref{lem:strict-radial-comparison}. The calculation starts after the cancellation in~\eqref{eq:all-pre-square}. Dividing by $V$ there allows a uniform comparison as the ratios coalesce. In dimensions $2\le n\le124$ we test an affine function at three points, only one of which is needed when $n=2$. For $n\ge125$ a change of radial coordinate resolves the region $1-r=O(n^{-2/3})$. We use the same functions from Section~\ref{sec:radial-construction} in both ranges. The numerical part is confined to bounds on the ball and on the interior density. Lemma~\ref{lem:projection} handles the entire exterior.

The proof below is computer-assisted. The verification program \href{https://github.com/HuangMath/PPW_Sum_Compendium/blob/main/PPW_Sum.py}{\texttt{PPW\_Sum.py}} is available on GitHub. It requires Python~3.11 or later with assertions enabled and uses NumPy arrays of arbitrary-precision integers for coefficient arithmetic. Its single argument is the path of a directory that does not yet exist. It generates the tables and the subdivisions without precomputed input. The tables select approximations. Differential equations bound their errors, and second derivative estimates extend the final one-variable inequalities from a grid to the entire interval. All terminating decimals stand for rational numbers. In this appendix $\mathrm B_i^d(z)=\binom di z^i(1-z)^{d-i}$ on $[0,1]$.

\subsection{Positivity of the coefficients}
\begin{lemma}
For the coefficients of Section~\ref{sec:radial-construction}, $0<c<1$ and $1+\delta V>0$ for $0\le V\le1$. For each $0\le j\le2$, $\gamma_j$ is positive at $t=0$.
\end{lemma}

\begin{proof}
\emph{Step 1. Bound the scalar parameters.} Write $q=q_s$. For $0\le s\le4/5$ we have $-1\le q\le15/17$. In the two quadratics defining $\alpha/s^2$ and $c/s^2$, taking the extrema on this interval gives $4/27\le\alpha/s^2<1$ and $0<c/s^2<3$, with the ratios at zero interpreted by continuity. Also $|d_1|\le49/100$ by the sum of the absolute coefficients. If $r_0=1+3s$, then
\[
    3r_0^2(1-c)=3+18s+s^2(22-74s+47s^2)\ge3+18s-8s^2>0.
\]
Also $1+\delta V\ge1-(49/100)(4/5)^2>0$, so $\sigma>0$ whenever $V\le1$.

\emph{Step 2. Evaluate the square coefficient at the sphere.} At $t=0$ we have $A_0=-4G$, $f=1$ and $f'=-1/2$, with the prime taken in $r$. Thus $B=12G-1$ by~\eqref{eq:all-ball-functions}, in agreement with $B=C-n$ from~\eqref{eq:radial-ball-balance}. Using $\eta_*(0)=\Delta_1(0)/6$ in~\eqref{eq:all-square-coefficients} yields
\begin{equation}\label{eq:wall-sign}
    \left.\frac{s^2\gamma_j}{\zeta}\right|_{t=0} =4G(0)+\frac{1/2+\alpha+C(2\alpha+c)/2}{3}>0 .
\end{equation}
\end{proof}

For fixed $n,j$ this coefficient is continuous on $[0,1]$. We will exclude a zero using the same polynomial inequalities as for the density. Until then we keep the numerators without dividing by $\gamma_j$.

\subsection{Exact arithmetic and error bounds}
We specify the rules for approximating products, inverses and compositions. The letter $B$ in these rules is the integer scale and $N_{\rm tr}$ is the number of retained coefficients in each variable.

\begin{definition}[Polynomial enclosures]
For an integer $B>0$, an array $a=(a_{ij})$ and a nonnegative integer $e$, the pair $(a,e)$ represents a function on a specified actual set $E\subseteq[-1,1]^2$ satisfying
\[
    \left|F(X,Y)-B^{-1}\sum_{i,j}a_{ij}T_i(X)T_j(Y)\right|\le e/B.
\]
Write $|a|_1=\sum|a_{ij}|$ and $\operatorname{rd}(z;d)=\lfloor z/d+1/2\rfloor$ for $z\in\mathbb Z,d>0$. Addition adds the errors. Division by $d$ uses the center $a'_{ij}=\operatorname{rd}(a_{ij};d)$ and error $\lceil(e+|a-da'|_1)/d\rceil$. Integer multiplication multiplies the error by the absolute value of the integer. After each operation retain indices below the prescribed limit $N_{\rm tr}$ and add the sum of the absolute values of the discarded center coefficients to the error.
\end{definition}

\begin{lemma}
The following multiplication, reciprocal, square root and composition rules preserve the stated uniform error on the set of parameters in question, provided the residual and positivity conditions in the respective rules hold.
\end{lemma}

\begin{proof}
\emph{Step 1. Products.} For multiplication, let $C$ be sixteen times the exact Chebyshev coefficient array of the product of the two integer centers $a,b$. Set $r_{ij}=\operatorname{rd}(C_{ij};16B)$. Before discarding coefficients of index at least $N_{\rm tr}$ the new error is
\begin{equation}\label{eq:latest-paid-product}
    \left\lceil\frac{16[e(|b|_1+f)+|a|_1f]+|C-16Br|_1}{16B}\right\rceil.
\end{equation}
This follows from $|T_iT_j|\le1$ and the product difference inequality. To form the integer array $C$ by ordinary convolution, reflect each nonconstant coefficient to both signs of its index and double the constant coefficient, in each direction. The two-dimensional reflected array is four times the Laurent representation under $X=(z+z^{-1})/2$, $Y=(w+w^{-1})/2$. After convolution retain the nonnegative quadrant and multiply the entry at $(i,j)$ by $2^{\mathbf1_{\{i>0\}}+\mathbf1_{\{j>0\}}}$. In particular the multiplier is four if both indices are positive. This gives $C$.

For completeness, the integer packing used for this convolution is exact. For nonzero arrays choose the output row width $h$, let $S=|a|_1|b|_1$, and choose $\beta=2^{8\lceil(1+\operatorname{bitlength}S)/8\rceil}$, so that $c=\beta/2>S$. Pack $a_{ij}$ at exponent $hi+j$, using digits $a_{ij}+c$ and subtracting the same bias afterwards. The packed integer is exactly $\sum a_{ij}\beta^{hi+j}$. No sum of column indices reaches $h$. Each product coefficient has absolute value at most $S<c$. Adding $c\sum_k\beta^k$ makes all digits lie strictly between zero and $\beta$. Decoding and subtracting $c$ therefore recover the signed convolution without a carry. Zero arrays and arrays with fewer than $64$ entries in one factor may instead be multiplied directly. Both procedures give the same integer polynomial and hence the same bound~\eqref{eq:latest-paid-product}.

\emph{Step 2. Derivatives and inverses.} All derivatives of the fixed input arrays are taken before rounding, composition, or truncation. For example,
\[
    \frac{\mathrm d}{\mathrm dz}T_j(2z-1)=2j\sum_{\substack{0\le i<j\\j-i\text{ odd}}}(1+\mathbf1_{i>0})T_i(2z-1).
\]
A uniform error is never differentiated. An approximate inverse $z$ is verified by the error bound $\rho<1$ for $1-Fz$ and the inequality $|F^{-1}-z|\le\rho\|z\|_\infty/(1-\rho)$. If $F\ge1$ is known independently, $|F^{-1}-z|\le|1-Fz|$ suffices. A positive-root candidate $z$ with $z\ge d>0$ is verified by $|\sqrt F-z|\le|F-z^2|/d$, only where the true $F>0$ is already known. The residual tests justify the inverses and roots independently of convergence of the iterations.

The program constructs the approximate inverses as follows. For the finite inverse start with $z=1/a_0$, where $a_0$ is the positive integer specified by its displayed denominator (otherwise $a_0=1$), and perform at most $14$ updates $z\leftarrow z+z(1-Fz)$ on centers. Stop after at least four updates when the residual norm is below $B10^{-21}$. For the high-dimensional inverse use $z=1/a_0$ when a starting denominator is specified, and otherwise $z=B/(|a|_1+e)$. Use at most twelve updates and the threshold $B10^{-9}$. For a high-dimensional square root start the inverse-root candidate at one, update $z\leftarrow z+z(1-Fz^2)/2$ at most ten times with the same threshold, and use the center of $Fz$ as the root candidate. Each multiplication and division uses the preceding rules. Only the final residual, with all its errors restored, verifies the candidate. For the high-dimensional calculation use starting denominators $2,8,2$ for $D,dD^2,1+4zvQ$ with $D=1+8zvP$ here only, and $4,8,8$ for $1+80s^2,1+180s^2,1+9q^2$ with $q=(1-v_s)(1-7v_s+8v_s^2)$. The program specifies each evaluation order.

\emph{Step 3. Composition.} For composition $T_i(v)$ with $|v|\le1$ on the actual set, let $h_i$ be the error of the local recurrence $2v c_{i-1}-c_{i-2}$ when the two previous polynomials are replaced by their centers. The cumulative errors are
\[
    e_0=0,\qquad e_1=e(v),\qquad e_i=2e_{i-1}-e_{i-2}+h_i =ie_1+\sum_{j=2}^i(i-j+1)h_j.
\]
The formula follows from $|U_k(v)|\le k+1$ for the Chebyshev polynomials of the second kind. It is used only on that actual set. In particular, it is not extended to the nonphysical part of the third high-dimensional square.
\end{proof}

\begin{remark}[Selection by integer elimination]
Every linear selection below uses the following integer elimination. For an $N\times(N+1)$ integer array and scale $B$, at step $k$ choose the first remaining row having maximum absolute value in column $k$, swap it into position $k$, and change the whole row's sign if necessary. Its pivot $p$ must be positive. Replace each entry to its right, including the right-hand side, by $\operatorname{rd}(B M_{kj};p)$, then replace $M_{ij}$ by $M_{ij}-\operatorname{rd}(M_{ik}M_{kj};B)$ for $i,j>k$. Back substitution is
\[
    s_k=M_{kN}-\operatorname{rd}\left(\sum_{j>k}M_{kj}s_j;B\right).
\]
The inner product is rounded once. The $4096+4\cdot576=6400$ pivots in the selections below are all nonzero. This fact makes the selection rule well-defined. The solutions of the rounded systems only specify the coefficients. Subsequent residual estimates prove the required approximation properties.
\end{remark}

\subsection{The ball functions for $2\le n\le124$}
The two logarithmic derivatives determine the quotient $f$ by one integration. A third polynomial approximates the integral in~\eqref{eq:all-single-integral}. We need errors small enough to allow division by $t^2$ at $t=0$, where both ball profiles vanish.

\begin{definition}[Three finite-dimensional tables]

Set $B=10^{32}$ and $N=64$. Starting with $c=0$, apply $c\leftarrow\lfloor\sqrt{B(B+c)/2}\rfloor$ six times. Set $y_0=B$, $y_1=c$, $y_k=\operatorname{rd}(2cy_{k-1};B)-y_{k-2}$ for $2\le k<64$, and $y_{64}=0$. Extend by $y_{128-k}=-y_k$ and $y_{256-k}=y_k$ to a sequence of period $256$. Put $Z_{kj}=y_{(2j+1)k\bmod256}$ and $F_{kj}=(2-\mathbf1_{k=0})Z_{kj}$. For each $i,j$ define integer nodes
\begin{align*}
    \begin{aligned}
        l_i&=\operatorname{rd}(65B+17Z_{1i};100),&u_j&=\operatorname{rd}(B+Z_{1j};2),\\
        h_i&=B-\operatorname{rd}(l_i^2;B),&s_i&=\operatorname{rd}(h_iB;2l_i),& n_i&=\operatorname{rd}(B^4;s_i^3),\\
        t_{ij}&=\operatorname{rd}\bigl(u_j[h_i+\operatorname{rd}((B-h_i)u_j;B)];B\bigr).
    \end{aligned}
\end{align*}
For $p=n_i,n_i+2B$, choose an integer $a$ by bisection of $[0,2^{14}B]$ until its endpoints are adjacent. A trial integer passes if the recursion, starting with $r_{151}=0$,
\[
    b_k=(k+1)(4kB+2p)-4(k+1)(k+2)r_{k+1},\qquad r_k=\lfloor aB/b_k\rfloor\quad(k=150,\ldots,1)
\]
has only positive denominators and $4r_1<p$. A failed denominator immediately rejects the trial. A passing trial replaces the left endpoint, and a failing trial the right. Recompute the left endpoint and require that it passes. Set $P_0=B$, $P_1=r_1$, and $P_k=\operatorname{rd}(P_{k-1}r_k;B)$ for $2\le k\le150$. Evaluate this polynomial and its formal derivative by integer Horner recurrence, rounding each product divided by $B$ once, at $t_{ij}$. Their integer values $V,V'$ obey $V,t_{ij}>0$. Put
\[
    A_{ij}=\operatorname{rd}\bigl([4\operatorname{rd}(BV';V)-p]B;4t_{ij}\bigr),\qquad C=\operatorname{rd}\bigl(FAF^{\mathsf T};(64B)^2\bigr).
\]
The two resulting arrays, divided by $B$, define $L_\nu,L_{\nu+2}$ in the basis $T_i(X)T_j(Y)$. Only the resulting polynomial coefficients are used in the estimates.

The coordinates are
\begin{align*}
    \begin{aligned}
        \lambda&=(65+17X)/100,&z&=(1+Y)/2,&b_0&=1-\lambda^2,&D_0&=b_0^3,\\
        d_0&=b_0+\lambda^2z,&t&=zd_0,&g_z&=b_0+2\lambda^2z,&\nu&=8\lambda^3/D_0.
    \end{aligned}
\end{align*}
Here $z\mapsto t$ increases smoothly from zero to one, and $.32<b_0<.77$. The rectangle extends beyond $2\le\nu\le124$. The extension is used only for polynomial bounds. Only integer $2\le\nu\le124$ are needed for the estimates of the exact ball functions.

Set $\bar\ell_p=p/4+tL_p$, $\bar a_p=p^2/4+2p-12L_p(X,-1)$, $\bar\sigma=L_{\nu+2}-L_\nu$, and $\bar\delta=1/2+t\bar\sigma$. To form $A=\int_0^t\bar\delta$, use
\[
    J_0=(2+z\partial_z)^{-1}(d_0g_z\bar\sigma),\quad A=t/2+z^2J_0,\quad \widehat f=\sum_{j=0}^{22}A^j/j!.
\]
The inverse here is the polynomial operator $p(z)\mapsto\int_0^1y p(yz)\,\mathrm dy$. In Chebyshev coefficients, descend from the last column $i$, starting with a zero accumulated vector $r$, set $w_i=a_i-(2-\mathbf1_{i=0})r$, choose $b_i=\operatorname{rd}(w_i;i+2)$, and update $r\leftarrow r+ib_i$. The inverse has norm at most $1/2$, so half the sum of the original error and the coefficient defect is a valid new error. For evaluation, put $v_0=d_0/2+zJ_0$, start $E=1$, replace $E$ by $1+AE/k$ for $k=22,\ldots,3$, and use $\widehat f=1+t/2+z^2(J_0+v_0^2E/2)$. This gives the displayed exponential polynomial exactly before rounding and error propagation.

Write $\ell=P_t/P$, $\ell_2=Q_t/Q$, where $P=P_\nu$ and $Q=P_{\nu+2}$ at integer $\nu=n$. Define $\delta_\ell=\ell_2-\ell=1/2+t\sigma_\ell$ with $\sigma_\ell$ continuous at zero. The third table approximates the bounded solution
\begin{align}\label{eq:latest-finite-compensation}
    \begin{aligned}
        t\mathcal H_t+(3+2t\ell)\mathcal H&=\mathcal R,\\
        \mathcal R&=4(rf^2\ell_2^2-\ell^2-f^2\ell_2)+(1-2\alpha)f\delta_\ell
        +\frac C2[(1-2\alpha)f-(1+c)f^2]+\frac{\nu^2t^2G\zeta}{4},\\
        \mathcal H(t)&=\frac1{t^3P(t)^2}\int_0^t w^2P(w)^2\mathcal R(w)\,\mathrm dw.
    \end{aligned}
\end{align}
All endpoint values are continuous values. Let $D_c=48\lambda^2(2\lambda+3b_0)^2$ and $D_z=40(\lambda^2+45b_0^2)(\lambda^2+20b_0^2)^6$. Using the preceding arithmetic with $N_{\rm tr}=64$, form the centers of
\[
    D_0^2D_cD_zd_0,\qquad g_zD_0^2D_cD_z(3+2t\bar\ell),\qquad g_zD_0^2D_cD_z\overline{\mathcal R},
\]
where bars replace $\ell,\ell_2,f,C,t^2G$ by $\bar\ell,\bar\ell_2,\widehat f,\bar C,1-r\widehat f^2$. The rational factors are cleared before evaluation. In particular, with $V_1=2\lambda+3b_0$, $U_1=5b_0-2\lambda$ and $R_z=\lambda^2+20b_0^2$, their polynomial numerators are
\begin{align*}
    \begin{aligned}
        D_c\alpha&=b_0^2[(106/9-2)V_1^2+U_1V_1-7U_1^2],\\
        D_cc&=2b_0^2(14V_1^2-3U_1V_1-7U_1^2),\\
        D_z\zeta&=\lambda^2\{R_z^6+9[(R_z-t\lambda^2)(R_z^2-7t\lambda^2R_z+8t^2\lambda^4)]^2\}.
    \end{aligned}
\end{align*}
Evaluate each center at the preceding nodes by $\operatorname{rd}(Z^{\mathsf T}CZ;B^2)$. For each first-coordinate node solve a $64$-dimensional system whose row is the sum of the first center times the node values of $z\partial_zT_k(2z-1)$ and the second center times $Z_{kj}$, divided by $B$ and rounded once. Its right-hand side is the third center. The derivative values for $k>0$ are $k(Z_{0j}+2\sum_{0<h<k}Z_{hj}+Z_{kj})$, and the constant column is zero. If $S$ is the array of these solutions, set the compensation array to $\operatorname{rd}(FS;64B)$. This defines all $3\cdot64^2=12288$ input integers. The respective nonzero counts are $4076,4087,3855$.
\end{definition}

\subsubsection{From residuals to the ball functions}
\begin{lemma}\label{lem:finite-residual}
For an integer $p\ge2$, write $\ell_p=P_p^\prime/P_p$ with the derivative in $t$. Suppose $\bar\ell=p/4+tL$ is continuously differentiable, $\bar\ell'\le0$, and
\[
    \mathcal E=4r(\bar\ell'+\bar\ell^2)+(8r/t-2p)\bar\ell+\bar a-2p/t, \qquad |\mathcal E|\le\varepsilon<2/7.
\]
The pole at the sphere is removed by $(8r\bar\ell-2p)/t=8rL-2p$. Then
\begin{equation}\label{eq:latest-riccati-error}
    |a_p-\bar a|\le\varepsilon,\qquad |\ell_p-\bar\ell|\le\frac{7\varepsilon}{1-7\varepsilon/2}\,t.
\end{equation}
\end{lemma}

\begin{proof}
\emph{Step 1. Integrate the equation for the quotient.} Let $\bar P=\exp\int_0^t\bar\ell$, $y=P_p/\bar P$, $\theta=t^2r^{p/2-1}\bar P^2$, and $M=\max y$. The ball equation gives $(4r\theta y')'=(\bar a-a_p-\mathcal E)\theta y$. The flux is zero at both ends. At the center its factor is $r^{p/2}$, so $p=2$ is included. The integral over the whole interval gives the root estimate. Integrating from either end gives
\[
    |y'(t)|\le\frac{\varepsilon M}{2r\theta(t)} \min\left\{\int_0^t\theta(w)\,\mathrm dw,\int_t^1\theta(w)\,\mathrm dw\right\}.
\]
\emph{Step 2. Use the better endpoint.} Write $a=p/2-1$ and $b=2\bar\ell(t)\le a+1$. Monotonicity of $\bar\ell$ gives $\theta(w)/\theta(t)\le(w/t)^2[(1-w)/r]^a e^{b(w-t)}$ on either side. If $t\le1/2$, set $\xi=a/r-b$. When $\xi\le1/t$, $(\log\theta)^\prime(t)=2/t-\xi>0$. Concavity of $\log\theta$ bounds the left integral divided by $\theta(t)$ by $t$. When $\xi>1/t$, the right integral divided by $\theta(t)$ is at most $\int_0^\infty(1+u/t)^2e^{-\xi u}\,\mathrm du<5t$. If $t\ge1/2$, then $[(1-w)/r]^a e^{b(w-t)}\le e^{w-t}$ for $w\ge t$, so the right integral divided by $\theta(t)$ is at most $rt^{-2}e^r$. Thus $|y'|\le7\varepsilon Mt$, since $4e^{1/2}<7$. Integration gives $\min y\ge(1-7\varepsilon/2)M$, proving~\eqref{eq:latest-riccati-error}. If $\varepsilon=0$, the flux formula directly gives $y'=0$.
\end{proof}
\begin{lemma}\label{lem:finite-ball-enclosures}
For $2\le n\le124$ the three tables determine $f,f^\prime,G,\ell,A_0,mrB,\eta_*,mC,ma$, where $m=1/n$, with absolute errors less than $10^{-16}$ on $0\le t\le1$.
\end{lemma}

\begin{proof}
\emph{Step 1. Bound the logarithmic derivatives.} We apply Lemma~\ref{lem:finite-residual} to the two selected tables. Take $\varepsilon=10^{-22}$. With $N_p=pD_0$, the exact polynomial numerator of the residual is
\[
    4g_zD_0^2\mathcal E={}g_z[48D_0^2(rL-L|_{z=0})-8N_pD_0t^2L +16D_0^2rt^2L^2-N_p^2t]+16D_0^2rtL_z.
\]
The two positivity tests are $N_p/4+D_0L|_{z=1}>0$ and $-b_0^5(5-3X)(10+Y)(g_zL+tL_z)>0$. The following exact integer bounds result from the selection and the operations already specified. The positivity columns are lower bounds multiplied by $10^6$ and rounded down, and the last two columns are in units of $B^{-1}$.
\[
    \begin{array}{c|rr|rr}
 p&\text{center value}&\text{negative derivative}&|\text{residual center}|_1&\text{residual error}\\\hline
 \nu&183238&65812&2138849&3227913\\
 \nu+2&330353&127070&2398508&3453869
 \end{array}
\]
Divide the sum of the last two columns by $4B(.32)^7$. Both results are less than $10^{-22}$. Hence~\eqref{eq:latest-riccati-error} gives $[a_p]\le\varepsilon$, $[\ell_p]\le8t\varepsilon$, $[\delta_\ell]\le16t\varepsilon$, and $[\sigma_\ell]\le16\varepsilon$. Here brackets denote absolute errors at the same physical point.

Summing absolute Chebyshev coefficients gives $\|L_p\|_1<54$ and $\|L_{\nu+2}-L_\nu\|_1<1.22$. On $z=0$ subtracting the absolute sum of the nonconstant coefficients and the rounding error from the constant term gives $b_0(L_\nu-L_{\nu+2})\ge.086036$. Since $\bar C=\nu+5+12(L_\nu-L_{\nu+2})|_{z=0}$ and $\bar\ell_p$ decreases from $p/4$ to a positive value, we obtain, for true and nominal quantities at integer $\nu$ in $[2,124]$,
\[
    |a_p|<5000,\quad \nu+5<C<150,\quad |\ell_p|<32,\quad |\sigma_\ell|<5/4.
\]
\emph{Step 2. Pass to the quotient.} The upper bounds for $\bar\delta$ and $\widehat f$, multiplied by $10^6$ and rounded up, are $589710,1563283$. Therefore $|\log f-A|\le8\varepsilon t^2$, $|A|,|\log f|\le.6t$, and $e^{.6}<2$. The inequality $2(.6)^{23}/23!<\varepsilon$ gives
\[
    [f]\le17t^2\varepsilon,\qquad [f^2]\le68t^2\varepsilon,\qquad [f']\le43t\varepsilon,\qquad [G]\le68\varepsilon.
\]
For $f'=-f_t$ we approximate the product by $-\widehat f\bar\delta$. This uses the equation for $f$ before truncation. The last bound follows by cancelling $t^2$ in $1-rf^2$. Its value at the sphere is the continuous value. A useful range check is obtained by putting $v=\lambda^2(1-z)$ and $W_6=\sum_{i=0}^6(i+1)v^i$. One has $.78<d_0^2W_6\le1$, and the lower and upper bounds for $b_0W_6d_0^2(\widehat G-1/2)$, on the $10^6$ scale, are $56794,427506$. In particular $.57<G,\widehat G<3$.

\emph{Step 3. Estimate the correction integral.} For the compensation table, differentiate the full polynomial in~\eqref{eq:latest-finite-compensation} and multiply the residual by $g_zD_0^2D_cD_z$. In integer units the coefficient norms and the residual error are
\[
    \begin{array}{lr}
    \text{sum of absolute coefficients of the table} & 3801014308843379121128632387791936\\
    \text{sum of absolute coefficients of the residual} & 1074674379273243546\\
    \text{error of the residual} & 6893858215775478812 .
    \end{array}
\]
In particular the table has norm below $39$ after division by $B$. The positive multiplier is larger than
\[
    (.32)^7\,60\cdot40\cdot5(5/2)^6=3145728/3125>1000.
\]
Indeed, $\lambda^2>1/5$, $2\lambda+3b_0>5/2$, $\lambda^2+20b_0^2>5/2$ and $\lambda^2+45b_0^2>5$. Thus the nominal equation residual is less than $8\cdot10^{-17}$.

The true source differs from this nominal source by at most $379580\varepsilon$. To make this constant explicit, its four contributions are
\[
    4[68\cdot32^2+4\cdot64\cdot8+64\cdot8+68\cdot32+4\cdot8],\quad 43,\quad \frac{2\cdot14+150(17+3\cdot68)}2,\quad \frac{124^2\cdot68}{16}.
\]
Their sum is $379580$. This uses $|1-2\alpha|\le1$, $1+c\le3$ and $\zeta\le1/4$ on this finite range. The positive integral in~\eqref{eq:latest-finite-compensation} has norm at most $1/3$, because $P$ is nondecreasing. Including the coefficient error $2t(\ell-\bar\ell)\overline{\mathcal H}$ gives
\[
    [\mathcal H]\le\frac{800000+379580+16\cdot39}{3}\varepsilon=\frac{1180204}{3}\varepsilon.
\]
\emph{Step 4. Cancel the apparent singularities.} Finally, the exact cancellation formulas are
\begin{align}\label{eq:latest-finite-true-dictionary}
    \begin{aligned}
        Z_0&=2tG\ell+f^2(1-2r\sigma_\ell),&A_0&=-2G-Z_0,\\
        mrB&=2(\ell-rf^2\ell_2+tG)+mC-(ma+mC)t^2G,&
        \eta_*&=\mathcal H+2Z_0-r\nu tG\zeta/2,
    \end{aligned}
\end{align}
where $m=1/\nu$, $\ell=\ell_\nu$, $\ell_2=\ell_{\nu+2}$ and $B$ is defined in~\eqref{eq:all-ball-functions}. Since $f_t=f\delta_\ell$ and $tZ_0=2h\ell+f^2(1-2r\delta_\ell)$, differentiating $h=1-rf^2$ gives $A_0=-2G-Z_0$. Substitution into~\eqref{eq:radial-ball-balance} gives the formula for $mrB$ at $\nu=n$. To identify the integral let $\mathfrak L=t\partial_t+3+2t\ell$. Then
\begin{align*}
    \begin{aligned}
        B-2\mathfrak L Z_0&=4\bigl(h\ell^2-t\ell Z_0+r(f')^2+ff'\bigr)\\
                            &=4\bigl(rf^2\ell_2^2-\ell^2-f^2\ell_2\bigr),\\
        \mathfrak L(rtG\zeta)&=K+(n/2-1)h\zeta.
    \end{aligned}
\end{align*}
For the first equality use $A=-2tG-tZ_0$, $A'=-A_t$ and $\phi=-1/t-\ell$. For the second use $f'=-f\delta_\ell$. Since $\mathfrak L=-\mathcal D/2$ in~\eqref{eq:angular-compensation-ode}, these identities give $\mathfrak L(\eta_*-2Z_0+nrtG\zeta/2)=\mathcal R$ at $\nu=n$. Uniqueness of the bounded solution in~\eqref{eq:latest-finite-compensation} proves the formula for $\eta_*$.

The product estimates yield
\begin{align*}
    \begin{aligned}
        [Z_0]&\le4766\varepsilon,\qquad [A_0]\le4902\varepsilon,\qquad [mrB]\le179675\varepsilon,\\
        [\eta_*]&<(1180204/3+2\cdot4766+124\cdot68/8)\varepsilon=1211962\varepsilon/3.
    \end{aligned}
\end{align*}
The respective errors in $f,f',G,\ell,A_0,mrB,\eta_*,mC,ma$ are therefore bounded by the entries of
\[
    10^{-22}(17,43,68,8,4902,179675,403988,1,1).
\]
We allow an error of $10^{-16}$ in each of these nine quantities in the finite-dimensional calculation.
\end{proof}
\subsubsection{The ranges of the axes}
\begin{lemma}
For $2\le n\le124$ and some absolute $\eta_0>0$, the hypotheses of Lemma~\ref{lem:strict-radial-comparison} imply $V\le V_{\rm f}<1$, with $V_{\rm f}$ defined below. Also $7/10<\sqrt{j_i}<49/40$ for $n=2$ and $\sqrt{j_i}<7/5-9/(50n)$ for $n\ge3$.
\end{lemma}

\begin{proof}
\emph{Step 1. Use the original spectral data.} The same two Riccati estimates suffice to bound the axes. In this paragraph $R=4a_n/[n(a_{n+2}-a_n)]$, $m=1/n$, and
\begin{equation}\label{eq:latest-variance-bound}
    W_n(R)=\frac{(1+m)R^2/4+2mR+m^2/(1+m)-m}{1+4m},\qquad V_{\rm f}=W_n(R)+10^{-4}\quad(n\ge3).
\end{equation}
The formula for $W_n$ is used also for $n=2$, where we take $V_{\rm f}=1/4$ separately. Suppose first that $R'=R$ in~\eqref{eq:yang-shape}. Maximizing its right side over the largest deviation $b$ gives $V^\circ\le W_n(R)$. Using $V^\circ\ge b^2/(n-1)$ instead gives
\[
    A b^2-B b-(R-1)\le0,\qquad A=n+1+\frac{n+4}{n-1},\qquad B=(n+1)R+2.
\]

\emph{Step 2. Bound the largest axis.} Here is the finite calculation needed for $2\le n\le124$. Evaluate $L_n,L_{n+2}$ at $z=0$ by the bisection below, separately at each integer $n$. Use the upper endpoint of the enclosure of $\bar a_n$ plus $\varepsilon$ and the lower endpoint of the enclosure of $\bar C=\bar a_{n+2}-\bar a_n$ minus $2\varepsilon$ to form $R^+\ge R$. Take $c^-$ to be the lower endpoint for $c$ using $s=(1-\lambda^2)/(2\lambda)$ with the same bisection. Put $B^+=(n+1)R^++2$ and $F_c(j)=j(1+c(j-1))$. For $n\ge3$ write $u_+=7/5-9/(50n)$ and $U^+=W_n(R^+)+100001/10^9$. Define
\[
    b_\dagger=\frac{1+c^-}{2(1+c^-/4)}\quad(n=2),\qquad b_\dagger=\frac{F_{c^-}(u_+^2)}{1+c^-U^+}-1\quad(n\ge3).
\]
For $n=2,\ldots,124$ the rational comparisons in the program give $R^+<3/2$, $0<c^-\le c<1$, and
\[
    b_\dagger>B^+/(2A),\qquad A b_\dagger^2-B^+ b_\dagger-(R^+-1)>0,\qquad U^+<\min(.49,u_+^2-1)\ (n\ge3).
\]
Thus $b<b_\dagger$. For $n=2$ the axes are $1\pm e_0$ with $0\le e_0<1$, and $b=e_0(1+c)/(1+ce_0^2)$ increases in $e_0$ and is nondecreasing in $c$. Hence $e_0<1/2$, $V=e_0^2<1/4$ and $7/10<\sqrt{j_i}<49/40$. For $n\ge3$ we have $V\le V^\circ<V_{\rm f}\le U^+$. As $F_c(u_+^2)/(1+cU^+)$ increases in $c$,~\eqref{eq:quadratic-normalization} implies $\sqrt{j_i}<u_+$. The inequalities placing $b_\dagger$ beyond the larger root are strict and $W_n(R)<V_{\rm f}$ for $n\ge3$. By continuity and finiteness the same bounds on the axes and $V$ hold for $R\le R'\le R+\eta_0s^2$ with an absolute $\eta_0>0$.

\emph{Step 3. Enclose the variance endpoint.} For the continuous calculation of~\eqref{eq:latest-variance-bound}, use $\bar R=4m\bar a_n/\bar C$ before adding the common $10^{-16}$ errors. The program encloses $V_{\rm f}$ by $W_n(\bar R)+1000000005/10^{13}$ with additional error $51\cdot10^{-14}$. Indeed $C>7$, $a_n<5000$ and the Riccati errors give $|R-\bar R|<411\cdot10^{-22}$. On $0\le R\le 3/2$ the derivative of $W_n$ is bounded by two. The shift of $5\cdot10^{-13}$ in the nominal value therefore fits in the stated allowance. In dimension two only the value $V=e_i^2$ enters the comparison.

For each individual $2\le n\le124$ in the preceding comparison, and again for the three fixed sections $n=2,3,4$ below, locate the first coordinate by integer bisection on $[-\mathcal T,\mathcal T]$, where $\mathcal T=10^{34}$. A midpoint $i$ is on the lower side when
\[
    [2(65\mathcal T+17i)100\mathcal T]^3 \le n[(100\mathcal T)^2-(65\mathcal T+17i)^2]^3.
\]
Continue until adjacent integers remain, use the left endpoint, and evaluate every complete $64$-term input table there. Charge $63^2|a|_1/\mathcal T$ for the section displacement, rounding upward, in addition to the evaluation remainder and all terms discarded later. For the continuous range $5\le\nu\le124$, substitute $X_{\rm old}=(117+308X)/425$ in every complete table. The endpoint parameter is then $\lambda=(6968+1232X)/10000$. Transform the full polynomial before retaining $32$ terms in each variable. The initial errors in units $10^{-32}$ are
\[
    \begin{array}{c|rrr}
 \text{section}&L_\nu&L_{\nu+2}&\overline{\mathcal H}\\\hline
 2&3953&3719&1940\\
 3&3021&3842&1996\\
 4&5075&4641&2011\\
 {[5,124]}&54745258051461841&62818171841897654&2210075414578901924
 \end{array}
\]
\end{proof}

\begin{definition}[Finite-dimensional polynomials]
In all finite-dimensional comparisons $V_{\rm f}$ denotes the variance bound in~\eqref{eq:latest-variance-bound} for $n\ge3$, with $V_{\rm f}=1/4$ for $n=2$. The symbols $N_{0,j},N_{1,j},N_{2,j}$, $\Theta_j$, and $\gamma_j$ are defined in~\eqref{eq:all-R-coefficients},~\eqref{eq:all-differential-coefficients}, and~\eqref{eq:all-square-coefficients}, respectively, with the parameters of the main construction. Put $M=1+u$, $j=u^2$, $e=j-1$, $m=1/\nu$, $h=e^2m/(1-m)$, and
\begin{align}\label{eq:latest-finite-columns}
    \begin{aligned}
        A&=GN_{0,j}/M^2,&B_1&=GN_{1,j}/M^2,&C_1&=G(N_{2,j}+m\gamma_j\Theta_j),\\
        P_1&=M^2m^2(A+hB_1)+m(1-m)C_1,\\
        P_2&=m(V_{\rm f}A+(u-1)^2C_1),&P_3&=P_2+mV_{\rm f}^2B_1,\\
        W^{(0)}(l)&=m^3G\gamma_0\Theta_l,&
        W^{(1)}(l)&=\frac{mV_{\rm f}G\gamma_0}{(1+b)^2}\Theta_l,
    \end{aligned}
\end{align}
where $\gamma_0$ is the coefficient of $j^0$ in $\gamma_j$ and $b$ is the upper square-root axis endpoint. In the two-dimensional section $u=7/10+(49/40-7/10)\xi$. Otherwise $u=(7/5-9m/50)\xi$, $0\le\xi\le1$. The same map is used for the second axis.

No division by a small ball quantity is required to form the first three expressions. First multiply~\eqref{eq:all-R-coefficients} by $G$. Use the nine quantities of Lemma~\ref{lem:finite-ball-enclosures}, with $A_0,mrB,\eta_*$ computed by~\eqref{eq:latest-finite-true-dictionary}. For $B_1$, cancellation of the $j^2W_j^2$ terms yields
\[
    B_1=\gamma_jG(t\omega+ma\,t^2Gc\delta)+m r\gamma_0W_j^2 +\frac{tG}{4s^2}p_0(p_0-2j\zeta rW_j).
\]
This identity follows from $\gamma_j=\gamma_0-\zeta^2ntrGj^2/(4s^2)$. We evaluate radial derivatives using the exact ball equations. For example, $tG_t=-A_0-4G-2t\ell G$, $tT_t=t/(2T)$ and $t\varrho_t=-s^2tT^{-2}(1+rT^{-2})$. These determine $tZ_t,t\xi_t,t\omega_t$ by the product rule.

Compute the Bernstein coefficients of $P_1$ through degree $14$, of $P_2,P_3$ through degree $12$, and of each trace through degree six. The Bernstein multiplication and degree-elevation rules are
\[
    (pq)_k=\frac{\sum_{i+j=k}\binom di\binom ej p_iq_j}{\binom{d+e}k},\qquad p_i^{\uparrow}=\frac{i}{d+1}p_{i-1}+\left(1-\frac{i}{d+1}\right)p_i.
\]
All radial coefficients are computed with $B=10^{32},N_{\rm tr}=32$ using the preceding error rules. Inverses in this calculation are checked by their residuals. The initial denominators for $s,2\lambda,1+T,T,1+3s,1+m,1-m,V_{\rm f},(1+b)^2,m\bar C$ are respectively $1,2,2,1,2,1,1,1,4,3$. For $1+4m$ use two in the three fixed sections and one in the continuous section. For $1+80s^2$ and $1+180s^2$ use $64,128$ in the fixed sections and $20,40$ in the continuous section. The factor $\varrho$ uses the square of the inverse of $T$. The integer operations and their fixed parenthesization are included in the program. The displayed expressions specify the real function enclosed by every output column.

For the lower-end family retain the $15$ coefficients of $P_1$ and the seven trace coefficients. The first two trace coefficients are identically zero when $n>2$ and are omitted. For the upper-end family retain the $13+13$ coefficients of $P_2,P_3$, the last five trace coefficients, and the auxiliary lower bound for $m/V_{\rm f}$. There is no upper-end family for $n=2$. Thus the seven initial groups have respectively $22,20,32,20,32,20,32$ columns, including three auxiliary columns. Convert a center $a$ and error $e$ to the common scale $Q=2^{50}$ by
\[
    a'_{ij}=\operatorname{rd}(Qa_{ij};B),\qquad e'=\left\lceil\frac{Qe+|Qa-Ba'|_1}{B}\right\rceil.
\]
This preserves the pointwise meaning and gives $178$ finite columns.
\end{definition}

\subsection{High-dimensional ball tables and compensation}

The finite-dimensional tables resolved $t$ itself. For $n\ge125$ we need to resolve $t/s^2$. Compactifying this variable yields two polynomials for logarithmic derivatives, followed by a polynomial for $f^2$. We estimate errors in the differential equations before converting them back to errors of the comparison functions.

\subsubsection{Two tables for logarithmic derivatives}
\begin{definition}[Coordinates and arrays]
For $n\ge125$ write $w=t/s^2$, $x=2/(1+\sqrt{1+w})$, $v=1-x$, $d=2-x$, $z=s/x$, $S=5s$ and $\mu=(33-25x)/40$. On the physical range $x>0$, $t=4z^2v\le1$, $0\le x,S,z/\mu\le1$ and $zv\le1/2$. Indeed, $S/x\le(1+\sqrt{26})/2<61/20$, so $z<.61$. When $x\le8/25$ use $\mu\ge5/8$, and otherwise use the concavity of $x\mu$ and its endpoint values $1/5$ on $[8/25,1]$.

To approximate the logarithmic derivatives we use two polynomials, denoted by $P(x,S)$ and $Q(x,S)$ in this calculation. Let $G_*=10^{64}$ and $U_*=10^{15}$. Starting with $c=G_*/2$, apply $c\leftarrow\lfloor\sqrt{G_*(G_*+c)/2}\rfloor$ six times. Form the Chebyshev recurrence through index $95$, force the value at index $96$ to zero, and reflect it to a period-$384$ sequence $c_i$ as in the finite construction. For $m=16,24,32,48$ set
\[
    b^{(m)}_{jk}=c_{(96/m)(2j+1)k\bmod384},\quad y_{mj}=\operatorname{rd}(G_*+b^{(m)}_{j1};2),\quad M^{(m)}_{kj}=(1+\mathbf1_{k>0})b^{(m)}_{jk}.
\]
On the $48\times16$ nodes take $x_i=y_{48,i}/G_*$, $s_j=\operatorname{rd}(G_*+b^{(16)}_{j1};10)/G_*$, $n=s_j^{-3}$ and $k_0=\lceil16/s_j\rceil$. For $d_0=n,n+2$ set $p=\lfloor4G_*/d_0\rfloor$. For a trial integer $D$ define the continued fraction backwards by
\[
    L_k=2G_*+kp,\qquad L_i=2G_*+ip-\lfloor DG_*/L_{i+1}\rfloor,\quad i=k-1,\ldots,0.
\]
Reject a nonpositive denominator. Bisect $[G_*,2G_*]$ to adjacent integers using positivity with $k=k_0$, and use the passing left endpoint $D$. At a radius $r=1-4s_j^2(1-x_i)/x_i^2$, replace $DG_*$ by $\lfloor DG_*r\rfloor$, and use $k=k_0$ for $r\ge0$ and $k=8192$ for $r<0$. The resulting denominator is positive. Write $H_{d_0}=D/L_0$, $a=H_n-s_jx_i^2/(1-x_i)$ and $b=((n+2)H_{n+2}-nH_n)/2$. Both exceed $1/2000$. The two data values are
\[
    \frac{kx_i(1/f-1)}{8s_j(1-x_i)}-k(1/4+x_i/8),\qquad (k,f)=(1,a),(2,b),
\]
rounded after multiplication by $G_*$. Transform a node array $A$ to $C=\operatorname{rd}(M^{(48)}A(M^{(16)})^{\mathsf T};48\cdot16G_*^2)$.

Form the row vectors $p_i=\sum_j(-1)^jC_{ij}$ and $q_i=\sum_{j>0}10j^2(-1)^{j+1}C_{ij}$. Divide $p$ twice by $x$, $q$ once by $x$, and every row of $C$ twice by $s$, discarding the remainders. To divide in the shifted Chebyshev basis by $x=(1+X)/a$, descend from index $i>0$, set $b_{i-1}=a(1+\mathbf1_{i>1})c_i$, subtract $b_{i-1}/a$ from $c_{i-1}$ and, for $i>1$, $b_{i-1}/(2a)$ from $c_{i-2}$. Use $a=2$ or $10$, respectively. Retain $30$ coefficients of the first quotient, $31$ of the second, and $32\times14$ of the last, and round each after multiplication by $U_*/G_*$. Thus each table has $509$ specified integers and represents
\[
    p_k(x,s)=k(1/4+x/8)+x^2C_0(x)+xsC_1(x)+s^2R(x,5s),\qquad k=1,2.
\]
Write $P(x,5s)=p_1(x,s)$ and $Q(x,5s)=p_2(x,s)$. The respective numbers of nonzero entries are $326$ and $333$. In evaluating the derivatives at fixed $s$ we use the full coefficient arrays.
\end{definition}
\subsubsection{Two Riccati equations}
\begin{lemma}
Let $0<s=n^{-1/3}\le1/5$, $I=4s^4(a_n-n^2/4)$ and $E=s(a_{n+2}-a_n-n+1)$. Then $I_*=8s+24P(1,S)$ and $E_*=6(s+Q(1,S))$ satisfy $|I-I_*|<1.1\cdot10^{-11}$ and $|E-E_*|<9\cdot10^{-10}$.
\end{lemma}

\begin{proof}
\emph{Step 1. Check the residuals.} Define the nominal quantities
\begin{align*}
    \begin{aligned}
        h&=x+8svP,& k&=x+4svQ,& A&=x^2-4s^2v,\\
        I_*&=8s+24P(1,S),&E_*&=6(s+Q(1,S)),\\
        b_*&=-2/w+4vP/h,&Y_*&=x/k,&T_*&=4v(xQ+s)/(xk).
    \end{aligned}
\end{align*}
At the sphere the common term $-2/w$ is removed before taking a limit. The polynomials for the two residuals are
\begin{align}\label{eq:ac-three-residuals}
    \begin{aligned}
        L_b&=dh^2,\\
        N_b&=8xA(P-xvP_x)+16dAhP+4dv(1-16vP^2)-24P(1,S)L_b,\\
        L_T&=dhk^2,\\
        N_T&=dh[k(6sx+4x^2Q)+(s-E_*)k^2]
        +Ah[2x(Q-xvQ_x)-sd]+4vdk(1-8vPQ).
    \end{aligned}
\end{align}
Here the $x$ derivatives are taken at fixed $S$.

We estimate the residuals in~\eqref{eq:ac-three-residuals} by summing absolute coefficients. For $R=N_b,N_T$, take $m=2,3$, respectively, and write $R=\sum r_{ij}x^iS^j$. The coefficients with $i+j<m$ are zero. With $\ell=\min(j,m)$ set
\[
    R_\ell=\sum_{\min(j,m)=\ell}r_{ij}x^{i+\ell-m}S^{j-\ell},\qquad R/x^m=\sum_{\ell=0}^m(S/x)^\ell R_\ell.
\]
Convert powers to shifted Chebyshev coefficients with the exact matrix
\[
    C_{ai}=(1+\mathbf1_{\{a>0\}})4^{-i}\binom{2i}{i-a},\qquad 0\le a\le i,
\]
and $C_{ai}=0$ otherwise. If $B_\ell$ is the ordinary coefficient matrix, put $A_\ell=\sum|(CB_\ell C^{\mathsf T})_{ij}|$ and $A=\sum(61/20)^\ell A_\ell$. No truncation is made in this calculation. The exact upper integer bounds are
\[
    \begin{array}{c|c|rrrr|r}
 R&\text{degrees}&\lceil10^{16}A_0\rceil&\lceil10^{16}A_1\rceil&\lceil10^{16}A_2\rceil&\lceil10^{16}A_3\rceil&\lceil10^{15}A\rceil\\\hline
 N_b&(66,43)&3165&1911&10406&&10580\\
 N_T&(98,59)&1585&1197&5115&21278&65650\\
 \end{array}
\]
Since $L_b/x^2\ge1$ and $L_T/x^3\ge1$ by the positivity checks below, it follows that
\begin{equation}\label{eq:ac-residual-bounds}
    |N_b/L_b|<1.1\cdot10^{-11},\qquad |N_T/L_T|<6.6\cdot10^{-11}.
\end{equation}

For completeness, positivity of $P,Q$ can be checked using just a few low degrees. For each polynomial in the next table, convert its exact coefficients by $C$, retain indices $i\le6,j\le4$, and let $e_0$ be the absolute sum of the rest. The degree-$N$ Bernstein coefficient of $T_i(2x-1)$ is
\[
    U_{ai}(N)=\frac{\sum_{h=0}^i(-1)^{i-h}\binom{2i}{2h}\binom{N-i}{a-h}}{\binom Na}.
\]
Use degrees $(20,4)$ for the retained polynomial and add or subtract $e_0$. On multiplying by $10^6$ and rounding outwards we obtain
\[
    \begin{array}{c|r|r|r}
 \text{polynomial}&\lceil10^6e_0\rceil&10^6\text{ lower bound}&10^6\text{ upper bound}\\\hline
 P&14&164443&285471\\
 Q&91&481510&674334\\
 \end{array}
\]
Rounding upwards on the same scale gives $225814$ for the absolute coefficient sum of $P_x$ and $475133$ for $Q_x$. In particular $.15<P<.29$ and $.47<Q<.68$.

\emph{Step 2. Estimate the first root.} To pass from~\eqref{eq:ac-residual-bounds} to the true functions, use a dot for differentiation in $w$ at fixed $s$. Write $Y_f=\partial_t\log f^2$ and $T_f=(1-rY_f)/s$. Set $\psi(w)=e^{-w/(4s)}p_n(1-s^2w)$ and $b=-2\dot\psi/\psi=1/(2s)+2s^2p_n'/p_n$. The radial equation becomes $4r\ddot\psi-2sw\dot\psi+(I-w)\psi/4=0$. The function $\psi_*(w)=w\exp[-\frac12\int_0^w (b_*(q)+2/q)\,\md q]$ is positive for $w>0$, has a simple zero at the sphere and is regular at the center. Substitution gives the same equation with $I$ replaced by $J_*=I_*+N_b/L_b$. With $\chi=r^{n/2}e^{w/(2s)}$, direct differentiation gives
\[
    16\big[\chi(\dot\psi_*\psi-\psi_*\dot\psi)\big]^{\displaystyle\cdot} =\frac{\chi}{r}(I-J_*)\psi_*\psi.
\]
Both functions vanish at $w=0$. At $r=0$ the factor $\chi$ vanishes and the functions and their first derivatives are bounded. Thus the boundary terms are zero. Integration therefore makes $I$ a positive weighted average of $J_*$. With $g_0=b-b_*$ and $D_*=rb_*+sw/2$, this proves
\begin{equation}\label{eq:ac-riccati-error}
    |I-I_*|<1.1\cdot10^{-11},\qquad r\dot g_0=D_*g_0+rg_0^2/2+(I-J_*)/8.
\end{equation}
No boundary value at a singular endpoint is prescribed independently of the ball solution.

\emph{Step 3. Estimate the logarithmic derivative.} Put $\eta=2.2\cdot10^{-11}$. On $0<w\le5$, $r\ge.8$ and $0\le D_*/r+2/w\le.415w$. Since $g_0=O_n(w)$, integration from the sphere, followed by a first-contact argument at $|g_0|=.001$, gives
\[
    |g_0|\le\frac{\eta w}{8\cdot.8}\int_0^1y^2e^{5.2(1-y^2)}\,dy<1.2\eta w,\qquad |\dot g_0|<26\eta.
\]
The integral is below $7.5$, using $e^{5.2}<190$, $\sqrt\pi<1.8$, and $5.2^{3/2}>11.5$. In the first-contact argument the extra exponent from $g_0/2$ is at most $.0025$, so $.415\cdot25/2+.0025<5.2$. For $w\ge5$ we claim that
\[
    D_*-s^2>.013\sqrt w,\qquad D_*\le.58\sqrt w,\qquad \sqrt w\,|\dot D_*|<1.8.
\]
Indeed, writing $y=\sqrt v$ and $\lambda=s\sqrt w$, one has $0\le\lambda\le1$ and
\[
    \frac{D_*}{\sqrt w}=\frac{2yP+\lambda/2}{1+4\lambda yP}-\frac{2(1-\lambda^2)}{w^{3/2}}.
\]
The fraction lies between $\min(2yP,1/2)$ and $\max(2yP,1/2)$. Thus $(D_*-s^2)/\sqrt w\ge .3y-2w^{-3/2}$, increasing from a value greater than $.013$ at $5$ and greater than $.063$ at $6$. Also
\[
    \sqrt w|\dot b_*|\le 2w^{-3/2}+2\sqrt v(.29+.226xv)/d<.54.
\]
This follows by differentiating $4vP/h$, using $d=1+v$ and $2\sqrt v/(1+v)\le1$. Together with $|b_*|/\sqrt w\le .58$ it proves the bound for $\dot D_*$. At $r=0$ the equation for $g_0$ bounds $|g_0|$ by $\eta/(8D_*)$. At a first backward contact with $\pm10\eta/\sqrt w$, the drift dominates the sum $\eta/8+50\eta^2/w$ and points strictly outwards in forward time. Thus $|g_0|<10\eta/\sqrt w$.

To estimate $\dot g_0$, observe from the exact coefficient decomposition above that $|w\dot J_*|<47\eta/2$. Indeed, $|x(1-x)\partial_xT_i(2x-1)|\le i/2$, so the derivative of $N_b/x^2$ with respect to $\log w$ is bounded by $34$ times its coefficient estimate, including differentiation of $(S/x)^\ell$. The absolute logarithmic derivative of $L_b/x^2$ with respect to $w$ on this scale is below $13$. Indeed $w\partial_w=-(xv/d)\partial_x$ and $L_b/x^2=d(1+8zvP)^2$. Use $zv\le1/2$ and $|P_x|<.226$ to bound the logarithmic derivative. On $5\le w\le6$,~\eqref{eq:ac-riccati-error} gives $|\dot g_0|<8\eta$ since $r\ge.76$. On $w\ge6$, differentiating this equation gives
\[
    r\ddot g_0=(D_*+s^2+rg_0)\dot g_0+\dot D_* g_0-\tfrac12s^2g_0^2-\dot J_*/8 .
\]
The coefficient of $\dot g_0$ exceeds $.063\sqrt w$ and the remaining terms are bounded in absolute value by $21\eta/w$. The integrating factor has zero terminal contribution at the center, since $\int^ {s^{-2}}(1-s^2w)^{-1}\,dw=\infty$. In the backward integral the ratio of the source bound to the drift is at most $(21/.063)\eta/w^{3/2}$ throughout the remaining interval, so $|\dot g_0|<334\eta/w^{3/2}$.

\emph{Step 4. Compare the adjacent root.} For the second equation set $E_0=E_*+N_T/L_T-2g_0T_*$ and $D_T=T_f-T_*$. Since $T_*/\sqrt w=(\lambda+2\sqrt vQ)/(1+2\lambda\sqrt vQ)\le1.36$ for $\lambda=s\sqrt w$, the preceding bounds give $|E_0-E_*|<\eta_1:=9\cdot10^{-10}$. Direct subtraction of the two quotient equations gives
\[
    r\dot D_T=B_TD_T+r(E-E_0)/2,\qquad B_T=D_*+rg_0-s^2+s^3(T_f+T_*)/2.
\]
Here $0\le Y_f\le1$, $0\le T_f\le1/s$, and $f^2\le e^t$, by the product calculation in Appendix~\ref{app:ball-analysis}. These bounds concern only the two ball eigenfunctions and do not use a spectral inequality for a general domain.

The integrating factor for $D_T$ behaves as $w^2$ at the sphere and as $r^{n/2}$ at the center. Indeed $B_T/r=-2/w+O_n(1)$ at $w=0$ and $B_T=1/(2s)+O_n(r)$ as $r\to0$, since $T_f=T_*=1/s$ there. The two endpoint terms vanish, so $E$ is a positive weighted average of $E_0$. In particular $|E-E_*|<\eta_1$. Integration from the sphere and backwards from the center then gives
\[
    \begin{array}{c|cc}
 &0\le w\le5&5\le w\le s^{-2}\\\hline
 |D_T|&9\eta_1w&84\eta_1r/\sqrt w\\
 |\dot D_T|&115\eta_1&51\eta_1
 \end{array}
\]
For the first column, $0\le s^3(T_f+T_*)/2\le s^2$ since $0\le \bar Y_f=Y_*\le1$ and $T_*=(1-rY_*)/s$. Use the preceding exponential integral from the sphere with source at most $\eta_1$, then the differential equation for the derivative. For the second column the drift lies between $.012\sqrt w$ and $.59\sqrt w$. In the backward integral starting at $w$ the exponential is at most $\exp[-.012\sqrt w\,(u-w)/r(w)]$ at $u\ge w$. Its integral is at most $84r/\sqrt w$. The factor $r$ is retained before using $Y_f-Y_*=-sD_T/r$ and taking the center limit.
\end{proof}
\subsubsection{Normalized quantities}
\begin{definition}[Rescaled coefficients]
In the calculations below a dot denotes differentiation in $w$ at fixed $s$. We remove powers of $x$ and $v$ before bounding errors. Except in the definitions of $I,E$ and $b$, the letters $a,H,B,D$ here denote the following scaled quantities. Write $r=1-t$.
Put $\mathcal D=-x\partial_x+z\partial_z$, so that differentiation along a fixed $s$ satisfies $\dot A=x^2\mathcal DA/(4d)$, and write $\{A\}=v\mathcal DA$. With the true quantities $b,T_f,Y_f,f$ define
\begin{align}\label{eq:ac-normalized-radial}
    \begin{aligned}
        a&=vx b,\qquad b_1=v^2\dot b/x,\qquad T_0=xT_f/v,\qquad T_1=\dot T_f/x,\\
        F&=f^2=1+t(1-4zvK),\qquad H=16(z+rK),\\
        H_1&=FT_0,\qquad H_2=FT_1+z^2vY_fH_1,\\
        B&=Ha-x^3H_1,\qquad B_1=x^3(aH_1+Hb_1-x^3H_2),\\
        \Lambda_{\rm rad}&=-2B_1+Ha^2+x^6zrY_f^2F,\\
        D&=1+s^2I,\qquad g=1+s^2(E-s),\\
        \rho&=4v(1-4zvK)/(1+f),\qquad k_0=x^2\alpha_*+\rho/2,\\
        L&=2\Lambda_{\rm rad}-2x^6zY_f\bigl(2F+(s^2\alpha_*-1/2)f\bigr)
        -gx^3(x^2c_*F+2fk_0).
    \end{aligned}
\end{align}
The identity for $F$ defines $K$ on the physical interval. We denote its polynomial approximation by $\bar K$. Use $\theta=1-\zeta$ and define
\begin{align}\label{eq:ac-normalized-compensation}
    \begin{aligned}
        J={}&L-4\zeta zv^2B-rx^3z\zeta_t v^2H+2\zeta v^3H+\zeta x^3zv^2H
        +2\theta(B_1-aB)-2x^3z^2v\zeta_t B,\\
        0={}&(v-2za)W+\frac{zx^3}{2d}\bigl((5-4x)W+v\mathcal DW\bigr)-J,\\
        U={}&zW-\theta B,\\
        D_U={}&2\theta(B_1-aB)-2x^3z^2v\zeta_t B+vW-J,\\
        Q_0={}&B-(\zeta_t/\zeta)x^3z^2vH,\qquad P_0=-2Q_0-U.
    \end{aligned}
\end{align}
To specify the true solution, let $h_{\rm phys}=1-rf^2$ and use the integral in~\eqref{eq:all-single-integral}. The normalization is
\[
    U=\frac{x^4}{sv}\left(t\eta_*-\frac n2 h_{\rm phys}\right),\qquad W=\frac{U+\theta B}{z}.
\]
At $v=0$ take continuous values for fixed $s>0$, using $t=4z^2v$ and $h_{\rm phys}=O_n(t^2)$.
\end{definition}

\begin{lemma}
The function $W$ satisfies the differential equation in~\eqref{eq:ac-normalized-compensation}. In~\eqref{eq:ac-normalized-radial}, the seven quantities $a,b_1,D,g,Y_f,T_0,xT_1$ can be enclosed using the first two tables with error less than $2\cdot10^{-7}$ each.
\end{lemma}

\begin{proof}
\emph{Step 1. Differentiate the rescaled integral.} Use a subscript $\rm phys$ on $A,B,K$ of Section~\ref{sec:radial-construction} to distinguish them from the rescaled quantities. In this calculation write $h=h_{\rm phys}$ and $M=vB/x^4$. Since $\dot F=s^2Y_fF$ and $T_f=(1-rY_f)/s$,~\eqref{eq:ac-normalized-radial} gives
\begin{align*}
    \begin{aligned}
        (nh)^{\displaystyle\cdot}&=FT_f,\qquad M=nhb-FT_f,\qquad x^5\dot M=B_1,\\
        A_{\rm phys}&=sM-nh/2,\qquad
        sx^5B_{\rm phys}=\Lambda_{\rm rad}-vB/z+sx^5(n^2h/4-2Y_fF).
    \end{aligned}
\end{align*}
For the derivative of $M$ use $(FT_f)^{\displaystyle\cdot}=xH_2$. The second line follows from $2\phi=b/s^2-n/2$, $f'=-Y_ff/2$ and $A_{\rm phys}'=-\dot A_{\rm phys}/s^2$. In particular, since $f-1=z^2\rho$ and $C=ng$, the formula for $\Delta_1$ in~\eqref{eq:all-single-integral} yields
\[
    sx^5(\Delta_1+nA_{\rm phys})=L-vB/z .
\]
Write $\mathcal L=2s\partial_w+1-2sb-10s\dot x/x$. Then $\mathcal L(x^5\Phi)=s^3x^5(2\Phi_t-4\phi\Phi)$ for any differentiable function $\Phi$ of $t$ at fixed $s$. Apply this identity to $vU/z=x^5(t\eta_*-nh/2)/s^2$ and $v\theta B/z=x^5\theta M/s$. By~\eqref{eq:angular-compensation-ode} and $\dot\theta=-s^2\zeta_t$,
\begin{align*}
    \begin{aligned}
        \mathcal L(vU/z)
        &=sx^5\bigl(\Delta_1+nA_{\rm phys}-n(K_{\rm phys}-\zeta h)\bigr)\\
        &=L-v\theta B/z-4\zeta zv^2B+2\zeta v^3H+x^3zv^2H(\zeta-r\zeta_t),\\
        \mathcal L(v\theta B/z)&=v\theta B/z+2\theta(B_1-aB)-2x^3z^2v\zeta_t B .
    \end{aligned}
\end{align*}
Here we used $t=4z^2v$ and $nh=v^2H/x^3$ to expand $K_{\rm phys}$. The terms $\pm v\theta B/z$ cancel, so $\mathcal L(vW)=J$. Expanding the left side with $\dot x=-x^3/(4d)$ gives the equation for $W$ in~\eqref{eq:ac-normalized-compensation}.

\emph{Step 2. Estimate the scaled errors.} From the product for $p_n$ we have $-p_n'(r)/p_n(r)\ge a_n/(2n)>n/8$, and hence $b\le1/(4s)$. When evaluating the polynomials we use $\bar D=1+s^2I_*$ and $\bar g=1+s^2(E_*-s)$. The preceding bounds on $g_0,\dot g_0,D_T,\dot D_T$ imply
\[
    [a],[b_1],[D],[g]<10^{-9},\qquad [Y_f],[T_0],[xT_1]<2\cdot10^{-7}.
\]
For example, the nominal formulas used are
\begin{align*}
    \begin{aligned}
        \bar a&=-x^3/2+4v^2P/(1+8zvP),\\
        \bar b_1&=x^3/8+v^2(P-xvP_x)/[d(1+8zvP)^2],\\
        \bar Y_f&=(1+4zvQ)^{-1},\quad \bar T_0=4(Q+z)\bar Y_f,\quad
        \bar T_1=z\bar Y_f+r(Q-xvQ_x)\bar Y_f^2/d.
    \end{aligned}
\end{align*}
For example $[a]=vx|g_0|$ and $[b_1]=v^2|\dot g_0|/x$. On $w\le5$ use $x>1/2$ and $v=wx^2/4$. For $w\ge5$ use $1/x=\sqrt w/(2\sqrt v)$ and $v> .4$. The corresponding identities for $T_f$ are $[T_0]=x|D_T|/v$ and $[xT_1]=|\dot D_T|$. The estimate for $Y_f$ uses the extra factor $r$ as $r\to0$.
\end{proof}
\subsubsection{The square of the quotient}
\begin{lemma}
A polynomial $\bar K$ of degree at most $(23,23)$ in $(x,z/\mu)$ satisfies $|K-\bar K|<2\cdot10^{-7}$ on the physical range, where $K$ is defined by~\eqref{eq:ac-normalized-radial}.
\end{lemma}

\begin{proof}
\emph{Step 1. Choose the coefficients.} For this table alone use $h=z/\mu$ as the second coordinate.
The third table $\bar K$ has degree at most $(23,23)$ in $(x,h)$ and denominator $10^{15}$. Let $Q_0=2^{50}$, begin at $q=Q_0/2$, take four positive half-angle integer square roots, and use the integer Chebyshev recurrence to define the $24$ nodes $X_i=\operatorname{rd}(Q_0+T_{2i+1}(q);2)$. Here $T_0(q)=Q_0$ and products in this recurrence are divided by $Q_0$ and rounded. Put $Z_{ik}=T_k(2X_i-Q_0)$ and
\[
    D_{ik}=2k\left[(k\bmod2)Z_{i0}+2\sum_{\substack{0<l<k\\k-l\text{ odd}}}Z_{il}\right].
\]
For integer nodes $x=X_i,h=X_j$, put $v=Q_0-x$, $d=2Q_0-x$, $A=33Q_0-25x$, $z=\operatorname{rd}(Ah;40Q_0)$, $s=\operatorname{rd}(xz;Q_0)$, and $t=\operatorname{rd}(4z^2v;Q_0^2)$. If $q_0,q_1,q_2$ are the three blocks of the second ball table, set
\begin{align*}
    \begin{aligned}
        R_0&=\sum_k q_{0k}T_k(2x-Q_0),\qquad R_1=\sum_k q_{1k}T_k(2x-Q_0),\\
        R_{2l}&=\sum_k q_{2,kl}T_k(2x-Q_0),\\
        f_2&=\operatorname{rd}\left(\sum_l R_{2l}T_l(10s-Q_0);Q_0\right),\\
        q_b&=Q_0/2+\operatorname{rd}(x;4)+\operatorname{rd}(x^2R_0+xsR_1+s^2f_2;Q_0^2 10^{15}),\\
        S&=Q_0+\operatorname{rd}(4zv q_b;Q_0^2).
    \end{aligned}
\end{align*}
The row of the $576$-dimensional selection matrix is obtained by dividing the following vector by $128Q_0^5$ and rounding once.
\[
    -vxAS(D_i\otimes Z_j)+vh(33Q_0-50x)S(Z_i\otimes D_j) +Q_0[(3Q_0-x)AS-dAt](Z_i\otimes Z_j).
\]
Its right-hand side is $\operatorname{rd}(dA(q_b-z);128Q_0^2)$. Apply the integer elimination at scale $Q_0$ and round its solution after multiplication by $10^{15}/Q_0$. This defines all $576$ coefficients of $\bar K$. Their nonzero count, absolute sum, and maximum absolute value are $566$, $490659277811371$, and $188011988452518$.

\emph{Step 2. Check the polynomial residual.} To verify this table, return to the real coordinates and work on the entire independent square $(x,h)\in[0,1]^2$. Set $z=\mu h$, $s=xz$, and form
\begin{align}\label{eq:latest-K-residual}
    \begin{aligned}
        S&=1+4zvQ,\qquad L=\mu S,\\
        N&=d\mu(Q-z+t\bar K)-S\bigl(\mu(3-x)\bar K
        +v[h(\mu-25x/40)\bar K_h-\mu x\bar K_x]\bigr).
    \end{aligned}
\end{align}
Use $B=10^{32},N_{\rm tr}=32$ and the ordinary recurrence with error bounds for composition in $10s-1$. Do not invoke a bound requiring $|10s-1|\le1$. Differentiation precedes restriction. The center sum and error are $303562567555595891059651$ and $18224760410434562847$ in units $10^{-32}$. Their sum $303580792316006325622498$ proves $5\sup|N|<16\cdot10^{-9}$.

\emph{Step 3. Integrate on a physical path.} On the physical set the first two ball estimates give $L\ge1/5$ and $|Y_f-\bar Y_f|\le30\cdot9\cdot10^{-10}s w/\sqrt{1+w}$. Let $F=f^2$ and $\bar F=1+t-4zvt\bar K$. Direct differentiation of~\eqref{eq:latest-K-residual} gives
\[
    (F-\bar F)'_w-s^2\bar Y_f(F-\bar F) =s^2(Y_f-\bar Y_f)F-\frac{s^3w}{\sqrt{1+w}}\frac NL.
\]
Both boundary values are one, $\bar Y_f\le1$ and $F\le e^t$. Integration with the positive integrating factor, using the bound $\int_0^w u(1+u)^{-1/2}\,\mathrm du\le2w^2/(3\sqrt{1+w})$, yields
\[
    |F-\bar F|\le\frac{86}{3}10^{-9}s^3e^t\frac{w^2}{\sqrt{1+w}}.
\]
Since $4zvt=s^3w^2x$, $x\sqrt{1+w}=d\ge1$ and $e^t<3$, the true $K$ defined by $F=1+t-4zvtK$ satisfies $|K-\bar K|<86\cdot10^{-9}<2\cdot10^{-7}$. The boundary is included by continuation. No derivative error for the true $K$ is asserted or used.
\end{proof}
\subsubsection{Three approximations to one integral}
The estimates for the comparison field require $vW$ and $zW$ with bounded errors even where $v$ or $z$ is small. We choose coordinates which factor out their common small scale.

\begin{lemma}
The three polynomials $D_i$ specified below approximate $vW,zW$ by $\widehat vD_i,\widehat zD_i$, respectively, with absolute error below $9\cdot10^{-6}$ on each physical part of the corresponding chart.
\end{lemma}

\begin{proof}
\emph{Step 1. Change the independent variables.} For $(a_0,b_0)\in[0,1]^2$ and $\tau=1-459a_0/2500$, the three coordinate maps are
\[
    \begin{array}{c|ccccc}
 &v&s&\kappa&\widehat v&\widehat z\\\hline
 \mathrm I&2a_0/3&a_0b_0/5&a_0&2/3&b_0/(5x)\\
 \mathrm {II}&2a_0b_0/3&a_0/5&a_0&2b_0/3&1/(5x)\\
 \mathrm {III}&\tau^2&xb_0/(2\tau)&1&\tau^2&b_0/(2\tau)
 \end{array}
\]
Thus $(v,z)=\kappa(\widehat v,\widehat z)$ after cancellation at $a_0=0$. Here $h=z/\mu$ in the domain description. The first two charts cover $x\ge1/3$ on either side of $v=10s/3$, and the third covers $x\le1/3$, since $1-\sqrt{2/3}<459/2500$. Each physical path, at fixed $s$, traverses II, I, III. It crosses the interfaces at $v=10s/3$ and $v=2/3$. For $n=125$ the intermediate trace is retained even though the interfaces coincide. The artificial third square includes values with $5s>1$. All true errors and positive-root assertions are restricted to the physical set and the interface traces, where $x,5s,h\in[0,1]$.

By the differential equation in~\eqref{eq:ac-normalized-compensation}, $\mathcal L(vW)=J$ for $\mathcal L=2s\partial_w+1-2sb-10s\dot x/x$ along each path of fixed $s$. The entrance value of $vW$ is zero. Put $C_2=\widehat z x^3/(2d)$ and $C_1=\widehat v-2\widehat z a+C_2(5-4x)$. For a polynomial $D_i$ in chart $i$, differentiation gives
\begin{align}\label{eq:latest-compensation-residual}
    \begin{aligned}
        -\mathcal L(vW-\widehat vD_i)&=C_1D_i+C_2\mathcal B_i(D_i)-J,\\
        \mathcal B_{\mathrm I}(D)&=x(a_0D_{a_0}-b_0D_{b_0}-D),\\
        \mathcal B_{\mathrm {II}}(D)&=xb_0D_{b_0},\\
        \mathcal B_{\mathrm {III}}(D)&=(v+x/2)b_0D_{b_0}-(1250/459)x\tau D_{a_0}.
    \end{aligned}
\end{align}
In particular, the term $-xD$ in the first chart is part of the exact equation.

\emph{Step 2. Choose the three polynomials.} To fix all three tables, take $Q_0=2^{50}$ and the $24$ integer nodes and matrices $Z,D$ already used for $\bar K$. In each half-square $(a_0,b_0)=((2i+1+X)/4,(2j+1+Y)/4)$, $i,j\in\{0,1\}$, form $C_1,C_2,J$ using the preceding arithmetic with $N_{\rm tr}=32$. Charge $10^{-9}$ to $a,b_1,D,g$ and $2\cdot10^{-7}$ to $Y_f,T_0,xT_1,K$ before using the normalized formulas. The integer coefficients, but not their errors, select the new tables. At a node in half-square $(\epsilon_1,\epsilon_2)$ evaluate a center $E$ by
\[
    \operatorname{rd}\left(\sum_{k,l}E_{kl}T_k(4X_i-(2\epsilon_1+1)Q_0) T_l(4X_j-(2\epsilon_2+1)Q_0);Q_0^2\right).
\]
Denote the three values by $c_1,c_2,j_0$. With $V=Z_i\otimes Z_j$, $V_a=D_i\otimes Z_j$, $V_b=Z_i\otimes D_j$, the ordinary matrix row is the nearest integer vector to $(c_1V+c_2\mathcal B_i(V))/Q_0^2$, and its right-hand side is $j_0$. The coordinates inside $\mathcal B_i$ are the exact node rationals $X_i/Q_0,X_j/Q_0$.

Solve in the order II, I, III. Chart II uses all ordinary rows. For chart I replace the $j=0$ row at every $i$ by $Z_i\otimes\mathbf1$, with right-hand side $\operatorname{rd}(Z_iS_{\mathrm {II}}\mathbf1^{\mathsf T};Q_0)$. For chart III replace the $i=0$ row at every $j$. Put $u=\lfloor Q_0\sqrt{2/3}\rfloor$, $A=\operatorname{rd}(2500(Q_0-u);459)$, $Y_j=\operatorname{rd}(6uX_j;5Q_0)$, and $Z(h)=(T_k(2h-Q_0))_k$. The replacement row and right-hand side are $\operatorname{rd}(Z(A)\otimes Z(Y_j);Q_0)$ and $\operatorname{rd}(\mathbf1 S_{\mathrm I}Z_j^{\mathsf T};Q_0)$. The $Q_0$-scale solutions $S_{\mathrm {II}},S_{\mathrm I}$ are passed to the next chart before further rounding. After all three solves, round $10^9S_i/Q_0$ to define the $24\times24$ tables $D_i$ with denominator $10^9$.

\emph{Step 3. Measure the residuals and jumps.} The rounded solutions may have jumps across the interfaces, which must be included in the error. Restore all input errors, differentiate each complete $24\times24$ table, and evaluate~\eqref{eq:latest-compensation-residual}. The following upper integers bound the full residual, in units of $10^{-9}$.
\[
    \begin{array}{c|rrrr}
 &00&01&10&11\\\hline
 \mathrm I&2366&2729&2008&1532\\
 \mathrm {II}&3256&3305&2741&3172\\
 \mathrm {III}&4340&1093&2466&1142
 \end{array}
\]
At the interfaces use $\tau_*=\sqrt{2/3}$ and $a_*=(1-\tau_*)2500/459$. The absolute values of
\[
    \frac23[D_{\mathrm {II}}(y,1)-D_{\mathrm I}(y,1)],\qquad \frac23[D_{\mathrm I}(1,y)-D_{\mathrm {III}}(a_*,6\tau_*y/5)],\quad 0\le y\le1,
\]
are at most $21\cdot10^{-9}$ and $111\cdot10^{-9}$. The square root is verified by its positive residual rule. Both arguments in the third chart belong to $[0,1]$ because $2041/2500<\tau_*<5/6$.

\emph{Step 4. Propagate the errors.} If $L=A(u)\partial_u+B(u)$, $A>0$, $B\ge0$, and a piecewise differentiable $X$ satisfies $|LX|\le E$, the positive integrating factor gives
\[
    |X(u)|\le(E/\eta)\min_j\psi_j(u)+\sum_{u_l\le u}|\Delta X(u_l)|
\]
whenever nonnegative barriers satisfy $L\psi_j\ge\eta>0$ and the weighted entrance term vanishes. The coefficients are locally integrable away from the entrance. At each jump both one-sided values are retained. Apply the integrating factor to $\pm X-(E/\eta)\psi_j$ on consecutive intervals. Each jump is propagated with factor at most one. Coincident interfaces are treated in the same order, retaining the intermediate trace.

Here $A=2s$, and the ball monotonicity argument after~\eqref{eq:ac-normalized-compensation} gives $b\le1/(4s)$, so $B\ge1/2+5sx^2/(2d)$. Both $\psi_1=1$ and $\psi_2=v/z$ satisfy $\mathcal L\psi_j\ge1/2$. For the second, direct differentiation gives the lower bound $x^3(4-3x)/(2d)+v/(2z)$. For $x\ge1/3$, use $1/z\ge5x$. The difference from $1/2$, multiplied by $2d$, is at least $(1-x)(3x^3-6x^2+9x-2)\ge0$. The cubic is increasing and equals $4/9$ at $1/3$. For $x\le1/3$, use $z\le1/(2\sqrt v)$ to obtain $v/(2z)\ge v^{3/2}>1/2$. After the first interface $z/v\le1$, since $v\ge10s/3$ when $x\ge1/3$ and $z\le1/(2\sqrt v)$ when $x\le1/3$. Thus the jumps do not increase on passing from the error in $vW$ to that in $zW$. The entrance is $X=vW-\widehat vD_i=0$. Consequently
\begin{equation}\label{eq:latest-compensation-error}
    \max\{|vW-\widehat vD_i|,|zW-\widehat zD_i|\} \le(2\cdot4340+21+111)10^{-9}=8812\cdot10^{-9}<9\cdot10^{-6}.
\end{equation}
The wall is obtained by a limit with $s>0$ fixed. The physical compensation remains the same single integral. Only its polynomial representatives have jumps.
\end{proof}
\subsection{The high-dimensional comparison columns}

\begin{lemma}
Under the assumptions of Lemma~\ref{lem:strict-radial-comparison}, for $n\ge125$ and a possibly smaller absolute $\eta_0>0$ we have
\[
    j_i<2,\qquad g=C/n>1+3.87s^2,\qquad V\le V_*<.285,
\]
where, with $m=s^3$ and the nominal ratio $R_* =\bar D/\bar g$,
\[
    V_* =\frac{((1+m)R_*+2m)^2/[4(1+m)]+m(R_*-1)}{1+4m}+10^{-6}>.249.
\]
\end{lemma}

\begin{proof}
\emph{Step 1. Bound the ratio of the two ball parameters.} For $n\ge125$, let $J_0=5s+6Q(1,5s)$, $\bar D=1+s^2I_*$, and $\bar g=1+s^2J_0$. Taking the constant Chebyshev coefficient plus or minus the remaining absolute sum in the variable $S=5s$ gives the bounds below in units of $10^{-6}$.
\[
    I_*:(5443927,5891662),\quad J_0:(3860249,3927775),\quad (2-2.8s)\bar g-I_*+J_0:(20576,50748).
\]
For $J_0=\sum c_kT_k(2S-1)$, its quadratic coefficient is positive. Completing the square gives $J_0\ge c_0-c_2-c_1^2/(8c_2)-\sum_{k\ge3}|c_k|\ge3.871575$. The true errors already proved therefore imply
\[
    g>1+3.87s^2,\qquad 1<R=D/g<R_0:=1+s^2(2-2.8s)<1.058, \qquad g(R_0-R)/s^2>.02.
\]
The same computations give $1<R_*<R_0$ and $|R_*-R|<4\cdot10^{-10}$. In the definition of $V_*$, write $m=s^3$ to obtain
\[
    V_*-10^{-6}=\frac{R_*^2/4+m(R_*^2/4+2R_*-1)+m^2/(1+m)}{1+4m}.
\]
This expression increases in both $R_*$ and $m$ on $1\le R_*\le1.058$, $0\le m\le.008$. Indeed its $m$ derivative has positive numerator $(2-R_*)(3R_*-2)/4+(2m+5m^2)/(1+m)^2$. It follows that $.249<V_*<.283<.285$. The derivative of $W_n(R)$ in~\eqref{eq:latest-variance-bound} is below one on $.8\le R\le1.4$, so $W_n(R)<V_*$.

\emph{Step 2. Bound the axes.} Decrease $\eta_0$ to at most $10^{-6}$. Then $R'=R+\eta_0 s^2<R_0$ since $g<1.24$. Moreover $V\le V^\circ\le W_n(R')\le W_n(R_*)+4\cdot10^{-10}+10^{-6}/25<V_*$. To bound the largest deviation $b$ in~\eqref{eq:yang-shape}, use $b^2/(n-1)\le V^\circ$. After division by $n$ this gives
\[
    \left(1+m+\frac{m(1+4m)}{1-m}\right)b^2 \le ((1+m)R_0+2m)b+m(R_0-1).
\]
The coefficient of $b^2$ is at least $1+2m$. Since $m=s^3$ and $R_0=1+2s^2-2.8m$,
\[
    (1+2m)(1+2s^2)-(1+m)R_0-2m\ge1.8m.
\]
As $R_0-1<.08$, the last two inequalities imply $b<1+2s^2$. Finally $c_*=c/s^2\ge5/3$ for $-1\le q_s\le0$, so $c_*[1-.285(1+s^2)]>1$. It follows that $(1+cV)(2+2s^2)<2(1+c)=F_c(2)$. Apply~\eqref{eq:quadratic-normalization} and monotonicity to obtain $j_i<2$.
\end{proof}
\subsubsection{Angular coefficients}
\begin{definition}[Rescaled angular coefficients]
Put $u=\sqrt j$, $A_u=1+u$, $e=j-1$, and $H_j=1+s^2c_*e$. All true and nominal formulas use the same $d_i(s)$. The normalized radial multipliers and their derivatives are
\begin{align}\label{eq:ac-angular-scales}
    \begin{aligned}
        R&=rx^2/d^2,\qquad X=2R-1,\qquad \{X\}=-8v(1+s^2)x^2/d^3,\\
        A_M&=4x^3+v^2H/(1+zd)^2,\qquad A_Y=4x^2+dvH/[2(1+zd)],\\
        M&=A_Mm_*,\qquad Y=A_Yy_*,\qquad O=A_Mo_*,\qquad Z=Y+zeO,\\
        \{A_M\}&=-12x^3v+v^2(4dH_1-3vH)/(1+zd)^2-4v^3zH/(1+zd)^3,\\
        \{A_Y\}&=-8x^2v+v[xvH+d(4dH_1-(x+3v)H)]/[2(1+zd)]-v^2dzH/(1+zd)^2,\\
        \{Z\}&=\{Y\}+ze(vO+\{O\}).
    \end{aligned}
\end{align}
Here $m_*=d_4+R(d_5+Xd_6)$, $y_*=d_7+Rd_8$, and $o_*=d_{10}+Rd_{11}$. Thus $\{m_*\},\{y_*\},\{o_*\}$ follow by their polynomial derivatives, with $\{R\}=\{X\}/2$. The braces in nominal formulas are obtained by substituting nominal ball values into the true differentiated formulas in~\eqref{eq:ac-angular-scales}.

Define the remaining normalized quantities by
\begin{align}\label{eq:ac-angular-dictionary}
    \begin{aligned}
        N(u)&=d_2+A_ud_3,\\
        A_uG_j&=x^2[A_u\alpha_*+(u-1)N(u)]+\rho,\\
        A_u^2b_j&=x^2N(u)-\rho/2,\\
        f_j&=f+ez^2G_j,\qquad R_2=x^3(z^2G_j^2+2fb_j),\\
        L_2&=\Lambda_{\rm rad}-2x^6zY_ff\left[\frac{(u+1/2)f}{A_u^2}
        +z^2\left(\frac{(j+u+1)G_j}{A_u}+b_j\right)\right]\\
        &\quad-gx^3[H_jz^2G_j^2+2f(b_j+s^2c_*G_j)],\\
        S&=U+ezM,\qquad F_0=P_0-rjZ,\qquad F_2=-Q_0-U-zjM,\\
        \mathcal G&=vH(2-\zeta rj^2)+4zP_0,\qquad K_a=\zeta v/\mathcal G,\\
        \mathcal T_j&=j(R_2+vM).
    \end{aligned}
\end{align}
The cleared quantities $A_uG_j,A_u^2b_j,A_uf_j$ have polynomial dependence on $u$. In particular, there is no division by $j-1$ at the equal-axis value. Set
\begin{align}\label{eq:ac-three-angular-coefficients}
    \begin{aligned}
        S_0={}&2x^3fk_0+L+D_U+\zeta x^3zv^2H+Dx^2v^2H(c_*+\delta_*)/4\\
        &+4zv^2Y-revO\\
        &+r\left[-g\delta_*x^5H_jf_j^2
        +2j\left(aZ-\frac{x^3((x+4v)Z+\{Z\})}{4d}\right)+\frac{2eSZ}{H}\right]
        +2K_are^2F_0F_2,\\
        S_1={}&Dx^4z^2v^2Hc_*\delta_*/4+vO+rZ^2/H+K_aF_0^2,\\
        S_2={}&L_2+D_U+\zeta x^3zv^2H(j+1)-vM\\
        &+2jz\left(aM-\frac{x^3((x+5v)M+\{M\})}{4d}\right)+S^2/H+rK_ae^2F_2^2.
    \end{aligned}
\end{align}
\end{definition}

\begin{proof}[Reduction of the high-dimensional sign to polynomial inequalities]
\emph{Step 1. Rescale the square completion.} To compare~\eqref{eq:ac-angular-dictionary} and~\eqref{eq:ac-three-angular-coefficients} with Section~\ref{sec:radial-construction}, use the subscript $\rm phys$ for the unscaled functions there. By substitution,
\begin{align*}
    \begin{aligned}
        nh_{\rm phys}&=v^2H/x^3, & t\eta_*&=svU/x^4+nh_{\rm phys}/2,\\
        tZ_{\rm phys}&=s^2vM/x^5, & tW_{j,\rm phys}&=svZ/x^4.
    \end{aligned}
\end{align*}
The coefficient in~\eqref{eq:all-square-coefficients} becomes $\gamma_j=\zeta\mathcal G/(16s^4x)$. Inserting these relations into~\eqref{eq:all-pre-square} and completing the square gives
\begin{equation}\label{eq:latest-high-density}
    \frac{x^5\mathcal N}{V} \le\sum_i\vartheta_i\left(S_{0,j_i}+VS_{1,j_i} +\frac{re_i^2}{V}S_{2,j_i}\right)+\sum_k\nu_k\mathcal T_{j_k}.
\end{equation}
The estimate~\eqref{eq:latest-high-density} is conditional at this point on $\gamma_j>0$. To verify the condition we use the cleared expression for $R_j$ below, defined even if $\mathcal G=0$. For the polynomial bounds divide both $\mathcal G$ and $\zeta v$ in $K_a$ by the chart factor $\kappa$ from the table of three charts. In the remainder of this appendix $\mathcal G$ denotes this quotient and the symbol $M$ denotes $1+u$. The radial multiplier previously denoted by $M$ is written $M_r$.
\emph{Step 2. Remove the denominators.} We specify the cleared polynomials used to verify~\eqref{eq:latest-high-density}. Write $b=99/70$, $u=b\xi$, $M=1+u$, $j=u^2$, $e=j-1$. For the second axis $l$ use $\sqrt l=by$. Both $\xi$ and $y$ range over $[0,1]$. In the normalized angular formulas replace $G_j,b_j$ by their cleared forms $\widetilde G_j=MG_j$, $\widetilde b_j=M^2b_j$. Put
\begin{align*}
    \begin{aligned}
        \mathcal G&=\widehat vH(2-\zeta rj^2)+4\widehat zP_0,&
        \mathcal K&=M^2\mathcal T_j,\qquad P_c=t^2(6t-1)^2/10,\\
        L_2^c&=M^2(L_2-\Lambda_{\rm rad}),&
        f_{j,0}&=f+(u-1)z^2\widetilde G_j,\\
        v_0&=S_0+rgd_1x^5H_jf_{j,0}^2-2K_are^2F_0F_2,&
        v_1&=S_1-K_aF_0^2,\\
        v_2&=S_2-L_2^c/M^2-rK_ae^2F_2^2,&K_a&=\zeta\widehat v/\mathcal G.
    \end{aligned}
\end{align*}
After algebraic cancellation the expressions $v_0,v_1,v_2,L_2^c$ contain no inverse of $\mathcal G$ and are polynomial in $u$. For example, delete $2K_are^2F_0F_2$ symbolically from $S_0$ before evaluation. The two cleared tests are
\begin{align}\label{eq:latest-high-columns}
    \begin{aligned}
        R_j={}&\mathcal G[M^2(v_2-mP_c)+L_2^c]+M^2\zeta\widehat v r e^2F_2^2,\\
        p_0={}&\mathcal G\left[v_0+rP_c+107\cdot10^{-6}-rgd_1x^5H_jf_{j,0}^2
        +\frac{(u-1)^2r}{V_*}(M^2v_2+L_2^c)\right]\\
        &+\zeta\widehat v r e^2F_2(2F_0+re^2F_2/V_*),\\
        p_1={}&V_*(\mathcal Gv_1+\zeta\widehat vF_0^2).
    \end{aligned}
\end{align}
Where $\mathcal G\ne0$, we have $R_j=M^2\mathcal G(S_2-mP_c)$ and $p_0/\mathcal G=S_0+rP_c+107\cdot10^{-6}+re^2S_2/V_*$. These identities also identify the real quantities represented by the columns with their error bounds.

The polynomial $\mathcal K=j\bigl(M^2vM_r+x^3(z^2\widetilde G_j^2+2f\widetilde b_j)\bigr)$ has degree six, where $M_r$ denotes $M$ in~\eqref{eq:ac-angular-scales}. Its first two Bernstein coefficients vanish. Put $T_*=(4900/28561)\mathcal K_6$ and $\mathcal R(\xi)=\mathcal K(\xi)-(1+b\xi)^2T_*$. Then $\mathcal R_6=0$ and $490\mathcal R_1=721\mathcal R_0$. These follow from $1+b=169/70$ and the first two degree-six coefficients $1,1+b/3$ of $(1+b\xi)^2$.

Use $B=2^{50},N_{\rm tr}=32$ and charge $2\cdot10^{-7}$ to each of $a,b_1,D,g,Y_f,T_0,xT_1,K$. Use $\widehat vD_i$ for $vW$ and $\widehat zD_i-(1-\zeta)(Ha-x^3H_1)$ for the normalized $U$, adding $9\cdot10^{-6}$ to each, as justified by~\eqref{eq:latest-compensation-error}. Keeping all errors accumulated so far, form the degree-ten coefficients of $R_j$, the two degree-twelve rows $p_0+\mathcal GT_*+p_1$ and $p_0+\mathcal GT_*$, the five coefficients $\mathcal R_0,\mathcal R_2,\ldots,\mathcal R_5$, and the two auxiliary quantities
\[
    G_0=2\widehat vH+4\widehat zP_0,\qquad \Delta=\widehat vH\zeta r(99/70)^4.
\]
There are twelve initial radial squares, each with an eleven-column $R$ family and a thirty-three-column $H$ family. Their $528$ columns include the $24$ auxiliary columns. Together with the finite family this gives $706$ columns, of which $27$ are auxiliary. The complete coefficient formulas, including the fixed order of rounding in these expressions, are given in the program. Their pointwise errors follow from the preceding rules and the true bounds just proved.
\end{proof}
\subsection{Radial subdivision and separation of the angular variables}

The coefficient arrays depend on two radial variables and two axes. We first bound the radial dependence by a common convex combination of corner values. At each corner the first axis occurs only in the main row and its multiplier, and the second only in the trace. This permits two one-variable tests at the same radial data.

\begin{proof}[Verification of the angular comparisons]
\emph{Step 1. Restrict the radial variables.} Every initial column is a pair $(a,e)$ on the scale $Q=2^{50}$, with indices below $32$. Under a half-interval substitution $X\mapsto(X\pm1)/2$, write
\[
    2^{31}T_j((X\pm1)/2)=\sum_{i=0}^jU_{ji}^{\pm}T_i(X).
\]
These integer coefficients are generated by the Chebyshev recurrence, starting with $U_{00}=2^{31}$, $U_{10}=\pm2^{30}$, $U_{11}=2^{30}$. Multiplication by $X$ uses $XT_i=(T_{i+1}+T_{|i-1|})/2$. Each intermediate coefficient to be halved is even, and $|U_{ji}^{\pm}|\le2^{32}$. Apply this matrix to the chosen coordinate of every column, then round once after division by $2^{31}$, with ties away from zero. If $k$ coefficients have nonzero remainders, add $\lceil k/2\rceil$ to the error. Each restriction thus preserves a pointwise enclosure on both closed halves.

On each rectangle retain only $T_0,T_1$ in each active radial coordinate. Add the absolute sum of every discarded coefficient and the error to each corner value of the retained polynomial. These numbers are coefficients of upper envelopes. They need not be values of a true ball quantity at a nonphysical corner. They have a common set of bilinear weights $\theta_c\ge0$, $\sum_c\theta_c=1$, for every column. A fixed-dimensional section has two radial corners and the other initial domains have four. Auxiliary lower or upper bounds use the constant coefficient minus or plus the absolute sum of the other coefficients and the error. They hold throughout the same closed rectangle.

\emph{Step 2. Form the angular polynomials.} We now give the complete angular data assigned to a radial rectangle in integer units. For an $R$ family, the vector $v$ is the negative of its eleven upper corner values. For an $H$ family, take coefficientwise the maximum of the two thirteen-column main rows and negate it to form $v$. If $g_+$ is the auxiliary upper value for $QG_0$ and $\delta_-$ the auxiliary lower value for $Q\Delta$, put
\[
    g=\max(1,g_+),\quad d_* =\min(g-1,\max(0,\delta_-)),\quad h=(g,g,g,g,g-d_*).
\]
For its five trace values $r_0,r_2,r_3,r_4,r_5$, set
\begin{align*}
    \begin{aligned}
        D_i&=Q[24500+11550i+3267\tbinom i2],\quad 0\le i\le6,\\
        W&=(24500r_0,36050r_0,24500r_2,24500r_3,24500r_4,24500r_5,0).
    \end{aligned}
\end{align*}
Thus $D(y)=24500Q(1+by)^2$ and $W$ bounds $24500Q\mathcal R(y)$ with the same radial weights. The shape $h$ bounds $Q\mathcal G(\xi)$ from above and is strictly positive, including at $\xi=1$.

For a finite family let $a=7/10$ in dimension two and $a=0$ otherwise. Let $b_-\le b\le b_+$ be the endpoint range on the radial rectangle. For a fixed dimension it is a single number. For the continuous family, a dyadic first-coordinate interval $[i/2^d,(i+1)/2^d]$ has endpoints
\[
    \lambda_i=717/1250+154i/(625\,2^d),\qquad b_i=7/5-(9/50)[(1-\lambda_i^2)/(2\lambda_i)]^3.
\]
Take $b_-=b_i$, $b_+=b_{i+1}$. Put $z_+=(1+a)/(1+b_+)-1$ and define
\[
    D_i=\left\lfloor Q\left[1+2z_+\frac{6-i}{6} +z_+^2\frac{\binom{6-i}2}{15}\right]\right\rfloor, \qquad0\le i\le6.
\]
For the lower-end family put $z_-=(1+a)/(1+b_-)-1$ and
\[
    h_i=\left\lceil Q\left[1+2z_-\frac{4-i}{4} +z_-^2\frac{\binom{4-i}2}{6}\right]\right\rceil.
\]
For the upper-end family, let $r_-$ be the auxiliary integer lower bound for $Qm/V_{\rm f}$, clip it to $r=\min(\lfloor4Q/5\rfloor,\max(0,r_-))$, and set
\[
    h_i=\left\lceil Q-r+\frac{r b_+^2}{3}\binom i2-r b_-^4\binom i4\right\rceil, \qquad0\le i\le4.
\]
The trace vector $W$ consists of its seven upper values, with leading zeros restored where omitted. In the lower family $v$ is the negative of the fifteen upper values after adding $11259000$ to each. In the upper family take the coefficientwise maximum of the two thirteen-column rows, add $11259000$, and negate it. These formulas give strictly positive coefficients of $h,D$. In the upper family $5\min_i h_i\ge Q$. They bound the true shapes because
\[
    \frac{1+u}{1+b}=\xi+\frac{1+a}{1+b}(1-\xi),\qquad 1-\frac{m}{V_{\rm f}}(u^2-1)^2 \le1-\frac rQ+\frac{2r b_+^2}{Q}\xi^2-\frac{r b_-^4}{Q}\xi^4.
\]
We square the first identity for the lower comparison and apply it to the second axis for the denominator. Rounding is outward. The clips preserve upper bounds and positivity. Their inequalities are checked on every actual terminal rectangle.

\emph{Step 3. Separate the two axes.} For the families $F,H$ the polynomials $v,h$ have Bernstein degrees $d\in\{12,14\}$ and four, and $D,W$ have degree six. Since $D,h>0$, the two axes can be treated separately. More precisely,
\begin{align}\label{eq:latest-positive-part}
    \begin{aligned}
        &v(\xi)>h(\xi)\bigl(W(y)/D(y)\bigr)_+\qquad(0\le\xi,y\le1)\\
        &\quad\Longleftrightarrow\quad
        \exists q\ge0:\quad qD-W\ge0,\quad v-qh>0\quad\text{on }[0,1].
    \end{aligned}
\end{align}
The forward implication follows by taking $q=\max_{0\le y\le1}(W(y)/D(y))_+$, since the maximum is attained. The reverse implication follows by division by $D$.

\emph{Step 4. Bound the interpolation error.} For $p=\sum_{j=0}^d p_j\mathrm B_j^d$ of Bernstein degree $d\ge2$, let $L_Np$ interpolate $p$ linearly between the nodes $x_i=i/N$, $0\le i\le N$. Then
\[
    \|p-L_Np\|_\infty\le\epsilon_N(p)
    :=\frac{d(d-1)}{8N^2}\max_{0\le j\le d-2}|p_{j+2}-2p_{j+1}+p_j|.
\]
Indeed the Bernstein coefficients of $p''$ in degree $d-2$ are the displayed second differences times $d(d-1)$. The basis is nonnegative and sums to one, and the linear interpolation error on each subinterval is at most $\|p''\|_\infty/(8N^2)$.

Require $D(x_i)>\epsilon_N(D)$ for every $i$. Choose $q$ and test the main row by
\begin{align*}
    \begin{aligned}
        q&=\max\left(0,\max_{0\le i\le N}
             \frac{W(x_i)+\epsilon_N(W)}{D(x_i)-\epsilon_N(D)}\right),\\
        v(x_i)-\epsilon_N(v)&>q\bigl(h(x_i)+\epsilon_N(h)\bigr)
                         \qquad(0\le i\le N).
    \end{aligned}
\end{align*}
Both comparisons persist under linear interpolation. In particular $W\le L_NW+\epsilon_N(W)\le q(L_ND-\epsilon_N(D))\le qD$. The second comparison gives $v>qh$ in the same way, with strict inequality also at the nodes. This proves~\eqref{eq:latest-positive-part}.

Use $N=2^k$ for $k=0,\ldots,11$, stopping at the first successful test. In degree $d$ the numbers $8N^d(p(x_i)\pm\epsilon_N(p))$ are integers. In comparing $v$ of degree $d$ with $h$ of degree four we multiply the scaled values for $h$ by $N^{d-4}$ and clear the positive denominator of $q$. For family $R$ all eleven coefficients of $v$ are positive on every accepted rectangle, so no interpolation is needed.

\emph{Step 5. Cover the radial ranges.} Start at depth zero in each of the $31$ initial domains. If any corner fails all the tests for its family, bisect the shallower active radial coordinate, choosing the first on a tie, and test both children. Only one coordinate is active in the fixed-dimensional sections. No radial depth exceeds eight. The last three columns count the corners according to the first grid size that suffices or the use of the coefficient test alone.
\[
    \begin{array}{c|rrrrrrr}
        &\text{rectangles}&\text{corners}&\text{main integers}&\text{auxiliary}&N\le1024&N=2048&\text{coefficients}\\\hline
        F&582&2196&52510&214&2195&1&0\\
        H&740&2960&91760&1480&2951&9&0\\
        R&167&668&7348&0&0&0&668\\\hline
        \text{total}&1489&5824&151618&1694&5146&10&668
    \end{array}
\]
The radial trees have $2947$ nodes in total. Identifying each terminal rectangle with its cells on the $256\times256$ dyadic partition verifies full coverage without interior overlaps. The tests include all shared boundaries.

\emph{Step 6. Combine the corners at the same radius.} In~\eqref{eq:latest-positive-part} let $q_c$ be an accepted upper bound at corner $c$. The polynomials $D,h$ are common to the rectangle. With the radial weights from Step~1 we have
\[
    \sum_c\theta_c v_c>h\sum_c\theta_c q_c
    \ge h\left(\frac{\sum_c\theta_c W_c}{D}\right)_+ .
\]
Thus the main row and trace are compared at the same radial point. Taking the coefficientwise maximum of two main rows before negation bounds either row there. For $R$ the positive corner values of $v$ alone suffice.
\end{proof}

\begin{remark}[Other tests for the angular inequalities]
An alternative to interpolation in~\eqref{eq:latest-positive-part} uses the fact that $W/D$ is a weighted average of the coefficient ratios $W_i/D_i$, with weights $\mathrm B_i^6D_i/D$. Thus the maximum of $(W/D)_+$ lies between $q_-=\max(0,W_0/D_0,W_6/D_6)$ and $q_+=\max(0,\max_i W_i/D_i)$. One can test $v-q_+h>0$ directly. If this fails but $v-q_-h>0$, bisect the interval ten times, moving the upper endpoint to the midpoint $q$ when $qD-W>0$ on $[0,1]$ and the lower endpoint there otherwise. Accept only if $v-q_+h>0$ for the resulting upper endpoint. For $R$ test $v$ alone.

For a polynomial $p$ with Bernstein coefficients $p_i$ in degree $d$, clearing the positive denominator after $x=X/(1+X)$ gives $(1+X)^dp(X/(1+X))=\sum_i\binom di p_iX^i$. Require $p_0,p_d>0$ and no positive root. The latter condition is equivalent by Sturm's theorem to equal sign variations at $0^+$ and $+\infty$ in the sequence starting with the polynomial and its derivative and continuing by negative Euclidean remainders. The limiting signs are those of the lowest and highest nonzero coefficients, respectively.

Finally, if $\max(W_0,W_6)\ge0$, strict positivity of $vD-hW$ on the whole square is equivalent to the first inequality in~\eqref{eq:latest-positive-part}. Evaluation at an endpoint where $W\ge0$ first gives $v>0$. Thus one can also require all tensor Bernstein coefficients of $vD-hW$ to be positive on a subdivision covering the square. In degree $(d,6)$ these coefficients, multiplied by $\binom d4$, are $\binom d4 v_iD_j-W_j\sum_{k=0}^4\binom ik\binom{d-i}{4-k}h_k$ before restriction.
\end{remark}
\subsection{Return to the interior density}

\begin{proof}[Verification of the scalar bounds for Lemma~\ref{lem:strict-radial-comparison}]
\emph{Step 1. Dimensions two through 124.} For the finite lower family,~\eqref{eq:latest-finite-columns} and the comparison just proved give
\[
    P_1+(1+u)^2\left(\frac{W^{(0)}(l)}{(1+\sqrt l)^2}\right)_+<-11259000/Q.
\]
For either upper row they give
\[
    P_k+\left(1-\frac{me^2}{V_{\rm f}}\right) \left(\frac{mV_{\rm f}G\gamma_0\Theta_l}{(1+\sqrt l)^2}\right)_+<-11259000/Q, \qquad k=2,3.
\]
In particular $P_1<0$. If $\gamma_j=0$ at any point in this range, substitution into~\eqref{eq:all-R-coefficients} and~\eqref{eq:latest-finite-columns}, with $h=e^2/(n-1)$, would give
\[
    P_1=\frac{G(1+\sqrt j)^2m^2s^2t h}{4} \big(F_{0,j}+(n-1)rF_{2,j}\big)^2\ge0.
\]
Indeed the terms proportional to $\gamma_j$ disappear, and $(1-m)e^2=m(n-1)^2h$. This also holds at $e=0$. Hence~\eqref{eq:wall-sign} implies $0<\gamma_j\le\gamma_0$ throughout the finite range. In~\eqref{eq:all-homogeneous-comparison} the part involving $\Theta_l$ has a nonnegative multiplier at the three test points. Replacing $\gamma_j\Theta_l$ by $(\gamma_0\Theta_l)_+$ after clearing denominators therefore gives upper bounds. More precisely, the first comparison bounds $(1+\sqrt j)^2m^2G\gamma_j\mathcal I_{j,l}(h,n-1)$ from above. The next two bound $mV_{\rm f}G\gamma_j\mathcal I_{j,l}(v,e^2/V_{\rm f})$ for $v=0,V_{\rm f}$, respectively. Only the first is needed in dimension two.

\emph{Step 2. Dimensions 125 and higher.} For $n\ge125$ the $R$ comparisons give $R_j<0$ before division by $\mathcal G$. If $\mathcal G=0$, the first line of~\eqref{eq:latest-high-columns} reduces to $M^2\zeta\widehat v r e^2 F_2^2\ge0$. Thus $\gamma_j$ has no zero, since it differs from the cleared $\mathcal G$ by the positive factor $\zeta\kappa/(16s^4x)$ along every physical path with fixed $s>0$. By~\eqref{eq:wall-sign}, $\gamma_j$ and $\mathcal G$ are positive. We may now divide to get $S_2<mP_c$ and use~\eqref{eq:latest-high-density}. The $H$ comparisons, including their residual trace, give for every pair of physical axes
\[
    S_{0,j}+rP_c+107\cdot10^{-6}+\frac{re^2}{V_*}S_{2,j} +\max(0,V_*S_{1,j})+\mathcal T_l<0.
\]
Indeed, for $b=99/70$ and $y=\sqrt l/b$ we have $\mathcal T_l=T_*+\mathcal R(y)/(1+by)^2$, and the positive-part comparison bounds the second summand after multiplication by the positive $\mathcal G$. For $0<V\le V_*$ and $\nu_i=me_i^2/V\le1$,
\[
    \frac{re_i^2}{V}S_{2,j_i} =\frac{re_i^2}{V}(S_{2,j_i}-mP_c)+r\nu_iP_c \le\frac{re_i^2}{V_*}S_{2,j_i}+rP_c.
\]
Also $VS_{1,j}\le\max(0,V_*S_{1,j})$. Take $j=j_i$ and $l=j_k$ in the two-axis inequality. Average first over $k$ with weights $\nu_k$ and then over $i$ with weights $\vartheta_i$. By~\eqref{eq:latest-high-density} we obtain
\[
    x^5\mathcal N/V<-107\cdot10^{-6}\qquad(0<r<1,\ n\ge125).
\]
\emph{Step 3. Uniformity of the estimate.} For $2\le n\le124$ the strict estimates before division by the positive factors are uniform. The positive factors in Step~1 are continuous and bounded above on the closed ranges of the axes and radius. The endpoint inequalities therefore yield $s^2\mathcal N/V\le-b_n$ with some $b_n>0$ in the interior by~\eqref{eq:two-axis-average}. Take the minimum over these finitely many dimensions. For $n\ge125$ we have proved $x^5\mathcal N/V<-107\cdot10^{-6}$ with $0<x\le1$. The normalization $s^2\mathcal N=(\mathcal R+\mathcal S)/n$ and the positivity just proved therefore justify~\eqref{eq:margin} with a single $\eta>0$.
\end{proof}

\section*{Declarations}

\noindent\textbf{Conflict of interest.}
The authors declare that they have no conflicts of interest.

\medskip

\noindent\textbf{Code and data availability.}
The Python script \texttt{PPW\_Sum.py} used in Appendix~\ref{app:latest-analytic} is available at \url{https://github.com/HuangMath/PPW_Sum_Compendium}. It generates the coefficient tables and subdivisions. No external datasets are required.

\medskip

\noindent\textbf{Generative AI disclosure.}
Extensive discussions with ChatGPT helped the authors explore different approaches to the problem, develop proof strategies, carry out calculations, and check their arguments. The authors also used ChatGPT to review the relevant literature and to draft and revise the manuscript. As noted at the outset, the authors hope to post a clearer and more concise version of this paper soon.

\bibliographystyle{abbrvurl}
\bibliography{references}

\end{document}